\documentclass[a4paper,11pt, reqno]{amsart}

 \usepackage{mathrsfs}

	\usepackage{fullpage}

	\calclayout 

	\usepackage[titletoc]{appendix}

	\usepackage[english]{babel} 

	\usepackage[utf8]{inputenc} 
	\usepackage[T1]{fontenc} 
	
	\usepackage[dvips]{color}
	\usepackage[dvipsnames,svgnames]{xcolor}
    \usepackage[most]{tcolorbox}

	\usepackage{enumitem} 
	\usepackage[normalem]{ulem} 

	\usepackage[strings]{underscore}
	\usepackage[colorlinks=true,linkcolor=MidnightBlue,citecolor=OliveGreen]{hyperref}
	
	\usepackage{amsmath,amsfonts,amssymb,amscd,stmaryrd,bbm,amsthm,mathrsfs}

	\usepackage{graphicx} 
	\usepackage{float} 
	\usepackage{multicol} 

    \usepackage[normalem]{ulem}

    \usepackage{tikz-cd}

    \usepackage{cancel}

\DeclareRobustCommand{\rchi}{{\mathpalette\irchi\relax}}
\newcommand{\irchi}[2]{\raisebox{\depth}{$#1\chi$}}

	\newcommand{\cA}{\mathcal{A}}	 	
	\newcommand{\cB}{\mathcal{B}}	
	\newcommand{\cC}{\mathcal{C}}	
		\newcommand{\DD}{\mathbbm{D}}
		\newcommand{\EE}{\mathbbm{E}}

	\newcommand{\cH}{\mathcal{H}}

	\newcommand{\cK}{\mathcal{K}}	
	\newcommand{\cL}{\mathcal{L}}	
		
		\newcommand{\NN}{\mathbbm{N}}
		
	\newcommand{\cP}{\mathcal{P}}	\newcommand{\PP}{\mathbbm{P}}
		
		\newcommand{\RR}{\mathbbm{R}}

		\newcommand{\VV}{\mathbbm{V}}
	\newcommand{\cW}{\mathcal{W}}	
		\newcommand{\XX}{\mathbbm{X}}
		\newcommand{\YY}{\mathbbm{Y}}
		\newcommand{\ZZ}{\mathbbm{Z}}

	\newcommand{\bF}{\mathbf{F}}

	\newcommand{\bX}{\mathbf{X}}	
	\newcommand{\bY}{\mathbf{Y}}	
	\newcommand{\bZ}{\mathbf{Z}}	
	\providecommand{\bZ}{\mathbf{Z}}

    \newcommand{\ket}[1]{\left\llbracket #1 \right\rrbracket}
    \newcommand{\bbrace}[1]{\left\lbrace #1 \right\rbrace}
    \newcommand{\less}{\lesssim}
    \newcommand{\var}[1]{{#1\textnormal{-var}}}
    \newcommand{\Ldots}{{\scriptscriptstyle\cdots}}
    
	\newcommand{\eps}{\varepsilon}
	\newcommand{\dd}{\mathop{}\!\mathrm{d}}
	
	\newcommand{\norm}[1]{\left\lVert #1\right\rVert}
	\newcommand{\abs}[1]{\left\lvert #1\right\rvert}

	\newcommand{\1}{\mathbbm{1}}

    \newcommand{\indep}{{\perp\!\!\!\perp}} 
    \DeclareMathAlphabet\mathbfcal{OMS}{cmsy}{b}{n}

\newcommand{\pbar}{\lower0.5ex\hbox{$\mathchar'26$}\mkern-11mu \ZZ}
\newcommand{\Ybar}{\lower0.7ex\hbox{$\mathchar'26$}\mkern-10mu Y}

\newcounter{tcbremark}

	\theoremstyle{plain}
		\newtheorem{theorem}{Theorem}[section]
		\newtheorem{corollary}[theorem]{Corollary}
		\newtheorem{lemma}[theorem]{Lemma}
		\newtheorem{proposition}[theorem]{Proposition}

	\theoremstyle{definition}
		\newtheorem{definition}[theorem]{Definition}
		
		\newtheorem{example}[theorem]{Example}
        \newtheorem{assumption}[theorem]{Assumption}
        \newtheorem{remark}[theorem]{Remark}
	
\usepackage{todonotes}

\date{\today}
	\author{Anton Ba\"eza}
	\author{Rémi Catellier}
	\address{Université Côte d'Azur, CNRS, LJAD}
	\email{anton.baeza@univ-cotedazur.fr, remi.catellier@univ-cotedazur.fr}
	\date{\today}
	\title{Gaussian-Driven McKean--Vlasov Rough Differential Equations : Short-Time Well-Posedness via Gaussian Integration by Parts}

\begin{document}

\begin{abstract}
We study rough McKean--Vlasov differential equations driven by a Gaussian
rough path whose covariance has finite mixed $(1,\varrho)$-variation,
with $1\leq\varrho<3/2$. For $2\varrho<p<3$, Gaussian integration
by parts, combined with a rough Duhamel formula, gives finite
$p/2$-variation of the marginal laws in the dual of a space of
smooth test functions. Under suitable coefficient assumptions,
a fixed-point argument in this space of law curves yields
short-time existence and uniqueness. This regularity of the marginal laws places
the time dependence of the vector fields in the complementary
Young regime, so the construction requires only the canonical
geometric rough path lift of the driving process.
\end{abstract}
\maketitle

\tableofcontents
\clearpage

\section{Introduction}

The aim of this paper is to study McKean--Vlasov rough differential
equations whose diffusion coefficient depends jointly on the state
and its law. For a class of Gaussian drivers beyond Brownian
motion, we establish short-time well-posedness using only the
canonical geometric rough path lift of the driving process.

McKean--Vlasov equations, also referred to as mean-field or
distribution-dependent equations, arise naturally in the study
of large interacting systems. We refer in particular to the
seminal works of McKean~\cite{McKean1966} and Kac~\cite{Kac1956},
as well as to the classical expository
treatments~\cite{Sznitman1991,Meleard1996}.
For a review of McKean--Vlasov equations with singular coefficients,
see~\cite{BondiIssoglioRusso2025}, and for their connections with
mean-field games, see~\cite{CarmonaDelarue2018I,CarmonaDelarue2018II}.

To illustrate how the dependence on the law arises, consider a
system of $N$ particles in $\mathbbm R^d$, formally governed by
\begin{equation}\label{eq:intro-particle-kernel}
    \dd x_t^{i,N}
    =\frac1N\sum_{j=1}^N b(x_t^{i,N},x_t^{j,N})\,\dd t
    +\frac1N\sum_{j=1}^N\sigma(x_t^{i,N},x_t^{j,N})\,\dd w_t^i,
    \qquad x_0^{i,N}=x_0^i,
    \quad i=1,\ldots,N.
\end{equation}
The associated mean-field problem concerns the convergence, as
$N\to\infty$, of the empirical measure
\[
    \mu_t^N:=\frac1N\sum_{i=1}^N\delta_{x_t^{i,N}},
\]
together with the asymptotic behaviour of a typical particle
$x_t^{i,N}$. For i.i.d.\ initial data with law $\mu_0$, the
asymptotic independence of any fixed number of particles is
referred to as \emph{propagation of chaos}, a notion introduced
by Kac~\cite{Kac1956}. Recent surveys on the subject
include~\cite{ChaintronDiez2022I,ChaintronDiez2022II}.

When the driving signals $w^i$ are independent Brownian motions,
the classical mean-field theory is well developed in the It\^o
setting~\cite{Sznitman1991,Meleard1996}. To match the geometric
rough path setting used below, we adopt the Stratonovich convention
for the particle system and its limiting equation
\begin{equation}\label{eq:intro-brownian-limit}
    \dd Y_t
    =\widetilde{\mathbbm E}[b(Y_t,\widetilde Y_t)]\dd t
     +\widetilde{\mathbbm E}[\sigma(Y_t,\widetilde Y_t)]
       \circ\dd W_t,
    \qquad Y_0\sim\mu_0.
\end{equation}
Here $\widetilde Y$ denotes an independent copy of $Y$,
$\widetilde{\mathbbm E}$ is expectation over that copy only, and
$W$ is a Brownian motion independent of $Y_0$.

Our interest lies in the limiting equation~\eqref{eq:intro-brownian-limit}
itself when the driving signal is no longer assumed to be a
semimartingale.
We use rough path theory~\cite{Lyons1998,Gubinelli2004,FrizVictoir2010}
and allow for a more general dependence on the law. Omitting the
drift, we consider
\[
    \dd Y_t=V(Y_t,\mu_t)\,\dd \bX_t,
    \qquad \mu_t=\cL(Y_t),\qquad Y_0=x,
\]
where $\mathbf X=(X,\mathbbm X)$ is the canonical geometric
$p$-rough path lift of a Gaussian process $X$, with $2<p<3$.
We do not seek optimal regularity assumptions on the coefficients.
Throughout this introduction, the reader may think of them as
smooth and bounded. The precise assumptions are given in Section~5.

An early contribution is the work of Cass and
Lyons~\cite{Cass_2014}, where rough McKean--Vlasov equations are
studied without dependence on the law in the diffusion coefficient.
In~\cite{bailleulFlowsDrivenRough2015a}, Bailleul investigates a
related framework allowing for dependence on the law in the
diffusion coefficient, obtaining existence under additional
conditional moment assumptions on the driving rough path.

In the additive noise case, the pathwise approach
of~\cite{CoghiDeuschelFrizMaurelli2020,DEUSCHEL20182228}
addresses questions related to propagation of chaos, large
deviations, and precise asymptotics for the empirical measure.
In~\cite{coghiRoughNonlocalDiffusions2021,CoghiNilssenNuskenReich2023},
the authors study McKean--Vlasov equations with common noise driven
by rough paths. Associated nonlocal partial differential equations
are studied in~\cite{coghiRoughNonlocalDiffusions2021,BuginiFrizStannat2025},
extending earlier results in the Brownian
setting~\cite{CoghiFlandoli2016,CoghiGess2019}.

The mixed setting in which the common noise is modelled by a
rough path while the individual noises remain Brownian motions
is studied within the framework of
\emph{rough stochastic differential equations}
in~\cite{frizMcKeanVlasovRoughCommon2025}.
Rough path techniques have also been employed to study
classical Brownian McKean--Vlasov stochastic differential
equations~\cite{CassDosReisSalkeld2020,gess2025random}.

In the present setting, it is the individual signals that are
rough. Allowing the diffusion coefficient to depend on the law
then raises an additional difficulty. The following example,
adapted from~\cite[Section~3.1]{Cass_2014}, illustrates the role
of cross iterated integrals. See also
\cite[Section~3]{CoghiDeuschelFrizMaurelli2020}.

Consider two deterministic weakly geometric $1/p$-H\"older rough
paths $\mathbf w^0$ and $\mathbf w^1$ over $\mathbbm R^d$.
Let $I$ be a Bernoulli random variable with parameter $1/2$,
and define $\mathbf W:=\mathbf w^I$.
For a smooth vector field $\sigma$, solving
$\dd Y_t=\sigma(Y_t)\dd\mathbf W_t$ with $Y_0=x$
amounts to solving two separate equations. Replacing $\sigma(Y_t)$
by $\mathbbm E[\sigma(Y_t)]$ couples the two trajectories, which
must now satisfy
\[
    \dd y_t^i
    =\frac12\bigl(\sigma(y_t^0)+\sigma(y_t^1)\bigr)
      \dd \mathbf w_t^i,
    \qquad y_0^i=x,
    \quad i=0,1.
\]
The Bernoulli variable merely selects one of the two trajectories.
The difficulty is already present at the deterministic level.
Interpreting this system requires a joint lift of $(w^0,w^1)$.
The individual rough paths determine the diagonal blocks of its
second level but do not, in general, determine the off-diagonal
blocks, which formally represent the cross iterated integrals
$\int_s^t(w_r^j-w_s^j)\otimes\dd w_r^i$ for $j\ne i$.

This coupled system is precisely~\eqref{eq:intro-particle-kernel}
with $N=2$, $b=0$ and interaction kernel $(x,y)\mapsto\sigma(y)$.
For general $N$, consider the scalar case with $b=0$ and
independent Brownian motions $w^i=B^i$. The joint Stratonovich
lift is then canonical, and the second-order expansion shows
how its off-diagonal blocks enter the dynamics of each particle.

For a smooth bounded kernel $\sigma$ with bounded derivatives, set
\[
    V(x,\mu):=\int\sigma(x,y)\,\mu(\dd y).
\]
In this case, the Lions derivative of $V$ is given by
$\partial_\mu V(x,\mu)(y)=\partial_y\sigma(x,y)$.
Applying the Stratonovich chain rule to
\[
    V(x_r^{i,N},\mu_r^N)
    =\frac1N\sum_{j=1}^N\sigma(x_r^{i,N},x_r^{j,N}),
\]
we see that differentiating $\sigma$ with respect to its second
variable introduces the increments of all the particles.
Freezing the resulting coefficients at $s$ and integrating
once more against $B^i$, we obtain, in addition to the usual
second-order terms, the following contribution arising from
the dependence on the empirical measure
\[
    \frac1N\sum_{j=1}^N
    \partial_\mu V(x_s^{i,N},\mu_s^N)(x_s^{j,N})
    V(x_s^{j,N},\mu_s^N)
    \int_s^t(B_r^j-B_s^j)\circ\dd B_r^i.
\]
For $j\ne i$, we recognise the Stratonovich counterparts
of the cross iterated integrals needed in the Bernoulli example above.
There are $N-1$ such terms, each carrying a factor $1/N$.
What becomes of their sum as $N\to\infty$? 

There are two complementary ways to approach this question.
The first starts from the structure of the underlying interacting
particle system. In the limiting equation, a natural analogue of
the cross iterated integral involving $B^j$ and $B^i$ for $j\ne i$
is one involving an independent copy of the driving signal and
the signal itself.

The second starts directly from the limiting McKean--Vlasov
equation. In the absence of common noise, the law
$\mu_t=\mathcal L(Y_t)$ is deterministic. Does averaging give
$t\mapsto V(\cdot,\mu_t)$ enough time regularity for the rough
path lift of the individual driving signal to suffice?

The first point of view underlies the probabilistic rough path
framework of Bailleul, Catellier, and
Delarue~\cite{bailleulSolvingMeanField2020,bailleulPropagationChaosMean2021}.
Following Tanaka's idea of viewing a particle system as a
mean-field equation driven by the empirical law of its
inputs~\cite{Tanaka1984}, they incorporate these cross iterated
integrals into a common formulation of the particle system and
the limiting equation.
Together with differential calculus on the space of probability
measures, this gives well-posedness and propagation of chaos under
appropriate regularity and integrability assumptions.

Let us return to a general diffusion coefficient
$V=(V^1,\ldots,V^d)$ and write $Y_{st}:=Y_t-Y_s$.
In this framework, a solution formally satisfies the local expansion
\[
\begin{aligned}
Y_{st}(\omega)\simeq{}&
\sum_i V^i(Y_s(\omega),\mu_s)X^i_{st}(\omega)
\\
&+\sum_{i,j}D_xV^i(Y_s(\omega),\mu_s)
V^j(Y_s(\omega),\mu_s)\mathbbm X^{j,i}_{st}(\omega)
\\
&+\sum_{i,j}\mathbbm E'\!\left[
\partial_\mu V^i(Y_s(\omega),\mu_s)(Y_s(\omega'))
V^j(Y_s(\omega'),\mu_s)
\mathbbm X^{j,i;\indep}_{st}(\omega',\omega)
\right].
\end{aligned}
\]
Here and below, $\simeq$ denotes equality up to higher-order terms.
In the last term, the expectation $\mathbbm E'$ over the independent
copy $\omega'$ plays the role of the empirical average in the
particle expansion, and
\[
\mathbbm X^{j,i;\indep}_{st}(\omega',\omega)
\quad\text{formally represents}\quad
\int_s^t X^j_{sr}(\omega')\,\dd X^i_r(\omega).
\]
This contribution can be of the same rough order as the usual
second-level term. We refer to
\cite{delarue2023exampledrivenintroductionprobabilistic} for a
detailed account of this framework.

We pursue the second approach. Fix a candidate law curve $\mu$
and regard $V_t^i:=V^i(\cdot,\mu_t)$ as time-dependent vector
fields. If these have finite $q$-variation in the required
spatial norms for some $q$ satisfying
\[
    \frac1p+\frac1q>1,
\]
the contribution of their time increments is of higher order.
The usual Davie expansion then takes the form
\[
    Y_{st}\simeq
    \sum_i V_s^i(Y_s)X^i_{st}
    +\sum_{i,j}D_xV_s^i(Y_s)V_s^j(Y_s)
       \mathbbm X^{j,i}_{st}.
\]

Friz, Hocquet, and L\^e~\cite{FHL_RSDE} treat time-dependent
coefficients through stochastic controlled vector fields,
allowing time dependence beyond the complementary Young regime.
Here the complementary Young condition makes this additional
controlled-path structure unnecessary. We follow the
approximate-flow approach of
\cite{bailleulFlowsDrivenRough2015a,AFST_2020_6_29_3_721_0},
which gives direct access to the spatial derivatives of the
solution flow.

The difficulty is therefore to obtain sufficient time regularity
for $V(\cdot,\mu_t)$ when $\mu_t$ is the law of the solution itself.
Let us return to the Brownian example to see where this regularity
might come from.

The It\^o--Taylor expansions of the limiting equation obtained
in~\cite{ChaudruGarcia2015,SunYangZhao2017} involve only the usual
iterated integrals with respect to time and the driving Brownian
motion. The Milstein scheme for the interacting particle system
contains the It\^o counterpart of the term involving
$\partial_\mu V$ in the particle expansion~\cite{KumarNeelima2021}.
Bao, Reisinger, Ren, and Stockinger~\cite{Bao_2021} compare the particle scheme with that
of the limiting equation and show, under their global Lipschitz
assumptions, that this correction vanishes as $N\to\infty$.

Following their heuristic, we examine this cancellation
directly in the limiting Stratonovich equation
$\dd Y_t=V(Y_t,\mu_t)\circ\dd B_t$, with
$\mu_t=\mathcal L(Y_t)$, $Y_0=x$ and
$V(x,\mu)=\int\sigma(x,y)\,\mu(\dd y)$ as above.

For a smooth test function $f$ with bounded derivatives, the
Stratonovich chain rule gives
\[
    \dd f(Y_t)
    =f'(Y_t)V(Y_t,\mu_t)\circ\dd B_t
    =f'(Y_t)V(Y_t,\mu_t)\,\dd B_t
      +\frac12\,\dd [f'(Y)V(Y,\mu),B]_t.
\]
Let $(\widetilde Y,\widetilde B)$ be an independent copy of
$(Y,B)$ and set $F(z,y):=f'(z)\sigma(z,y)$. Since
$[\widetilde Y,B]=0$ and
$\dd [Y,B]_t=V(Y_t,\mu_t)\,\dd t$,
the bracket calculation gives
\begin{align*}
    \dd [f'(Y)V(Y,\mu),B]_t
    &=\dd \widetilde{\mathbbm E}
      \bigl[[F(Y,\widetilde Y),B]_t\bigr]
    \\
    &=\widetilde{\mathbbm E}
      [\partial_1F(Y_t,\widetilde Y_t)]\,
      \dd [Y,B]_t
      +\cancel{\widetilde{\mathbbm E}\!\left[
          \partial_2F(Y_t,\widetilde Y_t)
          \,\dd [\widetilde Y,B]_t
      \right]}
    \\
    &=\left(
        f''(Y_t)V(Y_t,\mu_t)^2
        +f'(Y_t)\partial_xV(Y_t,\mu_t)V(Y_t,\mu_t)
      \right)\dd t.
\end{align*}
Taking expectations removes the martingale term and yields
\[
    \langle\mu_t-\mu_s,f\rangle
    =\frac12\int_s^t\mathbbm E\!\left[
        f''(Y_r)V(Y_r,\mu_r)^2
        +f'(Y_r)\partial_xV(Y_r,\mu_r)V(Y_r,\mu_r)
      \right]\,\dd r.
\]
In particular, choosing $f=\sigma(z,\cdot)$ gives
\[
    \frac{\dd }{\dd t}V(z,\mu_t)
    =\frac12\mathbbm E\!\left[
        \partial_y^2\sigma(z,Y_t)V(Y_t,\mu_t)^2
        +\partial_y\sigma(z,Y_t)
         \partial_xV(Y_t,\mu_t)V(Y_t,\mu_t)
      \right].
\]
The right-hand side is continuous in time, uniformly in $z$,
and the same holds after the required spatial differentiations.
Hence $t\mapsto V(\cdot,\mu_t)$ is continuously differentiable in
the corresponding $C_b^k$ norms.
Writing $V_t:=V(\cdot,\mu_t)$, we may therefore apply the usual
time-dependent Stratonovich chain rule to obtain
\[
    \dd \bigl(V_t(Y_t)\bigr)
    =(\partial_tV_t)(Y_t)\,\dd t
      +\partial_xV_t(Y_t)V_t(Y_t)\circ\dd B_t.
\]
After reintegration, the time derivative contributes an iterated
$\dd t$--$\dd B$ integral. For $1/3<\alpha<1/2$,
integration by parts gives the pathwise estimate
\begin{align*}
    \left|
        \int_s^t\left(\int_s^r(\partial_uV_u)(Y_u)
        \,\dd u\right)\circ\dd B_r
    \right|
    &=\left|\int_s^t(B_t-B_r)(\partial_rV_r)(Y_r)
        \,\dd r\right|
    \\
    &\lesssim [B]_{\alpha;[s,t]}(t-s)^{1+\alpha}.
\end{align*}
Here the implicit constant depends only on
$\|\sigma\|_{C_b^2(\mathbbm R^2)}$.
Since $1+\alpha>1$, the sum of these terms tends to zero as
the mesh of the partition tends to zero.

Freezing the remaining integrand
$\partial_x V_r(Y_r)V_r(Y_r)$ at $r=s$ then gives
the usual second-order expansion
\[
    Y_t-Y_s\simeq V(Y_s,\mu_s)(B_t-B_s)
    +\partial_xV(Y_s,\mu_s)V(Y_s,\mu_s)
      \int_s^t(B_r-B_s)\circ\dd B_r.
\]
The limiting expansion therefore requires no additional
Lions-derivative term at this order. This is consistent with the
Brownian cancellation observed in~\cite{bailleulSolvingMeanField2020}.

What matters in this calculation is that the contribution
of the time increments of $V$ vanishes upon summation.
For more general Gaussian drivers, finite $p/2$-variation
of $t\mapsto V(\cdot,\mu_t)$ already suffices for this
purpose, since
\[
    \frac1p+\frac{1}{p/2}=\frac3p>1.
\]

Under suitable assumptions on $V$, the problem thus
reduces to establishing the same time regularity for
the law curve with respect to an appropriate metric
on the space of probability measures.
A direct Wasserstein bound in terms of the moments of
solution increments need not reveal the gain from averaging.
A natural alternative, which we pursue below, is to estimate
\[
    \langle\mu_t-\mu_s,f\rangle
    =\mathbbm E\bigl[f(Y_t)-f(Y_s)\bigr]
\]
uniformly over a suitable class of smooth test functions.

\subsection{Main strategy}

The basic mechanism can already be seen for a real-valued centered
Gaussian process $X$, with covariance
$R(s,t):=\mathbbm E[X_sX_t]$. Write $X_{st}:=X_t-X_s$.
For $f\in\dot C_b^2$, Taylor's formula gives, before taking expectations,
\[
 f(X_t)-f(X_s)
 = f'(X_s)X_{st}
   + X_{st}^2\int_0^1(1-\theta)f''(X_s+\theta X_{st})\,\dd\theta .
\]
The second term is bounded in absolute value by
$\frac12\|f''\|_\infty |X_{st}|^2$. Taking expectations and applying
Gaussian integration by parts to the first term gives
\[
    \mathbbm E[f(X_t)-f(X_s)]
    =\bigl(R(s,t)-R(s,s)\bigr)\mathbbm E[f''(X_s)]
      +r^f_{st},
\]
where
\[
    |r^f_{st}|
    \leq\frac12\|f''\|_\infty
       \mathbbm E[|X_t-X_s|^2].
\]
For fractional Brownian motion with $H\in(1/3,1/2]$, for example,
\[
    |R(s,t)-R(s,s)|
    =\frac12\bigl|t^{2H}-s^{2H}-(t-s)^{2H}\bigr|
      \leq\frac12|t-s|^{2H}.
\]
Since $\mathbbm E[|X_t-X_s|^2]=|t-s|^{2H}$, we obtain
\[
    \|\mathcal L(X_t)-\mathcal L(X_s)\|_{(\dot C_b^2)^*}
    \lesssim |t-s|^{2H}.
\]
Thus, given a law path $\mu$ with the required complementary Young
regularity in such a dual space, we will try to apply the same principle to the
solution of
\[
    \dd Y_t^\mu=V(Y_t^\mu,\mu_t)\dd \mathbf X_t,
    \qquad Y_0^\mu=x,
\]
and then seek a fixed point for
$\mu\mapsto(\mathcal L(Y^\mu_t))_{t\in[0,T]}$.
Throughout, $X$ is a continuous Gaussian process on $[0,T]$ with
independent, identically distributed centered components. We first
consider a covariance $R$ of finite two-dimensional
$\varrho$-variation, with $\varrho\in[1,3/2)$, and choose
\[
    2\varrho<p<3,
    \qquad q=\frac p2.
\]
First, we observe that the time regularity of a candidate law path
transfers to the coefficient through a duality estimate. For example, if
\[
    V(x,\mu)=\int_{\mathbbm R^d}\sigma(x,y)\,\mu(\dd y),
    \qquad V_t^\mu(x):=V(x,\mu_t),
\]
then, writing $D_x^\beta$ for the $\beta$th Fréchet derivative in $x$
and $D_x^0$ for the identity, we obtain by integration against
$\mu_t-\mu_s$, for each order with finite right-hand side,
\[
\begin{aligned}
    \sup_x|D_x^\beta V_t^\mu(x)-D_x^\beta V_s^\mu(x)|
    &=\sup_x
      \bigl|\langle \mu_t-\mu_s,D_x^\beta\sigma(x,\cdot)\rangle\bigr|
    \\
    &\leq\sup_x\|D_x^\beta\sigma(x,\cdot)\|_{\dot C_b^3}
       \|\mu_t-\mu_s\|_{(\dot C_b^3)^*}.
\end{aligned}
\]
Thus finite $q$-variation of $\mu$ in this dual norm yields finite
$q$-variation of $V^\mu$ in the required functional norm.
For nonlinear measure dependence, the flat derivative of $D_x^\beta V$
is a kernel in the integration variable such that
\[
 D_x^\beta V(x,m')-D_x^\beta V(x,m)
 =\int_0^1\left\langle m'-m,\frac{\delta}{\delta m}D_x^\beta V
   (x,(1-\lambda)m+\lambda m')\right\rangle\,\dd\lambda .
\]
The regularity and growth conditions are given in
Section~\ref{sec:flat-derivative}.

Secondly, the first-order expansion of the frozen-law solution gives
\[
    \mathbbm E[f(Y_t^\mu)-f(Y_s^\mu)]
    =\sum_i\mathbbm E\!\left[
       (V_s^{\mu,i} f)(Y_s^\mu)X^i_{st}\right]
      +\mathcal R^{\mu,f}_{st},
\]
where $V_s^{\mu,i} f:=Df\,V_s^{\mu,i}$ and
$\mathcal R^{\mu,f}_{st}$ is a remainder of second rough order.

Writing $D$ for the Malliavin derivative and using that $X^i_{st}$
belongs to the first Wiener chaos, Gaussian integration by parts
and the chain rule formally give
\[
    \mathbbm E\!\left[(V_s^{\mu,i} f)(Y_s^\mu)X^i_{st}\right]
    =\mathbbm E\!\left[
       D_x(V_s^{\mu,i} f)(Y_s^\mu)
       \langle DY_s^\mu,DX^i_{st}\rangle_{\mathcal H^X}
       \right].
\]
Here $\mu$ is held fixed, and the pairing is taken in each component
of $Y_s^\mu$. The derivative $DX^i_{st}$ is deterministic and,
under the identification with the Cameron--Martin space, corresponds
to the path
\[
    R^{st,i}_r
    :=\mathbbm E[X^i_{st}X_r]
    =\bigl(R(r,t)-R(r,s)\bigr)e_i.
\]
We then use the Duhamel formula, namely
\[
    \langle DY_s^{\mu,a},k\rangle_{\mathcal H^X}
    =\sum_i\int_0^s [J^\mu_{s\leftarrow r}
               V^i(Y_r^\mu,\mu_r)]^a\dd k^i_r, \quad \forall a\in\bbrace{1,\dots,d},
    \quad \forall k\in\mathcal H^X,
\]
where the complementary Young regularity of Cameron--Martin paths
makes the integral well defined, and $J^\mu_{s\leftarrow r}$ denotes
the spatial Jacobian of the flow from $r$ to $s$, evaluated along
the solution.

Hence, naming
\[
    R^{st}_r:=R(r,t)-R(r,s),
    \qquad
    K^{\mu,i}_{s,r}:=
      J^\mu_{s\leftarrow r}V^i(Y_r^\mu,\mu_r),
\]
we can remark, under the covariance condition above, that a simple Young's inequality bounds the integral against $R^{st}$ using the $p$-variation norm
of $K^{\mu,i}_{s,\cdot}$. For computational ease, we assume from now
on that $R$ has finite mixed $(1,\varrho)$-variation, which allows us
to use only the supremum norm. This stronger condition is satisfied
by a broad class of Gaussian processes; see \cite{Friz_2016}.
Indeed, the covariance control
\[
    w_R(s,t):=
    V_{(1,\varrho)}
       \bigl(R;[0,T]\times[s,t]\bigr)^{\varrho}
\]
therefore satisfies
\[
    \llbracket R^{st}\rrbracket_{\var{1};[0,s]}
    \leq w_R(s,t)^{1/\varrho}.
\]
Consequently,
\begin{equation*}
\begin{aligned}
    \bigl|\langle\mathcal L(Y_t^\mu)-\mathcal L(Y_s^\mu),f\rangle\bigr|
    &\lesssim \|f\|_{\dot C_b^2}
      \sum_i\mathbbm E\!\left[
        \|K^{\mu,i}_{s,\cdot}\|_{\infty;[0,s]}\right]
      w_R(s,t)^{1/\varrho}
      +|\mathcal R^{\mu,f}_{st}|.
\end{aligned}
\end{equation*}
Combining this with the remainder estimate and the Gaussian moment
bounds, knowing that $\varrho<p/2$, yields
\[
    \mathcal L(Y^\mu_\cdot)
    \in \cC^{\var{p/2}}\bigl([0,T];(\dot C_b^2)^*\bigr).
\]

In either covariance regime, the main difficulty remains the
exponential dependence of the Jacobian estimates on the data.
More precisely, the local accumulated count appearing in the
exponential bound also depends on the $p/2$-variation in time of
$V^\mu$, and hence on that of $\mu$.
The Gaussian integrability estimates of
\cite{Cass_2013}, combined with the control comparisons established
here, provide the required moment bounds uniformly on bounded sets
of candidate law trajectories. They allow us to close the fixed point
on a sufficiently short interval. However, these estimates do not
by themselves provide a closed global a priori bound on the variation
of the law.

We can now summarize our main result, precise statements and proofs may be found in Section~\ref{sec : GMcKVls eq app}.
\begin{theorem}
Under the Gaussian assumptions above, let $\mathbf X$ denote the
canonical geometric $p$-rough-path lift of $X$, and suppose that
$V$, defined on $\mathbbm R^d\times\mathcal P_\eta(\mathbbm R^d)$
with $\eta\geq1$, is sufficiently regular.
Then there exists a deterministic time $T^*\in(0,T]$, independent of
$x\in\mathbbm R^d$, such that
\[
    \dd Y_t=V(Y_t,\mu_t)\dd \bX_t,
    \qquad Y_0=x,
    \qquad \mu_t=\mathcal L(Y_t),
\]
has a unique solution among those whose marginal laws belong to
$\mathcal P_\eta(\mathbbm R^d)$ and satisfy
\[
    \mu\in \cC^{\var{p/2}}
       \bigl([0,T^*];(\dot C_b^3)^*\bigr).
\]
\end{theorem}

The deterministic analysis is developed within the flow-based
framework introduced in \cite{bailleulFlowsDrivenRough2015a}.
We establish estimates for the flow and its spatial derivatives,
their dependence on the vector fields, and differentiability with
respect to complementary Young perturbations. The latter identifies
the Malliavin derivatives used in the Gaussian integration-by-parts
argument. Together with standard Gaussian rough-path results and
Malliavin calculus, see \cite{Cass_2013,nualart2006malliavin}, these
estimates lead to the law regularity and stability bounds, and finally
to the fixed-point construction.

The paper is organized as follows.
Section~\ref{sec : notation} introduces the notation and analytic framework.
Section~\ref{sec : flow intro} constructs the deterministic solution flows and
establishes their stability estimates and the Duhamel formula.
Section~\ref{sec : gaussian intro} applies Gaussian integration by parts to obtain
regularity and stability estimates for the associated law curves.
Section~\ref{sec : GMcKVls eq app} specifies the assumptions on the measure-dependent
coefficients and proves short-time well-posedness by a fixed-point
argument.
\section{Definitions and notations}\label{sec : notation}
We collect the definitions and properties used in the sequel. For background
on controls and variation spaces we refer to \cite[Chapter~5]{FrizVictoir2010}.
For a Banach space $(E,|\cdot|_E)$, write $C_TE:=C([0,T];E)$.
For $g\in C_TE$ and an interval $I\subseteq[0,T]$, we write
\[
    \norm{g}_{\infty;I}
    :=\sup_{r\in I}|g_r|_E.
\] 
For $0\leq s\leq t\leq T$, set
$\Delta_{s,t}:=\{(u,v)\in[s,t]^2:u\leq v\}$ and $\Delta_t:=\Delta_{0,t}$.
Write $C_{\Delta_{s,t}}E:=C(\Delta_{s,t};E)$ and
$C_{\Delta_t}E:=C(\Delta_t;E)$ for the corresponding spaces of continuous functions.

\subsection{Controls and space of finite $p$-variation norms}
We begin with partitions of time interval.
\begin{definition}
  Let $(s, t) \in \Delta_T .$ The set $\pi$ is a \emph{partition} of $[s,
  t]$ if there exists $N \ge 1$ and a sequence $s = t_0 < t_1 < \cdots <
  t_N = t$ such that
  \[ \pi = \{ (t_i, t_{i + 1}), i \in \{ 0, \cdots, N - 1 \} \} . \]
  The mesh (radius) of $\pi$ is defined as the following quantity :
  \[ | \pi | = \underset{i \in \{ 0, \cdots, N - 1 \}}{\sup} | t_{i + 1} - t_i
     | . \]
  The set of all partitions of $[s, t]$ is denoted by $\Pi ([s, t])$. Finally
  we say that a sequence $(\pi_n)_{n \ge 0}$ of partitions of $[s, t]$
  is refining if every endpoint of $\pi_n$ is an endpoint of $\pi_{n+1}$.
\end{definition}

Instead of working with H{\"o}lder spaces (in time), it is rather interesting
to work with space of finite $p$-variation, which is define below :

\begin{definition}
 Let $p \ge 1$. We say that a
  continous function $x : \Delta_T \rightarrow E$ has finite $p$-variation,
  and we write $x \in \cC^{\var{p}} (\Delta_T ; E)$ if for all $s<t$ we have
  \[ \| x \|_{\var{p};[s,t]} := \left( \underset{\pi \in \Pi
     ([s, t])}{\sup} \left( \sum_{(u, v) \in \pi} | x_{u, v} |^p \right)
     \right)^{\frac{1}{p}} < + \infty . \]
  A continuous function $y : [0, T] \rightarrow E$ is of finite $p$-variation
  if $\Delta_T \ni (s, t) \mapsto \delta y_{s t} := y_t - y_s$ is of finite
  $p$-variation. Let us
  \[ \llbracket y \rrbracket_{\var{p};[s,t]} := \| \delta y
     \|_{\var{p};[s,t]} \quad  \text{ and } \quad \| y \|_{\var{p};[s,t]} := \abs{y_s} + \llbracket y
     \rrbracket_{\var{p};[s,t]} \]
\end{definition}
For a proof of the following proposition, see
\cite[Chapter~5]{FrizVictoir2010}.
\begin{proposition}
  Let $p \ge 1$. The spaces \label{prop:embeddings-pvar}
  \[ \cC^{\var{p}}_TE:= \left\{ y \in C_TE \ : \  \| y \|_{\var{p};[0,T]} < + \infty \right\} \]
  and
  \[ \cC^{\var{p}}_{\Delta_{T}}E = \left\{ x \in C_{\Delta_T}E \ : \  \| x \|_{\var{p};[0,T]} < + \infty \right\} \]
  endowed respectively with the norms $\| \cdot \|_{\var{p};[0,T]}$ and $\| \cdot \|_{\var{p};[0,T]}$ are Banach spaces.
  Furthermore, for $1 \le p < p'$, $\cC^{\var{p}}_TE$ (respectively $\cC^{\var{p}}_{\Delta_T}E$) is
  continuously embedded in $\cC^{\var{p'}}_TE$
  (respectively $\cC^{\var{p'}}_{\Delta_T}E$).
\end{proposition}

\begin{definition}
  A continuous function $w : \Delta_T \mapsto \RR_+$ is called a
  control if $w (t, t) = 0$ and for $(s, u), (u, t) \in \Delta_T$,
  \[ w (s, u) + w (u, t) \le w (s, t) . \]
\end{definition}

We recall basic properties about controls. We refer to \cite{FrizVictoir2010} for details about it.

\begin{proposition}
  Let $x \in \cC^{\var{p}}_{\Delta_T}E$, then
  \[ \Delta_T \ni (s, t) \mapsto w (s, t) = \| x \|_{\var{p};[s,t]}^p \]
  is a control and for all $(s, t) \in \Delta_T$
  \[ | x_{s, t} |_E \le w (s, t)^{\frac{1}{p}} . \]
  Furthermore, if $w'$ is another control such that for every $(s, t) \in
  \Delta_T$ $| x_{s, t} |_E \le w' (s, t)^{\frac{1}{p}}$, then
  \[ \| x \|_{\var{p};[s,t]} \le w' (s,
     t)^{\frac{1}{p}} . \]
\end{proposition}

In the following we will use controls coming from different estimations. The following lemma allows us to properly mix controls while keeping the same properties, once again we refer to \cite{FrizVictoir2010}.

\begin{lemma}\label{lemma : product}
    Given two controls $w_1,w_2$ and $\alpha,\beta\geq0$, such that $\alpha+\beta\geq1$, the map
    \begin{align*}
        \Delta_T&\longrightarrow\RR_+\\
        (s,t)&\longmapsto w(s,t):=w_1^\alpha(s,t)w_2^\beta(s,t)
    \end{align*}
    is also a control.
\end{lemma}

\begin{remark}\label{rem : combination controls}
Let $w_1,\ldots,w_m$ be controls and
$\alpha\in(0,1]$. Then
\[
    w
    :=
    \left(\sum_{j=1}^mw_j^\alpha\right)^{1/\alpha}
\]
is also a control. Indeed, the reverse Minkowski
inequality gives, for $s\le u\le t$,
\begin{align*}
    w(s,t)
    &\ge
    \left(
        \sum_{j=1}^m
        \bigl(w_j(s,u)+w_j(u,t)\bigr)^\alpha
    \right)^{1/\alpha}
    \\
    &\ge w(s,u)+w(u,t).
\end{align*}
Continuity and vanishing on the diagonal are immediate.
\end{remark}

Given a control, it is quite interesting to have a dense sequence adapted to it, in the following sense. In order to be as self-contained as possible we give here a proof

\begin{proposition}
  \label{proposition : dyadic partition}Let $w$ be a control with $w(u,v)>0$
  whenever $u<v$, and let $0\le s<t\le T$.
  There exists a refining sequence of partitions
  \[ \pi^n_{w ; [s, t]} = \{ (t^n_k, t^n_{k + 1}), k \in \{ 0, \cdots, 2^n-1 \}
     \} \]
  such that for all $k \in \{ 0, \cdots, 2^n - 1 \}$
  \[ t^{n + 1}_{2 k} = t^n_k, \quad w (t^{n + 1}_{2 k}, t^{n + 1}_{2 k + 1})
     \vee w (t^{n + 1}_{2 k + 1}, t^{n + 1}_{2 (k + 1)}) \le \frac{1}{2}
     w (t^n_k, t^n_{k + 1}) . \]
  Finally, let us define
  \[ \DD_{w ; [s, t]} = \{ t^n_k, n \ge 0, k \in \{ 0, \cdots,
     2^n \} \}. \]
  The set $\DD_{w;[s,t]}$ is dense in $[s,t]$.
\end{proposition}
\begin{proof}
  Let us define $t^0_0 = s$, $t^0_1 = t$ and suppose that for $n \ge 0$,
  $(t^n_k)_{k \in \{ 0, \cdots, 2^n \}}$ is constructed. Let us take $t^{n +
  1}_{2 k} = t^n_k$ for all $k \in \{ 0, \ldots, 2^n \}$ and
  \[ t^{n + 1}_{2 k + 1} = \inf \left\{ v \in [t^n_k, t^n_{k + 1}] : w (t^n_k,
     v) \ge \frac{1}{2} w (t^n_k, t^n_{k + 1}) \right\} . \]
  Since $w$ is continuous, we have $w (t^{n + 1}_{2 k}, t^{n + 1}_{2 k + 1}) =
  \frac{1}{2} w (t^n_k, t^n_{k + 1})$. Furthermore, thanks to the
  super-additivity of the control,
  \[ \frac{1}{2} w (t^n_k, t^n_{k + 1}) + w (t^{n + 1}_{2 k + 1}, t^{n + 1}_{2
     (k + 1)}) = w (t^{n + 1}_{2 k}, t^{n + 1}_{2 k + 1}) + w (t^{n + 1}_{2 k
     + 1}, t^{n + 1}_{2 (k + 1)}) \le w (t^n_k, t^n_{k + 1}), \]
  this gives $w (t^{n + 1}_{2 k + 1}, t^{n + 1}_{2 (k + 1)}) \le
  \frac{1}{2} w (t^n_k, t^n_{k + 1})$ and proves the existence of the dyadic
  like partition.
  
  By induction, we have that
  \[ w (t^n_k, t^n_{k + 1}) \le 2^{- n} w (s, t) . \]
  Let
  \[ \delta_n = \sup \{ | v - u | : (u, v) \in \Delta_{s,t}, w (u, v)
     \le 2^{- n} w (s, t) \} . \]
  Let $(u, v) \in \Delta_{s,t}$ such that $w (u, v) \le 2^{- (n + 1)}
  w (s, t) \le 2^{- n} w (s, t)$. Hence $| u - v | \le \delta_n$
  and by taking the supremum, $\delta_{n + 1} \le \delta_n$. Suppose
  that there exists $\delta > 0$ such that $\delta_n \searrow \delta$. It
  means there exists $n_0 \ge 0$ such that for all $n \ge n_0$,
  $\frac{\delta}{2} < \delta_n < \frac{3 \delta}{2}$. Hence for all $n
  \ge n_0$, there exists $(u_n, v_n) \in \Delta_{s,t}$ such that $w
  (u_n, v_n) \le 2^{- n} w (s, t)$ and $| v_n - u_n | >
  \frac{\delta}{2}$. Since $(v_n)_n$ and $(u_n)_n$ are bounded sequence, we
  can extract convergeing subsequences, still denoting by $(u_n)_n$ and
  $(v_n)_n$ which converge toward $u \in [s, t]$ (respectively $v \in [s,
  t]$). Furthermore, $| u_n - v_n | \ge \delta / 2$, implying that $| u
  - v | \ge \delta / 2$. Furthermore, since $w$ is continuous, $w (u, v)
  \leftarrow w (u_n, v_n) \le 2^{- n} w (s, t) \rightarrow 0$. And $w
  (u, v) = 0$ and $u = v$, which is not possible, unless $\delta = 0$.
  
  We have just proved that $\delta_n \rightarrow 0$ and that $| \pi^n_{w ; [s,
  t]} | \le \delta_n$. Now, take $r \in [s, t]$, $\eps > 0$ and
  take $n \ge 0$ such that $\delta_n \le \frac{\eps}{2}$.
  Necessarely, there exists $k \in \{ 0, \cdots, 2^n \}$ such that $t^n_k \in
  (r - \eps, r + \eps) \cap [s, t]$, which proves that
  $\DD_{w ; [s, t]}$ is dense in $[s, t]$.
\end{proof}
\subsection{Level 2 rough paths}

We recall here some basic facts about level-two rough
paths and their topology.

\begin{definition}
    For a given $2\leq p<3$ we define the space of \textit{weakly  geometric $p$-rough path} $WG\Omega_p(\RR^d)$, elements of the form
    \begin{align*}
        \Delta_T&\longrightarrow \RR^d\oplus\left(\RR^d \right)^{\otimes 2}\\
        (s,t)&\longmapsto \bX_{st}:=\left(X_{st},\XX_{st}\right),
    \end{align*}
    where the components satisfy the following \textit{analytic conditions} 
    \begin{align*}
        X\in\cC^{\var{p}}_{\Delta_T}, \ \ \XX\in\cC^{\var{p/2}}_{\Delta_T},
    \end{align*}
    together with \textit{Chen's relations}, for $s<u<t$,
    \begin{align*}
        X_{st}=X_{su}+X_{ut},\qquad \XX_{st}-\XX_{su}-\XX_{ut}=X_{su}\otimes X_{ut},
    \end{align*}
    and the \textit{weakly geometric} condition
    \begin{align*}
        S(\XX_{st})=\frac{1}{2}X_{st}\otimes X_{st}. \ \ \
    \end{align*}
    \end{definition}
    Here $S$ and $A$ denote the symmetric and antisymmetric parts, respectively, given by
    \begin{align*}
        S(\XX_{st})^{kl}:=\frac{\XX^{kl}_{st}+\XX_{st}^{lk}}{2} \ \ \mbox{ and}\ \ A(\XX_{st})^{kl}:=\frac{\XX^{kl}_{st}-\XX_{st}^{lk}}{2}.
    \end{align*}
    
    If $x_t-x_s=X_{st}$, for a path $x:[0,T]\to \RR^d$ we say that $\bX$ is a rough path above of $x$.
    
When $\bX\in WG\Omega_p$ we define its associated homogeneous control 
\begin{align*}
    w_\bX(s,t)^\frac{1}{p}:=\norm{\bX}_{\var{p};[s,t]}:=\norm{X}_{\var{p};[s,t]}+\left(\norm{\XX}_{\var{p/2};[s,t]}\right)^{\frac{1}{2}}
\end{align*}
Subsequently one can also define a control for the difference of two \textit{weakly geometric $p$-rough paths}, namely 
\begin{align*}
    w_{\bX-\bY}(s,t)^\frac{1}{p}:=\norm{\bX-\bY}_{\var{p};[s,t]}:=\norm{X-Y}_{\var{p};[s,t]}+\left(\norm{\XX-\YY}_{\var{p/2};[s,t]}\right)^{\frac{1}{2}}
\end{align*}
\begin{proposition}
    $WG\Omega_p(\RR^d)$ equip with the metric 
    \begin{align*}
        (\bX,\bY)\mapsto\norm{\bX-\bY}_{\var{p};[0,T]}
    \end{align*}
    is a complete metric space.
\end{proposition}

\subsection{Functional spaces}

Let $E$ and $F$ be Banach spaces. For $n\in\mathbbm{N}^*$, we denote by
$C^n(E;F)$ the space of maps $f:E\to F$ which are $n$ times continuously
Fréchet differentiable.

We denote by $C_b^n(E;F)$ the space of functions $f\in C^n(E;F)$ such that
$f$ and all its derivatives up to order $n$ are bounded, endowed with the norm
\[
    \|f\|_{C_b^n}
    :=
    \sum_{k=0}^n \|D^k f\|_\infty,
\]

We also introduce the weighted space $\dot C_b^n(E;F)$,
consisting of functions $f\in C^n(E;F)$ with at most linear
growth and bounded derivatives of orders $1,\ldots,n$,
endowed with the norm
\[
    \|f\|_{\dot C_b^n}
    :=
    \sup_{x\in E}\frac{\abs{f(x)}}{1+\abs{x}}
    +
    \sum_{k=1}^n \|D^k f\|_\infty<\infty.
\]

Clearly,
\[
    C_b^n(E;F)\subset \dot C_{b}^n(E;F).
\]
When $E=\mathbbm{R}^d$ and $F= \RR$, we simply write $C_b^n$ and
$\dot C_{b}^n$.

All finite spatial regularity indices used below are integers.

For $g:E\to F$, define its Lipschitz seminorm by
\[
    \llbracket g\rrbracket_{\mathrm{Lip};E}
    :=\sup_{x\ne y}\frac{|g(x)-g(y)|_F}{|x-y|_E}.
\]
For a time-dependent map $G:I\times E\to F$, with $I\subseteq[0,T]$, write
\[
    \norm{G}_{\infty;I\times E}:=\sup_{r\in I}\norm{G_r}_\infty,
    \qquad
    \llbracket G\rrbracket_{\mathrm{Lip};I;E}
    :=\sup_{r\in I}\llbracket G_r\rrbracket_{\mathrm{Lip};E}.
\]
We omit $E$ when the spatial domain is clear. For
$C_b^kE:=C_b^k(E;E)$ we write $C_TC_b^kE:=C([0,T];C_b^kE)$.

\smallskip
\noindent\textit{Time-dependent vector fields.}

\begin{assumption}\label{assumption : vector field reg}
    Let $q\geq 1,k\geq 1,M>0$ and $V:=(V^1,\dots,V^d)$ where each coordinate is in $C_TC^k_bE$ and such that, for all $s\leq t$ 
    
    \begin{align*}
        w_V(s,t):=\llbracket V\rrbracket ^{q}_{\var{q};[s,t];C_b^kE}:=\sum_{i=1}^d\left(\sup_{\pi\in\Pi([s,t])}\sum_{(t_j,t_{j+1})\in\pi}\norm{\delta V_{t_j t_{j+1}}^i}_{C^k_bE}^{q}\right)<\infty,
    \end{align*}
    and
    \begin{align*}
       \norm{V}_{C_TC^k_bE}:=\sum_{i=1}^d\norm{V^i}_{C_TC^k_bE}\leq M.
    \end{align*}
\end{assumption}
In the same manner as in \cite{bailleulFlowsDrivenRough2015a}, for $E=\RR^d$, we identify $V^i$ as a first order differential operator, i.e.
\begin{align*}
    V^i: C^1(\RR^d;\RR^m)&\to C(\RR^d;\RR^m)\\
    f&\mapsto V^if
\end{align*}
with, for all $x\in\RR^d$, $V^if(x):=Df(x)V^i(x)$. Furthermore we recall the definition of the Lie bracket of two $C^1$ vector field,
\begin{align*}
    \left[V^i,V^j\right]:=V^iV^j-V^jV^i.
\end{align*}
A classical fact is that the Lie bracket of two vector fields is again a first-order differential operator: there exists a (unique) vector field $W$ such that, for every smooth function $g$,
\[
\left[V^i,V^j\right]\,g = Wg.
\]
Consequently, the bracket extends naturally as an operator acting on $C^1$ functions.

In the Euclidean setting, a direct computation yields
\[
W(x)=DV^j(x)\,V^i(x)-DV^i(x)\,V^j(x).
\]
Moreover, applying a vector field to the identity map recovers the vector field itself, i.e.
\[
V^i\mathrm{\mathrm{id}}(x)=V^i(x).
\]
Therefore,
\[
W(x) = [V^i,V^j]\,\mathrm{\mathrm{id}}(x).
\]
By a mild abuse of notation, we often identify the vector field $W$ with the bracket and write
\[
[V^i,V^j](x) := W(x).
\]
Finally, if $A$ and $B$ are nonnegative quantities, we write
\[
A \lesssim B
\]
to mean that there exists a constant $C>0$ such that $A \leq C\,B$.
When the implicit constant is allowed to depend only on a parameter (or collection of parameters) $\xi$,
we write
\[
A \lesssim_{\xi} B \quad\text{or equivalently}\quad A \le C_{\xi}\,B,
\]
where $C_{\xi}>0$ depends only on $\xi$ (and on no other quantities under consideration).

\begin{remark}\label{remark : reg derivation}
    Moreover, given $V$ satisfying assumption \ref{assumption : vector field reg}, then for a given $f\in\dot C^\ell_b$, one have more precisely that $V^if\in C_b^{\ell\wedge(k+1)-1}$, with
    \begin{align*}
        \norm{V^i f}_{ C^{\ell\wedge(k+1)-1}_b}\less_{M,\ell \wedge (k+1)}\norm{f}_{\dot C^\ell_b} \quad \forall i \in \bbrace{1,\cdots,d}.
    \end{align*}
\end{remark}
The constant indeed depends only on the number of derivatives taken, through $\ell$ and $k+1$. After applying the product rule, we obtain a finite sum of terms; the number of terms depends only on the size of this sum, hence only on the number of derivatives.

    Moreover, the constant may be chosen non-decreasing with respect to the differentiation order: it increases when more derivatives are taken, since the product rule produces more terms.

    We will keep this dependence in mind in what follows and will not write it explicitly. Indeed, throughout the remainder of the paper, these parameters will be uniformly bounded above by a sufficiently large constant, so their contribution can be absorbed into the generic constants.
    
\section{Flows driven by a perturbed weakly geometric $p$-rough path}\label{sec : flow intro}

We first study rough differential equations with prescribed
time-dependent vector fields of complementary Young
regularity. We construct their solution flows and establish
stability with respect to the vector fields and
differentiability with respect to a Young perturbation
of the driver. In the McKean--Vlasov application below, the time
dependence of the vector fields will come from a
prescribed law curve, while the Young perturbations
will correspond to Cameron--Martin translations
of the Gaussian driver.

From \cite{bailleulFlowsDrivenRough2015a}, let $2< p <3,$ set $q\geq1$ such that \textit{complementary young regularity} holds with $p$, i.e. 
\begin{align*}
    \frac{1}{p}+\frac{1}{q}>1.
\end{align*}
Take $\textbf{X}\in WG\Omega_p(\RR^d)$, $h\in\cC_T^{\var{q}}$ and the a family of vector field $V:=(V^i)_{1\leq i\leq d}$ satisfying Assumption \ref{assumption : vector field reg} with $k\ge 2$. For all $0\leq s\leq t \leq T$ set $\phi_{st}(x)$, the \textit{approximate flow}, to be the time $1$ evaluation map of the following ordinary differential equation 

\begin{align*}
    \dot y_r(x)=\sum_{i=1}^d \left(X^i_{st}+\delta h^i_{st}\right)V^i_s(y_r(x))+\frac{1}{2}\sum_{l,k=1}^d\XX_{st}^{lk}\left[V_s^l,V_s^k\right](y_r(x)), \ \ \ y_0(x)=x
\end{align*}
i.e. $\phi_{st}(x):=y_1(x)$. With abuse of notation we will consider $y_r$ itself to be as a map. Remaking that Assumption \ref{assumption : vector field reg} allows us to make sense of the previously mentioned ODE, in the sense of global well-posedness (existence and uniqueness of a global solution).

\begin{definition}\label{definition : def 1}
We say that $\varphi$ is a solution flow to the perturbed
time-dependent rough differential equation
\begin{equation}\label{eq: GdMck-Vlsv}
    \dd \varphi_t = V_t(\varphi_t)\dd(\mathbf X+h)_t
\end{equation}
if, for every $0\leq s\leq u\leq t\leq T$,
\[
    \varphi_{st}=\varphi_{ut}\circ\varphi_{su},
\]
and if there exist an exponent $a>1$ and a constant $C>0$,
both independent of $\mathbf{X}$ and $h$, a control $w$
and a constant $\varepsilon>0$ (both possibly depending on
$\mathbf{X}$ and $h$) such that
\begin{align*}\label{eq : solution}
    \norm{\varphi_{st}-\phi_{st}}_\infty\leq Cw^a(s,t)
\end{align*}
whenever $w(s,t)\leq \varepsilon$.
\end{definition}
The idea is that, for a partition
$\pi=\{s=t_0<\cdots<t_n=t\}$, we will approximate
$\varphi_{st}$ by the compositions
$\phi^\pi_{st}:=\phi_{t_{n-1}t_n}\circ\cdots\circ\phi_{t_0t_1}$.
This is the principle underlying the nonlinear sewing lemma.

\begin{remark}
Definition~\ref{definition : def 1} imposes the composition property
without requiring invertibility, and thus describes
a semiflow. Invertibility can be addressed by
constructing the corresponding backward flow;
see~\cite{catellierRegularizationNoiseRough2024} for further details.
We do not pursue this here and retain the terminology
``solution flow'' throughout.
\end{remark}
\begin{remark}
Setting $h=0$ recovers the usual flow-based approach to rough differential equations of \cite{bailleulFlowsDrivenRough2015a}, now in a
$p-$variational framework and with young complementary time dependent coefficients (already seen in \cite{AFST_2020_6_29_3_721_0} in the H{\"o}lder setting). The reader may object that the perturbed equation should be written in such a manner
\begin{align*}
    \dd \varphi_t=V_t(\varphi_t)\dd (T_h\bX)_t.
\end{align*}
Meaning that the expected second level (rough path lift) above $X+h$ should not only be $\XX$ but 
\begin{align*}
    \XX_{st}+\int_s^t X_{sr}\dd h_r +\int_s^t \delta h_{sr}\dd X_{r} +\int_s^t \delta h_{sr}\dd h_r,
\end{align*}
and therefore should be seen in this approximate flow. First we remark that in the previous line the emergent integral are well defined, indeed by assuming the variational regularity of $h$ to be in a complementary young regime (w.r.t. $X$) one can canonically define them via the use of Young integration \cite[Theorem 9.33]{FrizVictoir2010}. We affirm that this reduction will not change the resulting flow, see \cite[Proposition 6]{brault2021nonlinearsewinglemmaii} for more details.
\end{remark}

\begin{remark}\label{remark : non linear rough flow}
There are two ways to incorporate the time dependence
of the vector fields. Here we freeze $V$ at the left
endpoint of each interval and sew the resulting
approximate maps, as in \cite{AFST_2020_6_29_3_721_0}.
Alternatively, one could integrate the vector fields
against $X$ by Banach-valued Young integration and
construct a compatible nonlinear second level using
its rough path lift $\mathbf X$, following the approach
of \cite{coghiRoughNonlocalDiffusions2021}.
The equation could then be interpreted within the
rough-flow framework of \cite{bailleulRoughFlows2019}.
Standard Young estimates, together with the perturbation
results of Brault--Lejay
\cite{brault2021nonlinearsewinglemmaii}, show that this
construction would yield the same sewn flow.

This alternative introduces unnecessary additional
structure in the present setting. Working directly
with the original rough path and frozen coefficients
keeps their Young interaction explicit and makes
the dependence on perturbations easier to track.
\end{remark}

We shall use the following control to estimate the increments of $h$
and of the driving rough path on the same interval.
 \begin{definition}
        \begin{align*}
            w_{\bX,h}(s,t):=\llbracket h\rrbracket_{\var{q};[s,t]}^q+\norm{\bX}^p_{\var{p};[s,t]}.
        \end{align*}
    \end{definition}
    \subsection{Algebraic structure and analytic properties of the differential operators}
The following operators give the first- and second-order terms of the
expansion of $f\circ\phi_{st}$.
\begin{definition}
    \begin{align*}  
        L^{1,h}_{st}f:=\sum_{i}\cL^{i,h}_{st}f&:=\sum_{i}\left(X^i_{st}+\delta h^i_{st}\right)\left(V_s^if\right), \ \ L^2_{st}f:=\sum_{k,l}\cL^{k,l}_{st}f:=\sum_{k,l}\XX^{kl}_{st}\left(V^{k}_sV_s^lf\right)\\
        &[L]^2_{st}f:=\sum_{k,l}[\cL]^{k,l}_{st}f:=\sum_{k,l}\XX^{kl}_{st}\left(\left[V^{k}_s,V_s^l\right]f\right).
    \end{align*}
\end{definition}

The bracket $[L]^2_{st}$ involves only $\mathbf X$. The Young
perturbation enters $L^{1,h}_{st}$ and the higher-order terms.
Remark~\ref{remark : reg derivation} gives the following mapping properties.

\begin{lemma}\label{lemma : derivation map}
For $\ell\geq1$ we have
\[
\begin{aligned}
\dot{C}^\ell_bE
&\longrightarrow C_b^{\ell\wedge(k+1)-1}\\
f
&\longmapsto L^{1,h}_{st}f
\end{aligned}
\qquad \text{and} \qquad
\begin{aligned}
\dot{C}^\ell_bE
&\longrightarrow  C_b^{\ell\wedge k-1}\\
f
&\longmapsto [L]^2_{st}f.
\end{aligned}
\]
If we furthermore suppose that $\ell\geq2$ we get
\begin{align*}
\dot{C}^\ell_bE&\longrightarrow C_b^{\ell\wedge(k+1)-2}                                                           \\
    f&\longmapsto L^2_{st}f.
\end{align*}
The corresponding bounds are, for $w_{\bX,h}(s,t)\le 1$
\begin{align*} \norm{L^{1,h}_{st}f}_{C_b^{\ell\wedge(k+1)-1}}&\less_{M}w_{\bX,h}^{\frac{1}{p}}(s,t)\norm{f}_{\dot C^\ell_b}\\
    \norm{[L]^{2}_{st}f}_{C_b^{\ell\wedge k-1}}&\less_{M}w_{\bX}^{\frac{2}{p}}(s,t)\norm{f}_{\dot C^\ell_b}\\
    \norm{L^2_{st}f}_{C_b^{\ell \wedge(k+1)-2} }&\less_{M}w_{\bX}^{\frac{2}{p}}(s,t)\norm{f}_{\dot C^\ell_b}
\end{align*}
\end{lemma}

If one want to translate the Chen's relation into this framework the next result gives an idea of the corrective term involve, i.e.
 \begin{lemma}[\textit{Almost non-linear Chen's relation}]\label{lemma : rough flow}for $f\in\dot C_b^\ell$, with $\ell\geq 1$, we have
    \begin{align*}
        \left(L^{1,h}_{st}-L^{1,h}_{su}-L^{1,h}_{ut}\right)f=\sum_{i}-\left(X^i_{ut}+\delta h^i_{ut}\right)\delta V^i_{su}f.
    \end{align*}
    If $\ell \geq2$, then
    \begin{align*}
        \left(L^2_{st}-L^{2}_{ut}-L^{2}_{su}-L^{1,0}_{su}L^{1,0}_{ut}\right)f=\sum_{k,l}\Big(X_{su}^kX_{ut}^l\left(V_s^kV_s^lf-V_s^kV_u^lf\right)+\XX_{ut}^{kl}\left(V_s^kV_s^lf-V_u^kV_u^lf\right)\Big).
    \end{align*}
    More precisely, we obtain  for $w_{\bX,h}(s,t)\le 1$
    \begin{align*}
        \norm{\left(L^{1,h}_{st}-L^{1,h}_{su}-L^{1,h}_{ut}\right)f}_{C^{\ell\wedge(k+1)-1}_b}&\less w_{\bX,h}^\frac{1}{p}(s,t)w_{V}^\frac{1}{q}(s,t)\norm{f}_{\dot C^\ell_b}\\
        \norm{\left(L^2_{st}-L^{2}_{ut}-L^{2}_{su}-L^{1,0}_{su}L^{1,0}_{ut}\right)f}_{C^{\ell\wedge(k+1)-2}_b}&\less_Mw_{\bX}^\frac{2}{p}(s,t)w_V^\frac{1}{q}(s,t)\norm{f}_{\dot C^\ell_b}
    \end{align*}
\end{lemma}
\begin{definition}
following the previous lines, we define 
\begin{align*}
    G^h_{st}f:=\left(L_{st}^{1,h}L_{st}^{1,h}-L^{1,0}_{st}L^{1,0}_{st}\right)f \ \mbox{ and } \ G^h_{sut}f:=L_{su}^{1,h}(L_{ut}^{1,h}f)-L_{su}^{1,0}(L_{ut}^{1,0}f).
\end{align*}
A direct computation shows that 
\begin{align*}
    G^h_{sut}f=\sum_{i,i'} \left(X^{i}_{su}\delta h^{i'}_{ut}+\delta h_{su}^{i}X_{ut}^{i'}+\delta h_{su}^{i}\delta h_{ut}^{i'}\right)V_s^iV_u^{i'}f
\end{align*}
and 
\begin{align*}
        G^h_{st}f=\sum_{i,i'} \left(X_{st}^i\delta h_{st}^{i'}+\delta h^i_{st}X^{i'}_{st}+\delta h_{st}^i\delta h_{st}^{i'}\right)V_s^iV_s^{i'}f
\end{align*}
\end{definition}

\begin{remark}\label{remark : gaussian rough driver}
The almost Chen relations above reflect the choice,
described in Remark~\ref{remark : non linear rough flow},
of working with frozen coefficients before sewing.
The interest of the rough-driver viewpoint nevertheless
extends beyond simply obtaining an exact Chen relations: it may also provide a way
to relax the complementary Young time regularity
of the coefficients.

Indeed such an approach has already been carried out in
the Brownian case in
\cite{coghiRoughNonlocalDiffusions2021}, where both
levels are defined by It\^o integration in Sobolev
Hilbert spaces and their tensor products.
These additional spatial assumptions provide stochastic
estimates in Hilbert norms, from which the required
spatial bounds follow by Sobolev embedding.
Pointwise stochastic integrability alone does not
provide such bounds. Even when formulated directly
for deterministic $C_b^k$-valued integrands, stochastic
integration requires appropriate Banach-space
integrability conditions. Once the complementary
Young time regularity is relaxed, these conditions
need not follow from bounds in
$C^\var{p}([0,T];C_b^k)$, for $p>2$, alone.

A corresponding Gaussian extension could start from
Young--Wiener integration in the sense of
\cite{FrizVictoir2010}, for vector fields taking values
in suitable Sobolev Hilbert spaces.
The first-level integration would rely on complementary
regularity with the covariance, potentially allowing
weaker time regularity than the pathwise Young
condition used here.
If the required controlled-path structure can be
established in these Sobolev norms, a compatible
nonlinear second level could then be constructed
in the associated tensor spaces by controlled rough
integration, following the approach of
\cite{coghiRoughNonlocalDiffusions2021}.
\end{remark}

\begin{remark}
The three-index operator $G^h_{sut}$ is not in general the increment
of the two-index operator $G^h_{st}$. Write
\begin{align*}
   G^h_{st}-G^h_{su}-G^h_{ut} =:\delta G^h_{sut}.
\end{align*}
In fact, expanding the operator products gives
\begin{align*}
 \delta G^h_{sut}
 &=G^h_{sut}+
   \bigl(L^{1,h}_{ut}L^{1,h}_{su}-L^{1,0}_{ut}L^{1,0}_{su}\bigr)\\
 &\quad+\bigl((L^{1,h}_{st})^2-(L^{1,h}_{su}+L^{1,h}_{ut})^2\bigr)\\
 &\quad-\bigl((L^{1,0}_{st})^2-(L^{1,0}_{su}+L^{1,0}_{ut})^2\bigr).
\end{align*}
The last two differences arise because $L^{1,h}_{ut}$ and $L^{1,0}_{ut}$
use $V_u$, whereas $L^{1,h}_{st}$ and $L^{1,0}_{st}$ use $V_s$.
They vanish for time-independent vector fields.
\end{remark}
One can also deduce regularity estimate, from Remark \ref{remark : reg derivation} or Lemma \ref{lemma : derivation map}, on the operators $G^h_{st}$ and $G^h_{sut}$.  
\begin{lemma}\label{lemma : diff reg G} for $f\in\dot C^\ell_b$, with $\ell \geq 2$ we have, for all $w_{\bX,h}(s,t)\leq 1$
\begin{align*}
    \norm{G^h_{sut}f}_{ C^{\ell\wedge(k+1)-2}_b}+\norm{G^h_{st}f}_{ C^{\ell\wedge(k+1)-2}_b}\less_{M}w_{\bX,h}^{\frac{1}{p}+\frac{1}{q}}(s,t)\norm{f}_{\dot C_b^\ell}.
\end{align*}

\end{lemma}
The weakly geometric property gives the following identity
\cite[Equation~(2.10)]{hocquet2025unboundedroughdriversrough}.
 \begin{lemma}\label{lemma : weakly geometric condition}
            \begin{align*}
                L^2_{st}f=\frac{1}{2}\left([L]^2_{st}f+L^{1,0}_{st}(L^{1,0}_{st}f)\right).
            \end{align*}
        \end{lemma}
        
\subsection{Local Taylor estimates}
From now on, we assume that $k=4$. This assumption ensures the Lipschitz
continuity of the spatial differential of the flow, as used in the
fixed-point argument. Recall that $\phi_{st}(x,h)=y_1(x)$ is the time-one
map of the auxiliary ODE with frozen coefficients $V_s$. We denote by
$D_x$ and $D_h$ its Fréchet differentials with respect to the initial
point $x$ and the path $h\in\cC_T^{\var{q}}$, respectively.
The next bound follows by applying Grönwall's lemma to the auxiliary ODE
and its spatial derivative equations. See \cite[Lemma~3.1 and
Remark~3.2]{AFST_2020_6_29_3_721_0} for this argument in the
H{\"o}lder setting.
\begin{lemma}\label{lemma : local estimate}
for $w_{\bX,h}(s,t)\leq 1$ we have
    \begin{align*}
        \norm{y_r-\mathrm{id}}_{C^3_b}\less_{M}w^{\frac{1}{p}}_{\bX,h}(s,t).
    \end{align*}
\end{lemma}

\begin{lemma}\label{lemma : taylor zero}
For $f\in\dot C^\ell_b$, $\ell\in\bbrace{1,2,3}$, define
$\epsilon^{f,0}_{st}:=f\circ\phi_{st}-f$. For all $(s,t)$ such that $w_{\bX,h}(s,t)\leq 1$ we have $\epsilon^{f,0}_{st}\in C^\ell_b$ and 
    \begin{align*}
        \norm{\epsilon^{f,0}_{st}}_{C^{\ell-1}_b}\less_{M}w_{\bX,h}^{\frac{1}{p}}(s,t)\norm{f}_{\dot C_b^\ell}.
    \end{align*}
    \begin{proof}
        For a given $r\in[0,1]$, since $y_r\in\dot C^3_b$ the regularity assumption is straightforward, the boundedness is proved via the Lipschitz property of $f$ and Lemma \ref{lemma : local estimate}. Moreover, supposing that $1\leq \ell$ we have
        \begin{align*}
            \abs{\left(f\circ y_r-f\right)(x)}\leq\abs{y_r(x)-x}\norm{f}_{\dot C^\ell_b}\less_{M} w^\frac{1}{p}_{\bX,h}(s,t)\norm{f}_{\dot C_b^\ell}.
        \end{align*}
        If $\ell=2$ then, by means of elementary operations,
        \begin{align*}
            \abs{D(f\circ y_r-f)(x)}&\leq\norm{f}_{\dot C^\ell_b}\abs{D_xy_r(x)-\mathrm{id}}+\abs{Df(y_r(x))-Df(x)}\\
            &\less_{M}w_{\bX,h}^{\frac{1}{p}}(s,t)\norm{f}_{\dot C^\ell_b}.
        \end{align*}
        Finally if $\ell=3$, since
        \begin{align*}
            D^2(f\circ y_r-f)&=D^2f(y_r)\left[D_xy_r,D_xy_r\right]+Df(y_r)D^2_xy_r-D^2f
        \end{align*}
        we get 
        \begin{align*}
            \abs{D^2\left(f\circ y_r-f\right)(x)}&\leq \norm{f}_{\dot C^\ell_b}\left(\abs{D_xy_r(x)}\abs{D_xy_r(x)-\mathrm{id}}+\abs{D_xy_r(x)-\mathrm{id}}\right)\\
            & \quad +\abs{D^2f(y_r(x))-D^2f(x)}+\norm{f}_{\dot C^\ell_b}\abs{D^2_xy_r(x)}\\
            &\less_{M} \norm{f}_{\dot C^\ell_b}w^\frac{1}{p}_{\bX,h}(s,t),
        \end{align*}
    which is the wanted result.
    \end{proof}
\end{lemma}
\begin{remark}\label{remark : isolated term}
    In the same manner as in the previous lemma, if we ask boundedness for $f$, when $\ell\in\bbrace{0,1,2,3}$ (and $w_{\bX,h}(s,t)$ is still lesser than one), that is $f\in C^\ell_b$, we get, for all $r\in[0,1]$,  $f(y_r)\in C^\ell_b$. Furthermore we directly get
    \begin{align*}
        \norm{f(y_r)}_{C^{\ell}_b}\less_{M}\norm{f}_{C^\ell_b}
    \end{align*}
\end{remark}
We next subtract the first-order term of the approximate flow.
\begin{lemma}[Taylor first order]\label{lemma : taylor first order} for $f\in \dot C^{1+\ell}_b$, with $\ell\in\bbrace{1,2,3}$, we have, for all $w_{\bX,h}(s,t)\leq 1$
\begin{align*}
    C^\ell_b\ni\epsilon^{f,1}_{st}:=f\circ\phi_{st}-\left(\mathrm{id}+L^{1,h}_{st}\right)f.
\end{align*}
If one furthermore suppose that $\ell\in\bbrace{1,2,3}$ then
\begin{align*}
    \norm{\epsilon_{st}^{f,1}}_{ C_b^{\ell-1}}\less_{M}\norm{f}_{\dot C^{1+\ell}_b}w_{\bX,h}^{\frac{2}{p}}(s,t)
\end{align*}
\end{lemma}

\begin{proof}
Again, the regularity is straightforward. For the estimate, the chain
rule along the auxiliary ODE gives, for $0\leq r\leq1$ and
$g\in\dot C_b^{1+\ell}$,
\begin{align}\label{flow ode}
    g(y_r)&=g+\int_0^r L^{1,h}_{st}g(y_u)\,\dd u
               +\frac12\int_0^r[L]^2_{st}g(y_u)\,\dd u.
\end{align}
Hence applying \eqref{flow ode} to the aimed difference gives us

    \begin{align*}
        \epsilon^{f,1}_{st}
        &=f\circ\phi_{st}-\bigl(\mathrm{id}+L^{1,h}_{st}\bigr)f\\
        &=\int_0^1\bigl(L^{1,h}_{st}f(y_u)-L^{1,h}_{st}f\bigr)\,\dd u
          +\frac12\int_0^1[L]^2_{st}f(y_u)\,\dd u.
    \end{align*}
    
Applying Lemma~\ref{lemma : taylor zero} to $L^{1,h}_{st}f$ and
Remark~\ref{remark : isolated term} to $[L]^2_{st}f$, and using
Lemma~\ref{lemma : derivation map}, we obtain
    \begin{align*}
        \int_0^1L^{1,h}_{st}f(y_u)-L^{1,h}_{st}f\dd u\in C^\ell_b \ \mbox{ and } \ \int_0^1[L]^2_{st}f(y_u)\dd u\in C^\ell_b.
    \end{align*}
    If $1\leq\ell$, again from Lemmas \ref{lemma : taylor zero} and \ref{lemma : derivation map}
    \begin{align*}
        \norm{\int_0^1L^{1,h}_{st}f(y_u)-L^{1,h}_{st}f\dd u}_{C^{\ell-1}_b}&\less_{M}w^{\frac{1}{p}}_{\bX,h}(s,t)\norm{L^{1,h}_{st}f}_{C^\ell_b}\\
        &\less_{M}w_{\bX,h}^\frac{2}{p}(s,t)\norm{f}_{\dot C^{\ell+1}_b}.
    \end{align*}
    For the second term, Remark \ref{remark : isolated term} and Lemma \ref{lemma : derivation map} give
    \begin{align*}
        \norm{\int_0^1[L]^2_{st}f(y_u)\dd u}_{C^{\ell}_b}\less_{M}\norm{[L]^2_{st}f}_{ C_b^{\ell}}\less_Mw^\frac{2}{p}_{\bX,h}(s,t)\norm{f}_{\dot C_b^{\ell+1}}.
    \end{align*}
This proves the stated bound.
\end{proof}

    \begin{lemma}[\textit{Full Taylor expansion}]\label{lemma : full taylor} for $f\in \dot C^{2+\ell}_b$, with $\ell\in\bbrace{1,2,3}$, we have, for all $w_{\bX,h}(s,t)\leq 1$
\begin{align*}
    C^{\ell}_b\ni\epsilon^{f,2}_{st}:=f\circ\phi_{st}-\left(\mathrm{id}+L^{1,h}_{st}+L^2_{st}\right)f
\end{align*}
Moreover,
\begin{align*}
    \norm{\epsilon_{st}^{f,2}}_{C^{{\ell}-1}_b}\less_{M}w_{\bX,h}^{\rho}(s,t)\norm{f}_{\dot C^{2+\ell}_b}
\end{align*}
for $\rho:=\min\left\lbrace\frac{3}{p},\frac{1}{p}+\frac{1}{q}\right\rbrace$.
\end{lemma}
\begin{proof}
Again, the regularity is direct. Using \eqref{flow ode} on the difference one get
    \begin{align*}
        f\circ\phi_{st}-(\mathrm{id}+L^{1,h}_{st}+L^2_{st})f=\int_0^1 L^{1,h}_{st}f(y_u)-L^{1,h}_{st}f(x)\dd u +\int_0^1 \frac{1}{2}[L]^2_{st}f(y_u)-L^2_{st}f(x)\dd u.  
     \end{align*}
        
        Since $f\in\dot C^{2+\ell}_b$, for $\ell\in\bbrace{1,2,3}$, with Lemma \ref{lemma : derivation map} we get that $L^{1,h}_{st}f\in  C_b^{1+\ell}$, so applying \eqref{flow ode} to it yield  
    \begin{align*}\label{eq : reminder order 2 step 2}
        \epsilon^{f,2}_{st}=\int_0^1\int_0^u \left(L^{1,h}_{st}(L^{1,h}_{st}f)(y_r) +\frac{1}{2}[L]^2_{st}(L^{1,h}_{st}f)(y_r)\right)\dd r\dd u +\int_0^1 \frac{1}{2}[L]^2_{st}f(y_u)-L^2_{st}f\dd u.
    \end{align*}
        Using Lemma \ref{lemma : weakly geometric condition} and rearranging the terms, we obtain
        
        \begin{equation*}\label{eq : reminder order 2}
        \begin{aligned}
            \epsilon^{f,2}_{st}=&\int_0^1\int_0^u L^{1,0}_{st}(L^{1,0}_{st}f)(y_r)-L^{1,0}_{st}(L^{1,0}_{st}f) \dd r\dd u \\
            &+\frac{1}{2}\int_0^1[L]^2_{st}f(y_u)-[L]^2_{st}f\dd u \\
            &+\int_0^1\int_0^uG^h_{st}f(y_r)+\frac{1}{2}[L]^2_{st}(L^{1,h}_{st}f)(y_r)\dd r\dd u 
        \end{aligned}
        \end{equation*}
        Since $f\in\dot C^{2+\ell}_b$, from Lemma \ref{lemma : derivation map}, we have $L^{1,0}_{st}(L^{1,0}_{st}f)\in C^\ell_b$ and get from Lemma \ref{lemma : taylor zero}
        \begin{align*}
            \int_0^1\int_0^u L^{1,0}_{st}(L^{1,0}_{st}f)(y_r)-L^{1,0}_{st}(L^{1,0}_{st}f) \dd r\dd u \in C^\ell_b,
        \end{align*}
together with the bound
        \begin{align*}
            \norm{\int_0^1\int_0^u L^{1,0}_{st}(L^{1,0}_{st}f)(y_r)-L^{1,0}_{st}(L^{1,0}_{st}f) \dd r\dd u}_{C^{\ell-1}_b}&\less_Mw_{\bX,h}^\frac{1}{p}(s,t)\norm{L^{1,0}_{st}(L^{1,0}_{st}f)}_{C^\ell_b}\\
            &\less_Mw^\frac{2}{p}_{\bX,h}(s,t)\norm{L^{1,0}_{st}f}_{C^{1+\ell}_b}\\
            &\less_Mw^\frac{3}{p}_{\bX,h}(s,t)\norm{f}_{\dot C^{2+\ell}_b}.
        \end{align*}
By Lemma~\ref{lemma : derivation map}, $[L]^2_{st}f\in C_b^{(2+\ell)\wedge4-1}$.
Since $(2+\ell)\wedge4-1=(\ell\wedge2)+1$, Lemma~\ref{lemma : taylor zero} gives
        \begin{align*}
            \int_0^1[L]^2_{st}f(y_u)-[L]^2_{st}f\dd u \in C^{(2+\ell)\wedge 4-1}_b,
        \end{align*}
and
        \begin{align*}
            \norm{\int_0^1[L]^2_{st}f(y_u)-[L]^2_{st}f\dd u}_{C^{\ell\wedge 2}_b}&\less_Mw^\frac{1}{p}_{\bX,h}(s,t)\norm{[L]^2_{st}f}_{C^{\ell\wedge2+1}_b}\\
            &\less_Mw_{\bX,h}^\frac{3}{p}(s,t)\norm{f}_{\dot C^{2+\ell}_b}.
        \end{align*}
        Finally, with Lemma \ref{lemma : diff reg G} and Remark \ref{remark : isolated term} we get
        \begin{align*}
            \int_0^1\int_0^uG^h_{st}f(y_r)\dd r\dd u\in C^\ell_b  \ \mbox{ and } \int_0^1\int_0^u[L]^2_{st}(L^{1,h}_{st}f)(y_r) \dd r\dd u \in C^\ell_b.
        \end{align*}
        Moreover
        \begin{align*}
            \norm{\int_0^1\int_0^uG^h_{st}f(y_r)\dd r\dd u}_{C^\ell_b}\less_Mw_{\bX,h}^{\frac{1}{p}+\frac{1}{q}}(s,t)\norm{f}_{\dot C^{2+\ell}_b} 
        \end{align*}
        and
        \begin{align*}
            \norm{\int_0^1\int_0^u[L]^2_{st}(L^{1,h}_{st}f)(y_r) \dd r\dd u}_{C^\ell_b}\less_Mw_{\bX,h}^\frac{3}{p}(s,t)\norm{f}_{\dot C^{2+\ell}_b}.
        \end{align*}
\end{proof}
We now establish the approximate flow property of $\phi$ in the sense
of \cite{bailleulFlowsDrivenRough2015a}.
\begin{proposition}[\textit{$ C^2_b$ approximate flow property}]\label{prop : C^2 approx flow (diff)}
    For $s\le u\le t$ with $w_{\bX,h}(s,t)\leq1$ and $\rho=\min\{3/p,1/p+1/q\}$,
    \begin{align*}
        \norm{\phi_{ut}\circ\phi_{su}-\phi_{st}}_{ C^2_b}\less_{M}w_{\bX,h,V}^\rho(s,t)
    \end{align*}
    where 
    \begin{align}\label{def : control}
        w_{\bX,h,V}(s,t):=\left(w^{\rho}_{\bX,h}(s,t)+w^{\rho-\frac{1}{q}}_{\bX,h}(s,t)w^\frac{1}{q}_V(s,t)\right)^\frac{1}{\rho}
    \end{align}
   
\end{proposition}
\begin{proof}
First, the identity
\[
    w_{\bX,h,V}
    =
    w_{\bX,h}^{1-\frac1{q\rho}}
    \left(
        \left(w_{\bX,h}^{1/q}+w_V^{1/q}\right)^q
    \right)^{\frac1{q\rho}}
\]
shows that $w_{\bX,h,V}$ is a control.
Indeed, the inner expression is a control by
Remark~\ref{rem : combination controls}, and the
two outer exponents are nonnegative and sum to one,
so Lemma \ref{lemma : product} applies.
We obtain
\begin{align*}
    {\phi_{ut}\circ\phi_{su}-\phi_{st}}=& \ \  \phi_{su}+\bigl((L^{1,h}_{ut}+L^2_{ut})\mathrm{id}\bigr)\circ\phi_{su}+\epsilon^{\mathrm{id},2}_{ut}\circ\phi_{su}-\phi_{st}\\
    =& \ \ \left(L^{1,h}_{su}+L^2_{su}\right)\mathrm{id}+\epsilon^{\mathrm{id},2}_{su}\\
    &+\left(L_{ut}^{1,h}+L^{1,h}_{su}L^{1,h}_{ut}\right)\mathrm{id}+\epsilon^{L^{1,h}_{ut}\mathrm{id},1}_{su}+L^2_{ut}\mathrm{id}\circ\phi_{su}\\
    &-\left(L^{1,h}_{st}+L^2_{st}\right)\mathrm{id}-\epsilon^{\mathrm{id},2}_{st} +\epsilon^{\mathrm{id},2}_{ut}\circ \phi_{su}
\end{align*}
After rewriting/rearranging the term one get 
\begin{equation*}\label{eq : diff increment}
\begin{aligned}
    \phi_{ut}\circ\phi_{su}-\phi_{st}=&-\left(L^{1,h}_{st}-L^{1,h}_{su}-L^{1,h}_{ut}\right)\mathrm{id}\\
    &-\left(L^2_{st}-L^{2}_{ut}-L^{2}_{su}-L^{1,0}_{su}L^{1,0}_{ut}\right)\mathrm{id} +G_{sut}^h\mathrm{id}\\
    &+ \epsilon^{\mathrm{id},2}_{su}-\epsilon^{\mathrm{id},2}_{st}+\epsilon^{L^{1,h}_{ut}\mathrm{id},1}_{su}+\epsilon^{\mathrm{id},2}_{ut}\circ \phi_{su}+\epsilon^{{L^2_{ut}\mathrm{id}},0}_{su}
\end{aligned}
\end{equation*}
Finally it remains to apply the previous result to each term. More precisely using Lemma \ref{lemma : rough flow}, when the derivations are taken upon the identity, yields
\begin{align*}
    \norm{\left(L^{1,h}_{st}-L^{1,h}_{su}-L^{1,h}_{ut}\right)\mathrm{id}}_{ C^2_b}\less_{M} w_{\bX,h}^{\frac{1}{p}}w_V^{\frac{1}{q}}(s,t)
\end{align*}
and
\begin{align*}
    \norm{\left(L^2_{st}-L^{2}_{ut}-L^{2}_{su}-L^{1,0}_{su}L^{1,0}_{ut}\right)\mathrm{id}}_{ C^2_b}\less_{M}w_{\bX,h}^\frac{2}{p}(s,t)w^\frac{1}{q}_V(s,t).
\end{align*}
Lemma \ref{lemma : taylor zero} for $f=L^{2}_{ut}\mathrm{id}$, Lemma \ref{lemma : taylor first order} for $f=L^{1,h}_{ut}\mathrm{id}\in C_b^4$ and Lemma \ref{lemma : full taylor} with $f=\mathrm{id}$ gives
\begin{align*}
    \norm{\epsilon^{\mathrm{id},2}_{su}}_{ C^2_b}+\norm{\epsilon^{\mathrm{id},2}_{st}}_{ C^2_b}&\less_{M}w_{\bX,h}^\rho(s,t)\ \   \mbox{and} \ \  \norm{\epsilon^{L^2_{ut}\mathrm{id},0}_{su}}_{ C^2_b}+\norm{\epsilon^{{L^{1,h}_{ut}\mathrm{id}},1}_{su}}_{ C^2_b}\less_{M}w_{\bX,h}^{\frac{3}{p}}(s,t).
\end{align*}
Similarly, Lemma~\ref{lemma : diff reg G} and Remark~\ref{remark : isolated term} yield
\begin{align*}
    \norm{G^h_{sut}\mathrm{id}}_{ C^2_b}\less_{M}w^{\frac{1}{p}+\frac{1}{q}}_{\bX,h}(s,t) \mbox{ and } \norm{\epsilon^{\mathrm{id},2}_{ut}\circ\phi_{su}}_{ C^2_b}\less_{M}w_{\bX,h}^\rho(s,t).
\end{align*}
\end{proof}

Whenever we use dyadic partitions, the underlying control is taken
positive off the diagonal. If necessary, as in the flow construction
below, one may enlarge $w_{\bX}(u,v)$ by $v-u$.
Further, we name $C_{0}$ the maximum between the constants (depending only on $M$) of Lemma \ref{lemma : local estimate} and Proposition \ref{prop : C^2 approx flow (diff)}. Otherwise mention, we voluntarily omit the writing of the control in the dyadic partition symbol of Proposition \ref{proposition : dyadic partition} associated to it, we write $\pi^n_{[s,t]}$ instead of $\pi^n_{w_{\bX,h,V},[s,t]}$, to ease the readability in the next proofs.

To construct the solution flow, we now estimate iterated
compositions of the approximate flow along the associated
partitions. The following bounds are uniform in the
partition level and also cover the first two spatial
derivatives.

\begin{proposition} \label{prop : induction flow}
There exist $\kappa_0,L_0>0$, only dependent on $M$, such that for any $w_{\bX,h}(s,t)\leq \kappa_0, \ n\in\NN^*$ and $t^n_l\leq t^n_m\in\pi^n_{[s,t]}$ we have
    \begin{align*}
        \norm{\phi^{\pi_{[s,t]}^n}_{t^n_lt^n_m}-\phi_{t^n_lt^n_m}}_{\infty}\leq L_0 w^\rho_{\bX,h,V}(s,t).
    \end{align*}
    Where, for any function $g$ and partition $\pi:=\left\lbrace s=\tau_0<\tau_1<\cdots <\tau_{n-1}<\tau_n=t\right\rbrace\in\Pi([s,t])$, we define $g^{\pi}_{\tau_k\tau_l}:=g_{\tau_{l-1}\tau_l}\circ\dots\circ g_{\tau_{k}\tau_{k+1}}$.
\end{proposition}
\begin{remark}\label{remark : induction help}
    An important remark is that the sequence $\lbrace \pi^n_{[s,t]}\rbrace_{n\in\NN^*}$ can be construct such that for all $n\in\NN^*$ we have $t^n_{2^{n-1}}=t^1_1$, more precisely $\pi^{n}_{[s,t]}=\pi^{n-1}_{[s,t^1_1]}\cup\pi^{n-1}_{[t^1_1,t]}$ (see the proof of Proposition \ref{proposition : dyadic partition})
\end{remark}

\begin{proof}[Proof of Proposition \ref{prop : induction flow}]
We'll proceed by induction on $k$, i.e.$\ $we show ; for all $2\leq k$ we have that for every $w_{\bX,h}(s,t)\leq\kappa_0, \ n\in \NN^*$ and $l\leq m\in\left\lbrace0,\cdots,2^n\right\rbrace$ such that $m-l\leq k$,
\begin{align}\label{eq : induction equation 1}
    \norm{\phi^{\pi_{[s,t]}^n}_{t^n_lt^n_m}-\phi_{t^n_lt^n_m}}_{\infty}\leq L_0w^{\rho}_{\bX,h,V}(s,t).
\end{align}

The case $k=2$ is simply Proposition \ref{prop : C^2 approx flow (diff)}.

Suppose it is now true for some $2\leq k$, to demonstrate the step $k+1$ let us now make an other induction, this time on $n$, i.e. we have to show that for every $n\in\NN^*$, for any $l\leq m\in\left\lbrace0,\cdots,2^{n}\right\rbrace$ such that $m-l\leq k+1$, \eqref{eq : induction equation 1} still holds.

The initialization step ($n=1$) can also be directly handle by Proposition \ref{prop : C^2 approx flow (diff)}. Moreover, suppose that the statement is true up to some $n\in\NN^*$, let's prove it for the rank $n+1$. Again, given $l\leq m\in\left\lbrace0,\cdots,2^{n+1}\right\rbrace$, setting $u:=t^1_1$ either $u\in]t^{n+1}_l,t^{n+1}_m[$ or not.

If not, both endpoints belong to the same half-partition by
Remark~\ref{remark : induction help}. Suppose, without loss of generality,
that $t^{n+1}_l,t^{n+1}_m\in\pi^n_{[s,u]}$. The induction hypothesis on $n$ gives

\begin{align*}
    \norm{\phi^{\pi_{[s,u]}^n}_{t^{n+1}_lt^{n+1}_m}-\phi_{t^{n+1}_lt^{n+1}_m}}_{\infty}\leq L_0w^{\rho}_{\bX,h,V}(s,u)\leq L_02^{-\rho}w^\rho_{\bX,h,V}(s,t).
\end{align*}
We conclude, still using Remark \ref{remark : induction help}, by realizing that $\phi^{\pi^n_{[s,u]}}_{t^{n+1}_lt^{n+1}_m}=\phi^{\pi^{n+1}_{[s,t]}}_{t^{n+1}_lt^{n+1}_m}$.

If $u\in]t^{n+1}_l,t^{n+1}_m[$ then we can rewrite

    \begin{align*}
    \phi^{\pi^{n + 1}_{[s,t]}}_{t^{n+1}_l t^{n+1}_m} - \phi_{t^{n+1}_l t^{n+1}_m} = &  \ \phi^{\pi^{n }_{[u,t]}}_{u t^{n+1}_m}\circ \phi^{\pi^{n}_{[s,u]}}_{t^{n+1}_l u} 
     - \phi_{u t^{n+1}_m} \circ \phi^{\pi^{n}_{[s,u]}}_{t^{n+1}_l u}\\
    & + \phi_{u t^{n+1}_m} \circ \phi^{\pi^{n}_{[s,u]}}_{t^{n+1}_l u}- \phi_{ut^{n+1}_m} \circ \phi_{t^{n+1}_lu}\\
    & + \phi_{u t^{n+1}_m} \circ \phi_{t^{n+1}_l u} - \phi_{t^{n+1}_l t^{n+1}_m}.
  \end{align*}
  So
  \begin{align*}
      \norm{\phi^{\pi^{n + 1}_{[s,t]}}_{t^{n+1}_l t^{n+1}_m} - \phi_{t^{n+1}_l t^{n+1}_m}}_{\infty} \le &  \ \norm{\phi^{\pi^{n}_{[u,t]}}_{u t^{n+1}_m} - \phi_{u t^{n+1}_m}}_\infty\\
    & + \norm{D_x\phi_{u t^{n+1}_m}}_\infty \norm{\phi^{\pi^{n}_{[s,u]}}_{t^{n+1}_l u} -\phi_{t^{n+1}_lu}}_{\infty}\\
    & + \norm{\phi_{u t^{n+1}_m} \circ \phi_{t^{n+1}_l u} - \phi_{t^{n+1}_l t^{n+1}_m}}_\infty.
  \end{align*}
  
  Hence using the induction hypothesis, with the same reasoning as before, supposing that $\kappa_0\leq1$, Lemma \ref{lemma : local estimate} and Proposition \ref{prop : C^2 approx flow (diff)} we have 
  \begin{align*}
      \norm{\phi^{\pi^{n + 1}_{[s,t]}}_{t^{n+1}_l t^{n+1}_m} - \phi_{t^{n+1}_l t^{n+1}_m}}_{\infty} \leq&  \ L_0 w^\rho_{\bX,h,V}(u,t)\\
    & + \left(C_0w_{\bX,h}^\frac{1}{p}(u,t)+1\right) L_0w^\rho_{\bX,h,V}(s,u)\\
    & + C_0w^\rho_{\bX,h,V}(s,t)\\
    \leq&  \ 2^{-\rho}L_0 w^\rho_{\bX,h,V}(s,t)\\
    & + 2^{-\rho}\left(C_0\kappa_0^\frac{1}{p}+1\right) L_0w^\rho_{\bX,h,V}(s,t)\\
    & + C_0w^\rho_{\bX,h,V}(s,t)\\
    \leq& \ \Big\lbrace L_02^{1-\rho}\left(C_02^{-1}\kappa_0^\frac{1}{p}+1\right)+ C_0\Big\rbrace w^\rho_{\bX,h,V}(s,t).
  \end{align*}
  Since $\kappa_0$ can be chosen sufficiently small such that $2^{1-\rho}\left(C_02^{-1}\kappa_0^\frac{1}{p}+1\right)<1$, this implies the existence of $L_0>0$ for which 
  \begin{align*}
     L_02^{1-\rho}\left(C_02^{-1}\kappa_0^\frac{1}{p}+1\right)+ C_0\leq L_0.
  \end{align*}
\end{proof}
\begin{proposition}\label{proposition : bound iterated differential}
There exist $\kappa_1,L_1>0$, only dependent on $M$, such that for any $w_{\bX,h,V}(s,t)\leq \kappa_1, \ n\in\NN^*$ and $t^n_l\leq t^n_m\in\pi^n_{[s,t]}$ we have
\begin{align*}
    \norm{D_x\phi^{\pi^n_{[s,t]}}_{t^n_lt^n_m}-D_x\phi_{t^n_lt^n_m}}_\infty\leq\ L_1w^\rho_{\bX,h,V}(s,t)
\end{align*}
\end{proposition}
\begin{proof}
    We proceed by induction, in the exact same way as in the proof of Proposition~\ref{prop : induction flow}. with that in mind, going back to the proof if needed, we'll focus on the case where $u\in]t^{n+1}_l,t^{n+1}_m[$ since that is where the minor changes arise. Then we have
    \begin{align*}
        D_x\phi^{\pi^{n+1}_{[s,t]}}_{t^{n+1}_lt^{n+1}_m}-D_x\phi_{t^{n+1}_lt^{n+1}_m}=&\Big\lbrace D_x\phi^{\pi^{n}_{[u,t]}}_{ut^{n+1}_m}(\phi^{\pi^{n}_{[s,u]}}_{t^{n+1}_lu})-D_x\phi_{ut^{n+1}_m}(\phi^{\pi^{n}_{[s,u]}}_{t^{n+1}_lu})\Big\rbrace D_x\phi^{\pi^{n}_{[s,u]}}_{t^{n+1}_lu}\\ 
        &+\Big\lbrace D_x\phi_{ut^{n+1}_m}(\phi^{\pi^{n}_{[s,u]}}_{t^{n+1}_lu})-D_x\phi_{ut^{n+1}_m}(\phi_{t^{n+1}_lu})\Big\rbrace D_x\phi^{\pi^{n}_{[s,u]}}_{t^{n+1}_lu}\\
        &+D_x\phi_{ut^{n+1}_m}(\phi_{t^{n+1}_lu})\Big\lbrace D_x\phi^{\pi^{n}_{[s,u]}}_{t^{n+1}_lu}-D_x\phi_{t^{n+1}_lu}\Big\rbrace\\
        &+D(\phi_{ut^{n+1}_m}\circ\phi_{t^{n+1}_lu})-D_x\phi_{t^{n+1}_lt^{n+1}_m}.\\
    \end{align*}
    Since $w_{\bX,h}\leq w_{\bX,h,V}$, we can suppose $\kappa_1\leq \kappa_0$. From the induction hypothesis, Lemma \ref{lemma : local estimate} and Proposition \ref{prop : induction flow} (supposing $1\leq L_0$)
    \begin{align*}
        \bigg\|D_x\phi^{\pi^{n+1}_{[s,t]}}_{t^{n+1}_lt^{n+1}_m}-D_x&\phi_{t^{n+1}_lt^{n+1}_m}\bigg\|_{\infty} \\
        \leq& L_12^{-\rho}w^\rho_{\bX,h,V}(s,t)\left(L_1w^\rho_{\bX,h,V}(s,u) + C_0w^{\frac{1}{p}}_{\bX,h}(s,u)+1\right)\\
        &+C_0w_{\bX,h}^\frac{1}p{(u,t)}L_0w_{\bX,h,V}^\rho(s,u)\left(L_1w^\rho_{\bX,h,V}(s,u) + C_0w^{\frac{1}{p}}_{\bX,h}(s,u)+1\right)\\
        &+\left(L_1w^\rho_{\bX,h,V}(u,t)+C_0w^{\frac{1}{p}}_{\bX,h}(u,t)+1\right) L_1 2^{-\rho}w^\rho_{\bX,h,V}(s,t)\\
        &+C_0 w^\rho_{\bX,h,V}(s,t)
    \end{align*}
    
    In the end we have,
    \begin{align*}
        \norm{D_x\phi^{\pi^{n+1}_{[s,t]}}_{t^{n+1}_lt^{n+1}_m}-D_x\phi_{t^{n+1}_lt^{n+1}_m}}_\infty\leq\left( L_12^{-(\rho-1)}C^{L_1}_{st} + C_0\left(1+L_0C^{L_1}_{st}\right)\right)w^\rho_{\bX,h,V}(s,t).
    \end{align*}
    where, $C^{L_1}_{st}:=L_1w^\rho_{\bX,h,V}(s,t) + C_0w^{\frac{1}{p}}_{\bX,h}(s,t
    )+1$.
    Because $\rho>1$ and hence $2^{\rho-1}=\frac{2^\rho}{2}>1$, we have $\frac{1+2^{\rho-1}}{2}-1>0$. So
    for any given $K>0$ we call $\delta_K<1$ the value for which 
    \begin{align*}
        K\delta_K^\rho + C_0\delta^\frac{1}{p}_K\leq \frac{1+2^{\rho-1}}{2}-1
    \end{align*}
    for $\varepsilon:=\frac{2^{-(\rho-1)}+1}{2}
    <1$, as before, we have that there $M>0$ such that 
    \begin{align*}
        M\varepsilon +C_0\left(1+2L_0\frac{1+2^{\rho-1}}{2}\right)\leq M
    \end{align*}
    we conclude by taking $\kappa_1=\delta_M$ and $L_1=M$.
Allowing us to conclude. 
\end{proof}
\begin{remark}
    The main difference between Proposition \ref{prop : induction flow} and Proposition \ref{proposition : bound iterated differential} (and, consequently, Proposition \ref{prop : Diff 2nd induction} below) lies in the smallness condition imposed on the time increment. In the former, this condition is expressed solely in terms of $w_{\bX,h}$, whereas in the latter the $q$-variational regularity of the vector field necessarily enters, and the corresponding smallness condition is therefore expressed in terms of $w_{\bX,h,V}$.
\end{remark}

\begin{proposition}\label{prop : Diff 2nd induction}
There exist $\kappa_2,L_2>0$, only dependent on $M$, such that for any $w_{\bX,h,V}(s,t)\leq \kappa_2, \ n\in\NN^*$ and $t^n_l\leq t^n_m\in\pi^n_{[s,t]}$ we have
    \begin{align*}
        \norm{D_x^2\phi^{\pi^{n}_{[s,t]}}_{t^n_lt^n_m}-D^2\phi_{t^n_lt^n_m}}_{\infty} \leq L_2w^\rho_{\bX,h,V}(s,t) 
    \end{align*}
\end{proposition}
\begin{proof}
    The proof follows closely the same step as the one of Propositions \ref{proposition : bound iterated differential} and \ref{prop : induction flow}, it is left to the reader.
\end{proof}
\subsection{Existence and uniqueness of solution flow}
We can now establish the convergence of the iterated compositions of the approximate flow. Before doing so, we recall the following elementary property, mentioned in \cite{bailleulFlowsDrivenRough2015a}.
\begin{lemma}\label{lemma : elementary}
        for $N\geq2$
        \begin{align*}
            f_N\circ{\scriptscriptstyle\cdots}\circ f_1- &g_N\circ{\scriptscriptstyle\cdots}\circ g_1 \\=&\left(f_N-g_N\right)\circ f_{N-1}\circ{\scriptscriptstyle\cdots}\circ f_1\\
            +&\sum_{i=1}^{N-2}\left(g_N\circ{\scriptscriptstyle\cdots}\circ g_{N-i+1}\circ f_{N-i}-g_N\circ{\scriptscriptstyle\cdots}\circ g_{N-i+1}\circ g_{N-i}\right)\circ f_{N-i-1}\circ{\scriptscriptstyle\cdots}\circ f_1\\
            +&g_N\circ{\scriptscriptstyle\cdots}\circ g_2\circ f_1-g_N\circ{\scriptscriptstyle\cdots}\circ g_1.
        \end{align*}
    \end{lemma}
    \begin{proposition}\label{prop : cv flow} for all $w_{\bX,h,V}(s,t)\leq \kappa_2$,
    $\phi^n_{st}:=\phi^{\pi^n_{[s,t]}}_{st}$ converge uniformly.
\end{proposition}
\begin{proof}
    for $k\geq1$ setting $f^{n+1}_k:=\phi^{\pi^{n+1}_{[s,t]}}_{t^{n+1}_{2(k-1)}t^{n+1}_{2k}}=\phi_{t^{n+1}_{2k-1},t^{n+1}_{2k}}\circ\phi_{t^{n+1}_{2(k-1)},t^{n+1}_{2k-1}}$,
    we have, using Lemma \ref{lemma : elementary} 
    \begin{equation}\label{eq : cauchy diff}
    \begin{aligned}
        \phi^{n+1}_{st}-&\phi_{st}^n \\ =&f^{n+1}_{2^n}\circ f_{2^n-1}^{n+1}\circ\Ldots\circ f^{n+1}_1-\phi_{t^n_{2^n-1},t^n_{2^n}}\circ \phi_{t^n_{2^n-2},t^n_{2^n-1}}\circ\Ldots\circ\phi_{t^n_0t^n_1}\\
        =&\left(f^{n+1}_{2^n}-\phi_{t^n_{2^n-1}t^n_{2^n}}\right)\circ f^{n+1}_{2^n-1}\circ{\scriptscriptstyle\cdots}\circ f^{n+1}_1\\
            +&\sum_{i=1}^{2^n-2}\left(\phi_{t^n_{2^n-1}t^n_{2^n}}\circ{\scriptscriptstyle\cdots}\circ \phi_{t^n_{2^n-i}t^n_{2^n-i+1}}\circ f^{n+1}_{2^n-i}-\phi_{t^n_{2^n-1}t^n_{2^n}}\circ{\scriptscriptstyle\cdots}\circ\phi_{t^n_{2^n-i}t^n_{2^n-i+1}}\circ \phi_{t^n_{2^n-i-1}t^n_{2^n-i}}\right)\\
            & \ \ \ \ \ \ \ \ \ \ \ \ \ \ \ \ \ \ \ \ \ \ \ \ \ \ \ \ \ \ \ \ \ \ \ \ \ \ \ \ \ \ \ \ \ \ \ \ \ \ \ \ \ \ \ \ \ \ \ \ \ \ \ \ \ \ \ \ \ \ \ \ \ \ \ \ \ \ \ \ \ \ \ \ \ \circ f^{n+1}_{2^n-i-1}\circ{\scriptscriptstyle\cdots}\circ f^{n+1}_1\\
            +&\phi_{t^n_{2^n-1}t^n_{2^n}}\circ{\scriptscriptstyle\cdots}\circ \phi_{t^n_{1}t^n_{2}}\circ f^{n+1}_1-\phi_{t^n_{2^n-1}t^n_{2^n}}\circ{\scriptscriptstyle\cdots}\circ \phi_{t^n_{0}t^n_{1}}.
    \end{aligned}
    \end{equation}
    Hence, using Proposition \ref{proposition : bound iterated differential}
    \begin{align*}
        \norm{\phi^{n+1}_{st}-\phi_{st}^n}_\infty&\leq \norm{f_{2^n}^{n+1}-\phi_{t^n_{2^n-1}t^n_{2^n}}}_\infty\\
        &+\sup_{1\leq j\leq 2^n-1}\norm{D_x\phi^{\pi^{n}_{[s,t]}}_{t^n_{2^n-j}t^n_{2^n}}}_\infty\sum_{i=1}^{2^n-1}\norm{f^{n+1}_{2^n-i}-\phi_{t^n_{2^n-i-1}t^n_{2^n-i}}}_\infty\\
        &\leq \left(L_1w^\rho_{\bX,h,V}(s,t) + C_0w^\frac{1}{p}_{\bX,h}(s,t)+1\right)\sum_{i=0}^{2^n-1}\norm{f^{n+1}_{2^n-i}-\phi_{t^n_{2^n-i-1}t^n_{2^n-i}}}_\infty.
        \end{align*}
Noting that, in the construction of Proposition \ref{proposition : dyadic partition} we have $t^{n+1}_{2k}=t^n_{k}$, it just remains to apply Proposition \ref{prop : C^2 approx flow (diff)} to get 
    \begin{align*}
        \norm{\phi^{n+1}_{st}-\phi_{st}^n}_\infty&\leq \left(L_1w^\rho_{\bX,h,V}(s,t) + C_0w^\frac{1}{p}_{\bX,h}(s,t)+1\right)C_0\sum_{i=0}^{2^n-1}w^\rho_{\bX,h,V}(t_{2^n-i-1},t_{2^n-i})\\
        &\leq \left(L_1w^\rho_{\bX,h,V}(s,t) + C_0w^\frac{1}{p}_{\bX,h}(s,t)+1\right)C_02^{-n(\rho-1)}w^\rho_{\bX,h,V}(s,t).
    \end{align*}
Since $\rho>1$, the series of successive differences is summable in the
uniform norm. Thus $(\phi^n_{st})_n$ is uniformly Cauchy and converges.
\end{proof}

\begin{proposition}\label{prop : cv Diff of flow}
    $D_x\phi^n_{st}$ convergence uniformly. 
\end{proposition}
\begin{proof}
We proceed as in the proof of Proposition \ref{prop : cv flow}. In particular, using the decomposition \eqref{eq : cauchy diff}, we write 
    \begin{align*}
        \phi^{n+1}_{st}-\phi^{n}_{st}
            =& \ I_1+\sum_{i=1}^{2^n-2}I_2^{\,i}+I_3.
    \end{align*}
    where $I_1,I_2^{i}$ and $I_3$ are the three groups of terms appearing in the RHS of \eqref{eq : cauchy diff} 
     
    We then differentiate this identity term-by-term.
    For $I_1$, using Proposition \ref{prop : C^2 approx flow (diff)}, gives
    \begin{align*}
        \abs{D_xI_1}&\leq \abs{D\left(\phi_{t^{n+1}_{2^{n+1}-1},t^{n+1}_{2^{n+1}}}\circ\phi_{t^{n+1}_{2^{n+1}-2},t^{n+1}_{2^{n+1}-1}}\right)-D\phi_{t^{n}_{2^{n}-1},t^{n}_{2^{n}}}}\abs{D(f^{n+1}_{2^n-1}\circ{\scriptscriptstyle\cdots}\circ f^{n+1}_1)}\\
        &\leq C_0w^\rho_{\bX,h,V}(t^n_{2^n-1},t^n_{2^n})\left( L_1w^\rho_{\bX,h,V}(s,t)+C_0w^\frac{1}{p}_{\bX,h}(s,t)+1\right).
    \end{align*}

    For $I_3$, Proposition \ref{prop : C^2 approx flow (diff)}, \ref{proposition : bound iterated differential}, \ref{prop : Diff 2nd induction} (supposing that $L_1\leq L_2$) and Lemma \ref{lemma : local estimate}
    yields
    \begin{align*}
        \abs{D_xI_3}\leq&\norm{D^2\phi^{\pi^n_{[s,t]}}_{t^n_{1}t^n_{2^n}}}_{\infty}\abs{\phi_{t^{n+1}_{1}t^{n+1}_2}\circ\phi_{t^{n+1}_{0}t^{n+1}_1}-\phi_{t^{n}_{0}t^{n}_1}}\norm{D\phi_{t^{n}_{0}t^{n}_1}}\\
        &+\norm{D\phi^{\pi^n_{[s,t]}}_{t^n_{1}t^n_{2^n}}}_{\infty}\abs{D\left(\phi_{t^{n+1}_{1}t^{n+1}_2}\circ\phi_{t^{n+1}_{0}t^{n+1}_1}\right)-D\phi_{t^{n}_{0}t^{n}_1}}\\
        \leq& \left( L_2w^\rho_{\bX,h,V}(s,t)+C_0w^\frac{1}{p}_{\bX,h}(s,t)+1\right)^2C_0w_{\bX,h,V}^\rho(t^{n}_{0},t^{n}_1),
    \end{align*}
    where the last line is justified since $t^n_0=t^{n+1}_0$ and $t^n_1=t^{n+1}_2$.
    
    For $I_2^{\,i}$, with $i\in\lbrace1,\cdots,2^n-2\rbrace$, when differentiating we get, by means of elementary operations again,
    \begin{align*}
        \abs{D_xI_2^{\,i}}\leq&\norm{D^2\phi^{\pi^n_{[s,t]}}_{t^n_{2^n-i}t^n_{2^n}}}\norm{f^{n+1}_{2^n-i}-\phi_{t^n_{2^n-i-1}t^n_{2^n-i}}}\norm{D\phi_{t^n_{2^n-i-1}t^n_{2^n-i}}}\norm{D(f^{n+1}_{2^n-i-1}\circ{\scriptscriptstyle\cdots}\circ f^{n+1}_1)} \\
        &+ \norm{D\phi^{\pi^n_{[s,t]}}_{t^n_{2^n-i}t^n_{2^n}}}\norm{Df^{n+1}_{2^n-i}-D\phi_{t^n_{2^n-i-1}t^n_{2^n-i}}}\norm{D(f^{n+1}_{2^n-i-1}\circ{\scriptscriptstyle\cdots}\circ f^{n+1}_1)}.
    \end{align*}
    Hence concluding once more with the use of Proposition \ref{prop : C^2 approx flow (diff)}, \ref{proposition : bound iterated differential}, \ref{prop : Diff 2nd induction} and Lemma \ref{lemma : local estimate} we have
    \begin{align*}
        \abs{D_xI_2^{\,i}}\leq \left(L_2w^\rho_{\bX,h,V}(s,t)+C_0w^\frac{1}{p}_{\bX,h}(s,t)+1\right)^3C_0w_{\bX,V,h}^\rho(t^n_{2^n-i-1},t^n_{2^n-i}).
    \end{align*}
    Combining all of the above, since one can assume that $L_1\leq L_2$,
    \begin{align*}
        \norm{D\phi^{n+1}_{st}-D\phi^{n}_{st}}&\leq\left(L_2w^\rho_{\bX,h,V}(s,t) + C_0w^\frac{1}{p}_{\bX,h}(s,t)+1\right)^3C_0\sum_{i=0}^{2^n-1}w^\rho_{\bX,h,V}(t_{2^n-i-1},t_{2^n-i})\\
        &\leq\left(L_2w^\rho_{\bX,h,V}(s,t) + C_0w^\frac{1}{p}_{\bX,h}(s,t)+1\right)^3C_02^{-n(\rho-1)}w^\rho_{\bX,h,V}(s,t)
    \end{align*}
    which yields that the sequence is Cauchy.
\end{proof}
\begin{corollary}\label{coro:existence}
    There exists a flow $\varphi$ solution to \eqref{eq: GdMck-Vlsv}, with $a=\rho$, $C=L_0$, $w=w_{\bX,h,V}$ and $\varepsilon=\kappa_2$.
\end{corollary}

\begin{proof}
The proof follows the existence argument of
\cite[Theorem~2.1]{bailleulFlowsDrivenRough2015a},
with $w_{\bX,h,V}(s,t)$ replacing the Hölder time control.
Thus, instead of working with the dyadic set
$\DD_\delta$, we work with $\DD_{\bX,h,V;[s,t]}$
on every interval satisfying
$w_{\bX,h,V}(s,t)\le\kappa_2$.

The control $w_{\bX}$ is positive off the diagonal
whenever $X$ is nowhere locally constant.
If necessary, we ensure this positivity by replacing
$w_{\bX}(u,v)$ with $w_{\bX}(u,v)+v-u$ and using
the resulting controls throughout.
Proposition~\ref{proposition : dyadic partition} then ensures
that the corresponding sets are dense. The preceding results remain valid for the partitions
associated with the enlarged control, since it still
dominates the controls entering their estimates.

The cited refinement argument gives the flow property
for the limits of Proposition~\ref{prop : cv flow}
on $\DD_{\bX,h,V;[s,t]}$ for each such interval $[s,t]$..
The uniform estimates then allow continuous extension,
uniformly in $x$, to all time pairs in $[s,t]$.
These local constructions agree on common subintervals,
so composition defines $\varphi$ on the whole simplex.

The local approximation bound follows by passing
to the limit in Proposition~\ref{prop : induction flow}.
See also the proof of
\cite[Theorem~4.4]{AFST_2020_6_29_3_721_0}
for further details.
\end{proof}

\begin{corollary}\label{coro:diff of flow}
For every $(s,t)\in\Delta_T$, the map $\varphi_{st}$
is differentiable.
\end{corollary}

\begin{proof}
By the flow property, it suffices to consider intervals
satisfying $w_{\bX,h,V}(s,t)\le\kappa_2$.
Let $J_{st}$ denote the uniform limit of
$\{D_x\phi^n_{st}\}_{n\in\NN}$ given by
Proposition~\ref{prop : cv Diff of flow}.
For every $n\in\NN^*$ and $x,v\in\RR^d$, we have
\[
    \phi^n_{st}(x+v)-\phi^n_{st}(x)
    -D_x\phi^n_{st}(x)v
    =
    \int_0^1
    \bigl(
        D_x\phi^n_{st}(x+\lambda v)
        -D_x\phi^n_{st}(x)
    \bigr)v\,\dd\lambda.
\]
Combining Lemma~\ref{lemma : local estimate}
and Proposition~\ref{prop : Diff 2nd induction}
therefore gives
\begin{align*}
    \abs{
        \phi^n_{st}(x+v)-\phi^n_{st}(x)
        -D_x\phi^n_{st}(x)v
    }
    &\le
    \sup_{y\in\RR^d}
    \norm{D_x^2\phi^n_{st}(y)}\abs{v}^2
    \\
    &\lesssim_M
    \left(
        L_2w_{\bX,h,V}^\rho(s,t)
        +w_{\bX,h}^{1/p}(s,t)
    \right)\abs{v}^2.
\end{align*}
Passing to the limit as $n\to\infty$ yields the same
bound with $\phi^n_{st}$ and $D_x\phi^n_{st}$
replaced by $\varphi_{st}$ and $J_{st}$.
Since the remainder is $O(\abs{v}^2)$, this proves
differentiability, and identifies $D_x\varphi_{st}=J_{st}$.
\end{proof}

\begin{remark}\label{remark : C^1_b improved bound with approx flow}
Combining Proposition \ref{proposition : bound iterated differential}, Proposition \ref{prop : cv Diff of flow}, and Corollary \ref{coro:diff of flow}, we obtain that, for every $(s,t)$ satisfying $w_{\bX,h,V}(s,t)\leq \kappa_2$, one has
\begin{align*}
\norm{\varphi_{st}-\phi_{st}}_{C^1_b}
\less_M
w^\rho_{\bX,h,V}(s,t).
\end{align*}
\end{remark}

\begin{proposition}[\textit{Uniqueness}]\label{prop : uniqueness}
    The map $\varphi$ is the unique solution flow to \eqref{eq: GdMck-Vlsv}.
\end{proposition}
\begin{proof}
    Supposing $\psi$ an other solution flow, i.e. there exist $\beta>1$ and $C_\psi$ independent of $\bX$ and $h$, a control $\vartheta$ and $\eta>0$ (both possibly depending on $\bX$ and $h$) such that 
    \begin{align*}
        \norm{\psi_{st}-\phi_{st}}\leq C_\psi \vartheta^\beta(s,t)
    \end{align*}
    for all $\vartheta(s,t)\leq \eta$. Taking now a dyadic partition $\pi^n_{\varpi ,[s,t]}$ associated to $\varpi=\vartheta+w_{\bX,h,V}$, using the flow property of $\psi$ and $\varphi$ and the elementary lemma \ref{lemma : elementary} we have, for all $(s,t)$ such that $\varpi(s,t)\leq \eta\wedge\kappa_2$,
    \begin{align}
        \norm{\psi_{st}-\varphi_{st}}
        &\leq\left(L_2w^\rho_{\bX,h,V}(s,t)+C_0w_{\bX,h,V}^\frac{1}{p}(s,t)+1\right)\sum_{i=0}^{2^n-1}\norm{\psi_{t^n_it^n_{i+1}}-\phi_{t^n_it^n_{i+1}}}+\norm{\phi_{t^n_it^n_{i+1}}-\varphi_{t^n_it^n_{i+1}}} \notag\\
        &\leq\left(C_\psi+L_0\right)\left(L_2w^\rho_{\bX,h,V}(s,t)+C_0w_{\bX,h,V}^\frac{1}{p}(s,t)+1\right)\sum_{i=0}^{2^n-1}\varpi^{\beta\wedge \rho}(t^n_i,t^n_{i+1}) \label{eq : for speed}\\
        &\leq\left(C_\psi+L_0\right)\left(L_2w^\rho_{\bX,h,V}(s,t)+C_0w_{\bX,h,V}^\frac{1}{p}(s,t)+1\right)2^{-n(\beta\wedge \rho -1)}\varpi^{\beta\wedge \rho}(s,t), \notag
    \end{align}
    which yield the wanted result when $n\to\infty$.
\end{proof}
Moreover, Given any control $2^{1/\rho}\bigl(w_{\bX,h}+w_V\bigr)\le\varpi$.
\begin{corollary}\label{coro : cv speed} 
For any $(s,t)$ such that $\varpi(s,t)\leq \kappa_2, \ n\in\NN^*$ and $t^n_l\leq t^n_m\in\pi^n_{[s,t]}$ we have
    \begin{align*}
        \norm{\varphi_{t^n_lt^n_m}-\phi_{t^n_lt^n_m}^{\pi^n_{\varpi,[s,t]}}}\less_{M}2^{-n(\rho-1)}\varpi(t^n_l,t^n_m)
    \end{align*}
    for all $n\in\NN$.
\end{corollary}
\begin{proof}
    The proof follow in the same way as Proposition \ref{prop : uniqueness} replacing $\psi_{st}$ by $\phi_{st}^{\pi^n_{\varpi,[s,t]}}$. The flow property was only used to split freely in smaller time increment, which is already given in this setting trough the composition of the approximate flow. We proceed until \eqref{eq : for speed} i.e.
    \begin{align*}
        \norm{\varphi_{t^n_lt^n_m}-\phi_{t^n_lt^n_m}^{\pi^n_{\varpi,[s,t]}}}&\less_M \left(L_2w^\rho_{\bX,h,V}(s,t)+C_0w_{\bX,h,V}^\frac{1}{p}(s,t)+1\right)\sum_{i=l}^{m-1}\varpi^{\rho}(t^n_i,t^n_{i+1})\\
        &\less_M\left(L_2w^\rho_{\bX,h,V}(s,t)+C_0w_{\bX,h,V}^\frac{1}{p}(s,t)+1\right)2^{-n(\rho-1)}\varpi(t^n_l,t^n_m) \ \ \ \mbox{(since $\kappa_2\leq1$)}
    \end{align*}
\end{proof}
\begin{corollary}\label{coro : cv speed diff} For any $\varpi(s,t)\leq \kappa_2, \ n\in\NN^*$ and $t^n_l\leq t^n_m\in\pi^n_{[s,t]}$ we have
    \begin{align*}
        \norm{D_x\varphi_{t^n_lt^n_m}-D_x\phi_{t^n_lt^n_m}^{\pi^n_{\varpi,[s,t]}}}\less_{M}2^{-n(\rho-1)}\varpi(t^n_l,t^n_m)
    \end{align*}
    for all $n\in\NN^*$
\end{corollary}
\begin{proof}
    The proof follows the same argument as in Proposition \ref{prop : cv Diff of flow}, together with the reasoning used in Corollary \ref{coro : cv speed}.
\end{proof}

\begin{remark}\label{remark : before coro speed}
In reality the preceding convergence estimates only require
$w_{\bX,h,V}\le\varpi$.
We retain the stronger assumption
\[
    2^{1/\rho}\bigl(w_{\bX,h}+w_V\bigr)\le\varpi
\]
in anticipation of the later sewing argument;
its role will become clear in
Lemma~\ref{lemma : young iteration sewing}.
\end{remark}

\begin{remark}\label{remark : safety}
In the local regime, we may lower the exponent of the
control in an upper bound. Indeed, since
$\rho>1\ge k/p$ for $k\in\{1,2\}$, whenever
$\varpi(s,t)\le\kappa_2\le1$, we have
\[
    \varpi(s,t)^\rho
    \leq  \varpi(s,t)^{k/p}.
\]
\end{remark}

\subsection{Duhamel formula for time dependent vector field}
We now intend to differentiate the solution flow with respect to
$h\in\cC_T^{\var{q}}$ and establish its Duhamel
representation. We first differentiate the approximate
maps, then pass to the limit using the convergence
estimates for their compositions and spatial derivatives.

For $1\le i\le d$, define the continuous linear
increment map
\begin{align*}
    C([0,T],\RR^d)&\overset{\delta^i_{st}}\longrightarrow \RR\\
    h&\longmapsto \delta^i_{st}(h):=\delta h^i_{st},
\end{align*}
and furthermore $\delta_{st}:=\left(\delta^i_{st}\right)_{1\leq i\leq d}$.
One get the following proposition.
\begin{lemma}\label{lemma : 1st approx sewing} For $w_{\bX,h}(s,t)\leq 1$, $\phi_{st}$ is Fréchet differentiable with respect to $h\in\cC^{\var{q}}_T$ and
    \begin{align*}
        \sup_{x\in\RR^d}\norm{D_h\phi_{st}(x,h)-D_x\phi_{st}(x,h)V_s(x)\delta_{st}}_{\cL(\cC^{\var{q}}_T;\RR^d)}\less_{M}w_{\bX,h}^{\frac{1}{p}}(s,t).
    \end{align*}
\end{lemma}

\begin{proof}
    for a given $h\in\cC_T^\var{q}$, $x\in\RR^d$ and $s,t\in[0,T]$ such that $w^\frac{1}{p}_{\bX,h}(s,t)\leq1$. Recalling 
    \begin{align*}
        y_r(x)-x=&\left(X_{st}^i+\delta h^i_{st}\right)\int_0^rV_s^i(y_u(x))\dd u +\frac{1}{2}\XX_{st}^{jk}\int_0^r\left[V^j_s,V^k_s\right](y_u(x)) \dd u.
    \end{align*}
    Furthermore, since the right-hand side of the defining ODE is continuously
Fréchet differentiable with respect to the Banach parameter
$h\in \cC_T^{\var{q}}$ (through the continuous linear map
$\delta_{st}$), the classical differentiable dependence of ODE
solutions on parameters yields that $h\mapsto y_r(x,h)$ is Fréchet
differentiable. Its derivative therefore satisfies the corresponding
variational equation:
    \begin{align*}
        D_hy_r(x)=&\left(X_{st}^i+\delta h^i_{st}\right)\int_0^rDV_s^i(y_u(x))D_hy_u(x)\dd u +\frac{1}{2}\XX^{jk}_{st}\int_0^rD\left[V^j_s,V^k_s\right](y_u(x))D_hy_u (x) \dd u\\
        &+\int_0^rV_s^i(y_u(x))\dd u \ \delta^i_{st}.
    \end{align*}
    We set $z^r_{st}:=D_hy_r(x)-D_xy_r(x)V_s(x)\delta_{st}$, then for a given $k\in\cC^\var{q}_T$ with $\norm{k}_{\var{q};[0,T]}\leq1$, since
    \begin{align*}
        z_{st}^r=&\left(X_{st}^i+\delta h^i_{st}\right)\int_0^rDV_s^i(y_u(x))D_hy_u(x)\dd u +\frac{1}{2}\XX^{jk}_{st}\int_0^rD\left[V^j_s,V^k_s\right](y_u(x))D_hy_u(x) \dd u\\
        &+\int_0^rV_s^i(y_u(x))\dd u \ \delta^i_{st}- V^i_s(x)\delta^i_{st}-\left(X^i_{st}+\delta h^i_{st}\right)\int_0^rDV^i_s(y_u(x))D_xy_u(x)V_s(x)\delta_{st}\dd u\\
        &-\frac{1}{2}\XX^{lk}_{st}\int_0^rD[V_s^l,V_s^k](y_u)D_xy_uV_s(x)\delta_{st}\dd u,
    \end{align*}
    we get
    \begin{align*}
        \abs{z^r_{st}\cdot k}&\less_{M} w^{\frac{1}{p}}_{\bX,h}(s,t)\int_0^r\abs{z^u_{st}\cdot k}\dd u + \abs{\int^r_0V^i_s(y_u(x))\dd u-V^i_s(x)}\abs{\delta k^i_{st}}\\
        &\less_M w^{\frac{1}{p}}_{\bX,h}(s,t)\int_0^r\abs{z^u_{st}\cdot k}\dd u + \abs{\int^r_0V^i_s(y_u(x))-V^i_s(x)\dd u}\abs{\delta k^i_{st}}+(1-r)\abs{V^i_s(x)}\abs{{\delta k^i_{st}}}.
    \end{align*}
    Using Lemma \ref{lemma : local estimate}, 
    \begin{equation}\label{eq : r=1}
        \abs{z^r_{st}\cdot k}\less_M w^{\frac{1}{p}}_{\bX,h}(s,t)\int_0^r\abs{z^u_{st}\cdot k}\dd u + \left(w^{\frac{1}{p}}_{\bX,h}(s,t)+1-r\right)\abs{\delta k^i_{st}},
    \end{equation}
    furthermore applying Gronwall lemma gives
    \begin{align*}
        \sup_{r\in[0,1]}\abs{z^r_{st}\cdot k}\less_{M}  \left(w^{\frac{1}{p}}_{\bX,h}(s,t)+1\right)\abs{\delta k^i_{st}}\less_M\abs{\delta k^i_{st}}
    \end{align*}
    reintroducing this bound into \eqref{eq : r=1} at r=1 gives
    \begin{align*}
        \abs{z^1_{st}\cdot k}\less_M w^{\frac{1}{p}}_{\bX,h}(s,t)\abs{\delta k^i_{st}},
    \end{align*}
    yielding the wanted result.
\end{proof}

Recall the convention introduced at the beginning of this section: the
dependence of the flow on the perturbation
$h\in \cC_T^{\var{q}}$ is left implicit whenever no ambiguity arises.

To clarify how this convention interacts with composition, fix
$x\in\mathbbm{R}^d$ and consider
\[
    \eta\longmapsto
    \phi_{ut}\bigl(\phi_{su}(x,\eta),\eta\bigr),
    \qquad
    \eta\in \cC_T^{\var{q}}.
\]
Differentiating at $\eta=h$ in the direction
$k\in \cC_T^{\var{q}}$, the chain rule yields
\begin{align*}
    D\Bigl[
        \eta\mapsto
        \phi_{ut}\bigl(\phi_{su}(x,\eta),\eta\bigr)
    \Bigr]_{\eta=h}[k]
    &=
    D_h\phi_{ut}\bigl(\phi_{su}(x,h),h\bigr)[k]
    \\
    &\quad
    +D_x\phi_{ut}\bigl(\phi_{su}(x,h),h\bigr)
      D_h\phi_{su}(x,h)[k].
\end{align*}

In the computations below, we keep the dependence on the perturbation
implicit and write
\[
    (\phi_{ut}\circ\phi_{su})(x)
    :=
    \phi_{ut}\bigl(\phi_{su}(x,h),h\bigr).
\]
Here and below, $D_h$ denotes Fréchet differentiation with respect to
the second argument, viewed as a variable in $\cC_T^{\var{q}}$.
Thus the symbol $h$ in $D_h$ only indicates the variable with respect
to which the differentiation is taken, and should not be confused with
the particular path $h\in \cC_T^{\var{q}}$ appearing as an argument
of the flow. In contrast, this latter $h$ is understood to be fixed
throughout the computation and is therefore left implicit in the notation.

The spatial point of evaluation is not fixed: it changes naturally under
composition of the flow and is recorded explicitly through the composition
notation.

\begin{remark}\label{remark : initialisation step sewing}
    In particular, it implies that for any given $k\in\cC_T^\var{q}$, we have
    \begin{align*}
       \sup_{x\in\RR^d}\abs{D_h\phi_{st}(x)k-D_x\phi_{st}(x)V_s(x)k_{st}}\less_{M}w_{\bX,h}^\frac{1}{p}(s,t)w_k^\frac{1}{q}(s,t)
    \end{align*}
\end{remark}

Recall that $\varpi$ is a control satisfying
\[
    2^{1/\rho}\bigl(w_{\bX,h}+w_V\bigr)\le\varpi.
\]

   \begin{lemma}\label{lemma : induction D_h}
There exists a constant $C>0$, depending only on $M$, such that,
whenever $\varpi(s,t)\leq\frac{\kappa_1}{2}$, we have, for every
$\norm{k}_{\var{q};[0,T]}\leq \frac{\kappa_1}{2}$, $n\in\NN^*$, and $x\in\RR^d$,
\begin{align*}
    \Bigg|
        D_h\phi^n_{st}(x)k
        -\sum_{i=1}^{2^n}
        D_x\phi^{\pi_n}_{t^n_{2^n-i}t}
            \bigl(\phi^{\pi_n}_{st^n_{2^n-i}}(x)\bigr)
        V_{t^n_{2^n-i}}
            \bigl(\phi^{\pi_n}_{st^n_{2^n-i}}(x)\bigr)
        k_{t^n_{2^n-i}t^n_{2^n-i+1}}
    \Bigg|
    \leq C2^{-n(\rho-1)}\varpi_k(s,t)^\rho,
\end{align*}
where $\pi_n:=\pi^n_{\varpi_k,[s,t]}$, for $\varpi_k:=\varpi+w_k$.
\end{lemma}
\begin{proof}
First we remark that since $\kappa_1\le1$ and $q\ge1$, we have $\varpi(s,t)\leq\kappa_1$. 

Moreover, since $w_{\bX,h}\le\varpi$ and
$\rho\le1/p+1/q$, for every $(u,v)\in\Delta_{s,t}$,
\[
    w_{\bX,h}(u,v)^{1/p}w_k(u,v)^{1/q}
    \le \varpi_k(u,v)^{1/p+1/q}
    \le \varpi_k(u,v)^\rho,
\]
where the last inequality follows from
$\varpi_k(u,v)\le\kappa_1\le1$, as in Remark \ref{remark : safety}.

Fix $n\in\NN^*$,
let $C_0$ be the constant in
Lemma~\ref{lemma : 1st approx sewing} and $C_1=C_1(M)\geq1$
be the uniform bound on the Jacobians of the partition compositions:
\[
    \|D_x\phi^{\pi_n}_{t_i^n t_j^n}\|_{\infty;\RR^d}
    \leq C_1,
    \qquad 0\leq i\leq j\leq2^n.
\]
Set $C:=C_0C_1$.

For $j\in\{0,\ldots,2^n-1\}$, define the local remainder
\begin{align*}
    r_j
    &:=
    D_h\phi_{t_j^n t_{j+1}^n}
        \bigl(\phi^{\pi_n}_{st_j^n}(x)\bigr)k
    -
    D_x\phi_{t_j^n t_{j+1}^n}
        \bigl(\phi^{\pi_n}_{st_j^n}(x)\bigr)
    V_{t_j^n}
        \bigl(\phi^{\pi_n}_{st_j^n}(x)\bigr)
    k_{t_j^n t_{j+1}^n}.
\end{align*}
Here $D_h$ differentiates the one-step map at a fixed spatial
argument. The one-step estimate and the control bound on the
partition intervals give
\[
    |r_j|
    \leq C_0\varpi_k(t_j^n,t_{j+1}^n)^\rho
    \leq C_0 2^{-n\rho}\varpi_k(s,t)^\rho.
\]

For $l\in\{1,\ldots,2^n\}$, set
\begin{align*}
    R_l
    &:=
    D_h\phi^{\pi_n}_{st^n_l}(x)k
    -\sum_{i=1}^{l}
        D_x\phi^{\pi_n}_{t^n_{l-i}t^n_l}
            \bigl(\phi^{\pi_n}_{st^n_{l-i}}(x)\bigr)
        V_{t^n_{l-i}}
            \bigl(\phi^{\pi_n}_{st^n_{l-i}}(x)\bigr)
        k_{t^n_{l-i}t^n_{l-i+1}}.
\end{align*}
We prove by induction that
\[
    R_l
    =
    \sum_{j=0}^{l-1}
        D_x\phi^{\pi_n}_{t_{j+1}^n t_l^n}
            \bigl(\phi^{\pi_n}_{st_{j+1}^n}(x)\bigr)r_j,
    \qquad
    |R_l|
    \leq Cl2^{-n\rho}\varpi_k(s,t)^\rho.
\]

The initialization follows from
Remark~\ref{remark : initialisation step sewing}.
Indeed, $R_1=r_0$, and the representation holds since
$D_x\phi^{\pi_n}_{t_1^n t_1^n}=I_d$.

Suppose now that both assertions hold at rank $l\leq2^n-1$.
By the chain rule and the definition of $r_l$,
\begin{align*}
    D_h\phi^{\pi_n}_{st^n_{l+1}}(x)k
    &=
    D_h\phi_{t^n_l t^n_{l+1}}
        \bigl(\phi^{\pi_n}_{st^n_l}(x)\bigr)k
    \\
    &\quad+
    D_x\phi_{t^n_l t^n_{l+1}}
        \bigl(\phi^{\pi_n}_{st^n_l}(x)\bigr)
    D_h\phi^{\pi_n}_{st^n_l}(x)k
    \\
    &=
    D_x\phi_{t^n_l t^n_{l+1}}
        \bigl(\phi^{\pi_n}_{st^n_l}(x)\bigr)
    V_{t^n_l}
        \bigl(\phi^{\pi_n}_{st^n_l}(x)\bigr)
    k_{t^n_l t^n_{l+1}}
    +r_l
    \\
    &\quad+
    D_x\phi_{t^n_l t^n_{l+1}}
        \bigl(\phi^{\pi_n}_{st^n_l}(x)\bigr)
    \sum_{i=1}^{l}
        D_x\phi^{\pi_n}_{t^n_{l-i}t^n_l}
            \bigl(\phi^{\pi_n}_{st^n_{l-i}}(x)\bigr)
        V_{t^n_{l-i}}
            \bigl(\phi^{\pi_n}_{st^n_{l-i}}(x)\bigr)
        k_{t^n_{l-i}t^n_{l-i+1}}
    \\
    &\quad+
    D_x\phi_{t^n_l t^n_{l+1}}
        \bigl(\phi^{\pi_n}_{st^n_l}(x)\bigr)R_l
    \\
    &=
    \sum_{i=1}^{l+1}
        D_x\phi^{\pi_n}_{t^n_{l+1-i}t^n_{l+1}}
            \bigl(\phi^{\pi_n}_{st^n_{l+1-i}}(x)\bigr)
        V_{t^n_{l+1-i}}
            \bigl(\phi^{\pi_n}_{st^n_{l+1-i}}(x)\bigr)
        k_{t^n_{l+1-i}t^n_{l+2-i}}
    +R_{l+1},
\end{align*}
where the last equality identifies
\[
    R_{l+1}
    =
    D_x\phi_{t_l^n t_{l+1}^n}
        \bigl(\phi^{\pi_n}_{st_l^n}(x)\bigr)R_l+r_l.
\]

Using the induction hypothesis for $R_l$ and the chain rule
for the partition compositions, we obtain
\begin{align*}
    R_{l+1}
    &=
    D_x\phi_{t_l^n t_{l+1}^n}
        \bigl(\phi^{\pi_n}_{st_l^n}(x)\bigr)
    \sum_{j=0}^{l-1}
        D_x\phi^{\pi_n}_{t_{j+1}^n t_l^n}
            \bigl(\phi^{\pi_n}_{st_{j+1}^n}(x)\bigr)r_j
    +r_l
    \\
    &=
    \sum_{j=0}^{l-1}
        D_x\phi^{\pi_n}_{t_{j+1}^n t_{l+1}^n}
            \bigl(\phi^{\pi_n}_{st_{j+1}^n}(x)\bigr)r_j
    +r_l
    \\
    &=
    \sum_{j=0}^{l}
        D_x\phi^{\pi_n}_{t_{j+1}^n t_{l+1}^n}
            \bigl(\phi^{\pi_n}_{st_{j+1}^n}(x)\bigr)r_j,
\end{align*}
where the last equality uses
$D_x\phi^{\pi_n}_{t_{l+1}^n t_{l+1}^n}=I_d$.
Consequently,
\[
    |R_{l+1}|
    \leq C_1\sum_{j=0}^{l}|r_j|
    \leq C(l+1)2^{-n\rho}\varpi_k(s,t)^\rho.
\]
This completes the induction.

Taking $l=2^n$, and using $t_{2^n}^n=t$ and
$\phi^{\pi_n}_{st}=\phi^n_{st}$, yields the desired estimate.
\end{proof}

    \begin{lemma}\label{lemma : young iteration sewing}
For every $0\le s<t\le T$ such that
$\varpi(s,t)\le\frac{\kappa_2}{2}$, we have, for all $\norm{k}_{\var{q};[0,T]}\leq \frac{\kappa_2}{2}$,
\[
    \sup_{x\in\RR^d}
    \left|
        D_h\phi^n_{st}(x)k
        -
        \int_s^t
        D_x\varphi_{rt}(\varphi_{sr}(x))
        V_r(\varphi_{sr}(x))\,\dd k_r
    \right|
    \underset{n\to\infty}{\longrightarrow}0.
\]
Where, by Remark \ref{rem : young}, the integral is well
defined in Young's sense.
\end{lemma}

    \begin{proof}
We define, as before
\begin{align*}
    \varpi_k:=\varpi+w_{k},
\end{align*}
we directly again see that for all $(u,v)\in\Delta_{s,t}$ we have $\varpi_k(s,t)\leq\kappa_2$. Furthermore, we set
\[
    A_{uv}(x):=
    D_x\varphi_{ut}(\varphi_{su}(x))
    V_u(\varphi_{su}(x))k_{uv}.
\]
For $u\le v$ in $\pi^n_{\varpi_k,[s,t]}$
\[
    A^{\pi_n}_{uv}(x):=
    D_x\phi^{\pi_n}_{ut}(\phi^{\pi_n}_{su}(x))
    V_u(\phi^{\pi_n}_{su}(x))k_{uv}.
\]
The local estimates give
\begin{equation}\label{eq : V isoleted}
    \|\delta A_{uvw}\|_{\infty;\RR^d}
    \lesssim_M
    \varpi_k(u,w)^{1/p+1/q},
    \qquad s\le u\le v\le w\le t.
\end{equation}
Combining the convergence estimates of
Corollaries~\ref{coro : cv speed}
and~\ref{coro : cv speed diff} with
Lemma~\ref{lemma : final local in time estimate},
we obtain, by elementary calculations,
\[
    \left\|
        \delta\bigl(A^{\pi_n}-A\bigr)_{uvw}
    \right\|_{\infty;\RR^d}
    \lesssim_M
    2^{-n(\rho-1)}
    \varpi_k(u,w)^{1/p+1/q}
\]
for all $u\le v\le w$ in $\pi^n_{\varpi_k,[s,t]}$.
The same estimates also give
\[
    \|A^{\pi_n}_{st}-A_{st}\|_{\infty;\RR^d}
    \longrightarrow0.
\]
Since $1/p+1/q>1$, Lemma~\ref{lemma : dyadic partition shifted sewing}
applies in $C_b(\RR^d;\RR^d)$, with
$\varepsilon=1/p+1/q-1$, control $\varpi_k$,
and $a_n=\widetilde C_M2^{-n(\rho-1)}$, where $\widetilde C_M$ denotes the implicit constant
in the preceding defect estimate. It follows that
\[
    \sum_{[u,v]\in\pi_n}A^{\pi_n}_{uv}
    \longrightarrow
    \int_s^t
    D_x\varphi_{rt}(\varphi_{sr})
    V_r(\varphi_{sr})\,\dd k_r
    \quad\text{in }C_b(\RR^d;\RR^d).
\]
Together with Lemma~\ref{lemma : induction D_h},
which applies since $\kappa_2\le\kappa_1$,
this proves the claimed convergence.
\end{proof}

\begin{remark}
The condition on $\varpi$ anticipates the
appearance of an isolated time increment of $V$
in the sewing argument. Indeed, before passing directly to $\varpi_k$,
the estimate leading to \eqref{eq : V isoleted} reads
\[
    \|\delta A_{uvw}\|_{\infty;\RR^d}
    \lesssim_M
    \left(
        w_{\bX,h,V}(u,v)^{1/p}
        +w_V(u,v)^{1/q}
    \right)w_k(v,w)^{1/q}.
\]
Its contribution therefore cannot, in general, be
controlled by $w_{\bX,h,V}$ alone: the time variation
of $V$ must be controlled separately.

This is why we imposed
\[
    2^{1/\rho}\bigl(w_{\bX,h}+w_V\bigr)\le\varpi
\]
in advance. With $\varpi_k=\varpi+w_k$, this gives
\[
    w_V(u,v)^{1/q}w_k(v,w)^{1/q}
    \le \varpi_k(u,w)^{2/q}
    \le \varpi_k(u,w)^{1/p+1/q},
\]
since $q<p$ and $\varpi_k(s,t)\le\kappa_1\leq 1$.
Thus both contributions to the defect are bounded
by the same control with exponent $1/p+1/q$.

As noted in Remark~\ref{remark : before coro speed},
the weaker condition $w_{\bX,h,V}\le\varpi$
suffices for the earlier convergence estimates;
the separate domination of $w_V$ is used here
to handle this isolated time variation.
\end{remark}
    
Before establishing differentiability of the flow map
with respect to the parameter in $\cC^{\var{q}}_T$,
we state the following continuity result, obtained
by adapting the proof of
\cite[Theorem~2.25]{driver2018globalexistencegeometricrough}.

\begin{lemma}\label{lemma : unif BKDriver continuity}
Fix $\mathbf X$, $V$, and $h\in\cC_T^{\var{q}}$.
Let $0\le s<t\le T$ satisfy
$w_{\mathbf X,h,V}(s,t)\le\kappa_2/2$.
Then
\[
    \sup_{(u,v)\in\Delta_{s,t}}
    \left\|
        \varphi_{uv}(\cdot,h')
        -\varphi_{uv}(\cdot,h)
    \right\|_{C_b^1}
    \longrightarrow 0
    \quad\text{as }\norm{h'-h}_{\var{q};[0,T]}\to0 .
\]
\end{lemma}

\begin{proof}
For $\theta\in[0,1]$, set
\[
    h^{[\theta]}:=h+\theta(h'-h).
\]
Since
$\norm{h^{[\theta]}-h}_{\var{q};[0,T]}\le\norm{h'-h}_{\var{q};[0,T]}$,
for $h'$ sufficiently close to $h$ we have
\[
    w_{\mathbf X,h^{[\theta]},V}(s,t)\le\kappa_2
\]
uniformly in $\theta$.
Thus the local estimates apply uniformly to these
parameters on $[s,t]$.

Write
$\varphi^h_{uv}:=\varphi_{uv}(\cdot,h)$ and
$\phi^h_{uv}:=\phi_{uv}(\cdot,h)$, and set
\[
    \widetilde w_{h'}
    :=w_{\mathbf X,h,V}+w_{\mathbf X,h',V}.
\]
In particular,
$\widetilde w_{h'}(s,t)\le2\kappa_2$.

Let $C_0=C_0(M)$ denote the constant in
Lemma~\ref{lemma : 1st approx sewing}, and let
$C_1=C_1(M)$ be the constant in the spatial estimate
of Lemma~\ref{lemma : local estimate}.
Combining these estimates gives, for every
$\theta\in[0,1]$ and $(u,v)\in\Delta_{s,t}$,
\[
    \sup_{x\in\RR^d}
    \norm{D_h\phi_{uv}(x,h^{[\theta]})}
         _{\cL(\cC_T^{\var{q}};\RR^d)}
    \le
    C_0\kappa_2^{1/p}
    +M\bigl(1+C_1\kappa_2^{1/p}\bigr)
    =:K_h.
\]
The mean-value inequality in the parameter $h$
therefore gives
\[
    \norm{\phi^{h'}_{uv}-\phi^h_{uv}}_\infty
    \le K_h\norm{h'-h}_{\var{q};[0,T]}.
\]

Remark~\ref{remark : C^1_b improved bound with approx flow},
together with the preceding estimate, gives
\[
    \norm{\varphi^{h'}_{uv}-\varphi^h_{uv}}_\infty
    \lesssim_M
    K_h\norm{h'-h}_{\var{q};[0,T]}+\widetilde w_{h'}(u,v)^\rho.
\]
Fix $s\le u<v\le t$. Using the flow property along
the partition
$\pi^n_{\widetilde w_{h'},[u,v]}=\{t_0,\ldots,t_{2^n}\}$,
together with the uniform spatial Lipschitz bounds of
Lemma~\ref{lemma : final local in time estimate}
and Lemma~\ref{lemma : elementary}, we obtain
\[
\begin{aligned}
    \norm{\varphi^{h'}_{uv}-\varphi^h_{uv}}_\infty
    &\lesssim_M
    \sum_{i=0}^{2^n-1}
    \left(
        K_h\norm{h'-h}_{\var{q};[0,T]}
        +\widetilde w_{h'}(t_i,t_{i+1})^\rho
    \right)
    \\
    &\lesssim_M
    K_h2^n\norm{h'-h}_{\var{q};[0,T]}
    +2^{-n(\rho-1)}\widetilde w_{h'}(u,v)^\rho
    \\
    &\le
    \widetilde K_h
    \left(
        2^n\norm{h'-h}_{\var{q};[0,T]}+2^{-n(\rho-1)}
    \right).
\end{aligned}
\]
Here, $\widetilde K_h$ incorporates $K_h$, the
flow-approximation and spatial Lipschitz constants
used above, and the fixed factor $(2\kappa_2)^\rho$.
It is independent of $(u,v)$, $n$, and $h'$, when 
sufficiently close to $h$.

Taking the supremum over $\Delta_{s,t}$, then letting
$\norm{h'-h}_{\var{q};[0,T]}\to0$ with $n$ fixed, and finally letting
$n\to\infty$, proves uniform convergence.

For the spatial derivatives, we use the interpolation
inequality
\[
    \norm{D_xf}_\infty
    \le
    \sqrt{
        2\ket{D_xf}_{\mathrm{Lip}}\norm{f}_\infty
    },
\]
valid for $f\in C_b^1$ with Lipschitz derivative.
Lemma~\ref{lemma : final local in time estimate} gives
\begin{align*}
    \ket{D_x\varphi^h_{uv}
      -D_x\varphi^{h'}_{uv}}_{\mathrm{Lip}}
    &\le
    \ket{D_x\varphi^h_{uv}}_{\mathrm{Lip}}
    +\ket{D_x\varphi^{h'}_{uv}}_{\mathrm{Lip}}
    \\
    &\lesssim_M
    w_{\mathbf X,h,V}(u,v)^{1/p}
    +w_{\mathbf X,h',V}(u,v)^{1/p}.
\end{align*}
The right-hand side is uniformly bounded over
$(u,v)\in\Delta_{s,t}$ and $h'$ sufficiently close
to $h$.
Applying the interpolation inequality to
$f=\varphi^{h'}_{uv}-\varphi^h_{uv}$ therefore gives
uniform convergence of the spatial derivatives,
and hence the claimed convergence in $C_b^1$.
\end{proof}

    \begin{proposition}
       For all $(s,t)\in\Delta_T$, such that $\varpi(s,t)\leq\frac{\kappa_2}{2}$, and all $x\in \RR^d$, the map $h\mapsto \varphi_{st}(x,h)$ is $C^1$ Fréchet differentiable.
    \end{proposition}

\begin{proof}
To simplify the notation, we prove differentiability
at $h=0$. The same computations can be applied at any
fixed $h\in\cC_T^{\var{q}}$. Or, equivalently,
differentiating at $h$ amounts to differentiating
at zero after replacing $\bX$ by its Young translation
$T_h\bX$.

Choose $p'>p$ such that $1/p'+1/q>1$.
We will use the following elementary interpolation estimate:
\[
    \norm{f}_{\var{p'};[s,t]}
    \lesssim
    \norm{f}_{\infty;[s,t]}
    +
    \norm{f}_{\infty;[s,t]}^{1-p/p'}
    \norm{f}_{\var{p};[s,t]}^{p/p'}.
\]

For $h$ sufficiently close to zero, we have
\[
    w_{\bX,h,V}(s,t)
    \le
    \varpi(s,t)
    +
    2^{1/\rho}\norm{h}_{\var{q};[0,T]}^{q}
    \le\kappa_2.
\]
Thus the local Jacobian bounds and
Remark~\ref{rem : young} give
\[
    \norm{
        D_x\varphi_{\cdot t}
          (\varphi_{s\cdot}(x,h),h)
        V_\cdot(\varphi_{s\cdot}(x,h))
    }_{\var{p};[s,t]}
    \lesssim_M
    1+
    w_{\bX,h,V}(s,t)^{1/p}
    +
    w_V(s,t)^{1/q}.
\]
In particular, these norms remain uniformly bounded
as $h\to0$.

Moreover, Lemma~\ref{lemma : unif BKDriver continuity} give uniform
convergence of the flows and their spatial Jacobians
as $h\to0$. Consequently, the Duhamel integrands also
converge uniformly. Applying the variation interpolation
estimate above to their difference, we obtain
\begin{equation}\label{eq : p' cv}
    \norm{D_x\varphi_{\cdot t}
          (\varphi_{s\cdot}(x,h),h)
          V_\cdot(\varphi_{s\cdot}(x,h))-
        D_x\varphi_{\cdot t}
          (\varphi_{s\cdot}(x,0),0)
          V_\cdot(\varphi_{s\cdot}(x,0))}_{\var{p'};[s,t]}
    \underset{h\to0}{\longrightarrow}0.
\end{equation}

We can now establish directional differentiability.
Fix $k$ such that
$\norm{k}_{\var{q};[0,T]}\le\kappa_2/2$, and set
\[
    \varpi_k:=\varpi+w_k,
    \qquad
    \pi_n:=\pi^n_{\varpi_k,[s,t]}.
\]
For $|\theta|\le1/2$, we have
\[
    2^{1/\rho}\bigl(w_{\bX,\theta k}+w_V\bigr)
    \le
    \varpi+2^{1/\rho}|\theta|^q w_k
    \le
    \varpi_k,
\]
since $q\ge1>1/\rho$.
Thus $\varpi_k$ dominates the controls of the perturbed
flow, the coefficients, and the direction $k$.
Since $\varpi_k(s,t)\le\kappa_2$, the estimates used
in the proofs of
Lemmas~\ref{lemma : induction D_h}
and~\ref{lemma : young iteration sewing}
apply uniformly for $|\theta|\le1/2$, along the same
partitions $\pi_n$.

Following the proof of
Corollary~\ref{coro:diff of flow}, the fundamental
theorem of calculus gives, for $0<|\varepsilon|\le1/2$,
\[
    \phi^n_{st}(x,\varepsilon k)
    -
    \phi^n_{st}(x,0)
    =
    \varepsilon\int_0^1
    D_h\phi^n_{st}(x,\lambda\varepsilon k)[k]
    \,\dd\lambda.
\]
The convergence argument of the preceding lemma gives
\[
    D_h\phi^n_{st}(x,\lambda\varepsilon k)[k]
    \underset{n\to\infty}{\longrightarrow}
    \int_s^t
    D_x\varphi_{rt}
      (\varphi_{sr}(x,\lambda\varepsilon k),
       \lambda\varepsilon k)
    V_r(\varphi_{sr}(x,\lambda\varepsilon k))
    \,\dd k_r,
\]
uniformly in $\lambda\in[0,1]$.
Together with Corollary~\ref{coro : cv speed},
this allows us to pass to the limit in the preceding
identity:
\[
    \frac{
        \varphi_{st}(x,\varepsilon k)
        -
        \varphi_{st}(x,0)
    }{\varepsilon}
    =
    \int_0^1\int_s^t
    D_x\varphi_{rt}
      (\varphi_{sr}(x,\lambda\varepsilon k),
       \lambda\varepsilon k)
    V_r(\varphi_{sr}(x,\lambda\varepsilon k))
    \,\dd k_r\,\dd\lambda.
\]

The convergence in \eqref{eq : p' cv} is uniform along
$\lambda\varepsilon k$ for $\lambda\in[0,1]$ as
$\varepsilon\to0$.
Young's inequality therefore allows use to pass the limit inside the integral and gives
\[
    \lim_{\varepsilon\to0}
    \frac{
        \varphi_{st}(x,\varepsilon k)
        -
        \varphi_{st}(x,0)
    }{\varepsilon}
    =
    \int_s^t
    D_x\varphi_{rt}(\varphi_{sr}(x,0),0)
    V_r(\varphi_{sr}(x,0))\,\dd k_r.
\]
The formula extends to every direction by homogeneity.
Its right-hand side is bounded and linear in $k$,
and therefore represents the G\^ateaux derivative,
which, with a slight abuse of notation, we denote by $D_h$.

To conclude, we will apply
\cite[Proposition~B.4]{FrizVictoir2010}.
For this, it remains to verify that
$h\mapsto D_h\varphi_{st}(x,h)$ is continuous in
$\cL(\cC_T^{\var{q}};\RR^d)$.
Again, Young's inequality and \eqref{eq : p' cv} give
\[
    \sup_{\norm{k}_{\var{q};[0,T]}\le\kappa_2/2}
    \abs{
        D_h\varphi_{st}(x,h)[k]
        -
        D_h\varphi_{st}(x,0)[k]
    }
    \underset{h\to0}{\longrightarrow}0.
\]
Since $\kappa_2/2$ is a fixed positive radius, this is
equivalent to continuity in operator norm.
The cited result therefore shows that
$h\mapsto\varphi_{st}(x,h)$ is continuously
Fréchet differentiable.
\end{proof}

\begin{remark}
For every $(s,t)\in\Delta_T$, the map
$(x,h)\mapsto\varphi_{st}(x,h)$ is continuously
Fréchet differentiable, with
\[
    D_{(x,h)}\varphi_{st}(x,h)[v,k]
    =
    D_x\varphi_{st}(x,h)v
    +
    \int_s^t
    D_x\varphi_{rt}(\varphi_{sr}(x,h),h)
    V_r(\varphi_{sr}(x,h))\,\dd k_r.
\]

The joint continuity of $D_x\varphi_{st}$ and
$D_h\varphi_{st}$ follows from
Lemmas~\ref{lemma : final local in time estimate}
and~\ref{lemma : unif BKDriver continuity}.
For $D_h\varphi_{st}$, we simply have to repeat the argument
above, using the $p$-variation bounds of
Remark~\ref{rem : young}, together with variation
interpolation and Young's inequality, to obtain
joint continuity in operator norm.

To extend the local formula, choose a greedy partition
$s=t_0<\cdots<t_m=t$ associated with $\varpi$ at a
threshold strictly below $\kappa_2/2$.
The local result applies on each subinterval, and
the flow property and the chain rule give
\begin{align*}
    D_h\varphi_{st}(x,h)[k]
    =&
    \sum_{j=0}^{m-1}
    D_x\varphi_{t_{j+1}t}(\varphi_{st_{j+1}}(x,h),h)
    D_h\varphi_{t_jt_{j+1}}(\varphi_{st_j}(x,h),h)[k]
    \\
    =&
    \sum_{j=0}^{m-1}
    D_x\varphi_{t_{j+1}t}(\varphi_{st_{j+1}}(x,h),h)\\
    & \qquad \times
    \int_{t_j}^{t_{j+1}}
    D_x\varphi_{rt_{j+1}}
    (\varphi_{t_jr}(\varphi_{st_j}(x,h),h),h)
    V_r(\varphi_{t_jr}(\varphi_{st_j}(x,h),h))\,\dd k_r
    \\
    =&
    \sum_{j=0}^{m-1}
    D_x\varphi_{t_{j+1}t}(\varphi_{st_{j+1}}(x,h),h)
    \int_{t_j}^{t_{j+1}}
    D_x\varphi_{rt_{j+1}}(\varphi_{sr}(x,h),h)
    V_r(\varphi_{sr}(x,h))\,\dd k_r
    \\
    =&
    \sum_{j=0}^{m-1}
    \int_{t_j}^{t_{j+1}}
    D_x\varphi_{t_{j+1}t}(\varphi_{st_{j+1}}(x,h),h)
    D_x\varphi_{rt_{j+1}}(\varphi_{sr}(x,h),h)
    V_r(\varphi_{sr}(x,h))\,\dd k_r
    \\
    =&
    \sum_{j=0}^{m-1}
    \int_{t_j}^{t_{j+1}}
    D_x\varphi_{rt}(\varphi_{sr}(x,h),h)
    V_r(\varphi_{sr}(x,h))\,\dd k_r
    \\
    =&
    \int_s^t
    D_x\varphi_{rt}(\varphi_{sr}(x,h),h)
    V_r(\varphi_{sr}(x,h))\,\dd k_r.
\end{align*}
Here, as already mentioned, each local derivative in $h$
is taken with its spatial argument held fixed.
The successive equalities use the local Duhamel formula,
the flow property, the spatial chain rule, and additivity
of the Young integral.
\end{remark}

\begin{remark}\label{remark : differetnaib young pert}
Differentiability with respect to complementary Young perturbations,
together with the corresponding Duhamel representation, is well
established for time-homogeneous rough differential equations, see \cite{FrizVictoir2010,COUTIN20183899}.
We also refer to
\cite[Section~2.2 and Equation~(3.5)]{gassiat2025gradientflowcontrolspace}
for an explicit expression of the derivative in terms of the
Jacobian flow and a Young integral.
The argument above provides a self-contained derivation
for the time-dependent vector fields considered here,
without approximating the reference rough path by
smooth lifts.
As in the rest of this section, we express these bounds
in terms of the spatial norms of the vector fields,
their time variation, and the controls of the driving
data. Keeping this dependence explicit allows us
to verify the integrability conditions needed for
Gaussian integration by parts and the subsequent
fixed-point argument.
\end{remark}

     \subsection{Global estimates}
We extend the local estimates
to arbitrary time intervals by composing the flow
along a greedy partition and keeping track of the
number of steps. In the spirit of \cite{Cass_2013,Cass_2014}, the resulting dependence on the
accumulated count will allow us to establish the
required Gaussian moment bounds in the next section.
\begin{definition}[Greedy sequence]
Let $w$ be a control on $[0,T]^2$ and $\beta>0$. for a given sub-interval $[s,t]\in[0,T]$, we define recursively the increasing sequence
\[
\left\lbrace\tau_n(w,\beta,[s,t])\right\rbrace_{n\ge 0} = \left\lbrace\tau_n\right\rbrace_{n\ge 0}
\]
recursively by
\[
\tau_0=s,
\]
and, for $n\ge 0$,
\[
\tau_{n+1}
=
\inf\Bigl\{\, t_0 \in [s,t] :
\tau_n < t_0 \leq t
\ ,\
w(\tau_n,t_0) \ge \beta
\Bigr\}
\wedge t,
\]
with the convention that $\inf\varnothing=+\infty$.
We refer to this as the \textit{greedy sequence} associated with $w$.
\end{definition}

\begin{definition}(Accumulated count)
For $\beta>0$, define
\[
N^w_{\beta,[s,t]}
:=
\sup\bigl\{\, n\in \mathbbm{N}\cup\{0\} : \tau_n<t \,\bigr\}+1.
\]
we call $N^w_{\beta,[s,t]}$ the \textit{$\beta$-accumulation count} of $w$ on $[s,t]$.
\end{definition}

\begin{remark}
As noted in \cite[Lemma~4.9]{Cass_2013}, for every $\beta>0$ and every subinterval $[s,t]$, the quantity
$N_{\beta,[s,t]}^w$ is always finite. Furthermore \cite[Corollary 4.10]{Cass_2013} tells us that the set

\[
\mathcal{G}_{\beta,[s,t]}^w
:=
\left\lbrace\tau_n(w,\beta,[s,t]): n=0,1,\dots,N^w_{\beta,[s,t]}\right\rbrace
\]
forms a partition of the interval $[s,t]$.
\end{remark}
For a linear map $A$ between Euclidean spaces, $|A|$ denotes its
operator norm. We use $\llbracket D_x\varphi_{st}\rrbracket_{\mathrm{Lip}}$
for the spatial Lipschitz seminorm of the Jacobian.
     We are now able to write the following global-in-time estimate
     \begin{proposition}\label{proposition : global estimate}
         There exit $C_M>0$ such that for all $s,t$ we have
         \begin{align*}
             \norm{\varphi_{st}-\mathrm{id}}_{ C^1_b}+\ket{D_x\varphi_{st}}_{\mathrm{Lip}}\leq e^{C_MN^{\bX,h,V}_{\kappa_2,[s,t]}}\big(w^\frac{1}{p}_{\bX,h,V}(s,t)+1\big)^2w^\frac{1}{p}_{\bX,h,V}(s,t),
         \end{align*}
         where $N^{\bX,h,V}_{\kappa_2,[s,t]}:=N^{w_{\bX,h,V}}_{\kappa_2,[s,t]}.$
     \end{proposition}
     Before proving Proposition \ref{proposition : global estimate}, we establish a final local-in-time estimate, which can be deduced by direct computation from the local-in-time property of the approximate flow and from the uniform convergence result, namely,
    \begin{lemma}\label{lemma : final local in time estimate}
    for all $w_{\bX,h,V}(s,t)\leq\kappa_2$
     \begin{align*}
         \norm{\varphi_{st}-\mathrm{id}}_{ C^1_b}+\ket{D_x\varphi_{st}}_{\mathrm{Lip}}\less_Mw_{\bX,h,V}^{\frac{1}{p}}(s,t)
     \end{align*}
      \end{lemma}
     
     We are now ready to conclude ;
     \begin{proof}[Proof of Proposition \ref{proposition : global estimate}]
     we proceed as in \cite{AFST_2020_6_29_3_721_0}, 
     let us name $c_M$ the maximum between Lemma \ref{lemma : final local in time estimate} and $L_2$.
     First, naming $R^0_i:=\norm{\varphi_{s\tau_i}-\mathrm{id}}_{\infty}$, we have for all $i\in \llbracket 1,N^{\bX,h,V}_{\kappa_2,[s,t]}\rrbracket$
         \begin{align*}
             R^0_i=\norm{\varphi_{s{\tau_i}}-\mathrm{id}}_{\infty}\leq c_Mw_{\bX,h,V}^\frac{1}{p}(\tau_{i-1},\tau_i) + R^0_{i-1}
         \end{align*}
         and so 
         \begin{equation}\label{equation : precise global estimate 1}
             \norm{\varphi_{st}-\mathrm{id}}_\infty\leq c_MN^{\bX,h,V}_{\kappa_2,[s,t]} w_{\bX,h,V}^\frac{1}{p}(s,t).       
        \end{equation}
        For the derivative, again, this time $R^1_i:=\sup_{x\in\RR^d}\abs{D_x\varphi_{s\tau_i}(x)-I_d}$
        \begin{align*}
            R^1_i
            &\leq c_Mw^\frac{1}{p}_{\bX,h,V}(\tau_{i-1},\tau_i) + R^1_{i-1}\left( 1 + c_M\right)
        \end{align*}
        giving, 
        \begin{equation}\label{equation : precise global estimate 2}
            \sup_{x\in\RR^d}\abs{D_x\varphi_{st}(x)-I_d}\leq e^{N^{\bX,h,V}_{\kappa_2,[s,t]} \ln(1+c_M)}w_{\bX,h,V}^\frac{1}{p}(s,t).
        \end{equation}
        Finally for the Lipschitz norm of the differential we redefine, for a given $x,y\in \RR^d$, $R^2_{i}:=\abs{D_x\varphi_{s\tau_i}(x)-D_x\varphi_{s\tau_i}(y)}$. Then
        \begin{align*}
             R^2_i\leq\norm{D_x\varphi_{\tau_{i-1}\tau_i}}_{\infty}R^2_{i-1}+\ket{D_x\varphi_{\tau_{i-1}\tau_i}}_{\mathrm{Lip}}\abs{\varphi_{s\tau_{i-1}}(x)-\varphi_{s\tau_{i-1}}(y)}\norm{D_x\varphi_{s\tau_{i-1}}}_\infty
        \end{align*}
        Using Lemma \ref{lemma : final local in time estimate} we directly get  
        \begin{align*}
            R^2_i\leq& \left(c_Mw_{\bX,h,V}^\frac{1}{p}(\tau_{i-1},\tau_i)+1\right)R^2_{i-1}\\
            &+c_Mw_{\bX,h,V}^\frac{1}{p}(\tau_{i-1},\tau_i)\abs{\varphi_{s\tau_{i-1}}(x)-\varphi_{s\tau_{i-1}}(y)}\left(e^{N^{\bX,h,V}_{\kappa_2,[s,\tau_{i-1}]} \ln(1+c_M)}w_{\bX,h,V}^\frac{1}{p}(s,\tau_{i-1})+1\right)\\
            \leq& \left(c_M\kappa_2^\frac{1}{p}+1\right)R^2_{i-1}\\
            &+c_Mw_{\bX,h,V}^\frac{1}{p}(\tau_{i-1},\tau_i)\left(e^{N^{\bX,h,V}_{\kappa_2,[s,t]} \ln(1+c_M)}w_{\bX,h,V}^\frac{1}{p}(s,t)+1\right)^2\abs{x-y}.
        \end{align*}
        Hence, since $R^2_0=0$,
        \begin{align*}
            \ket{D_x\varphi_{st}}_{\mathrm{Lip}}
            \leq& w_{\bX,h,V}^\frac{1}{p}(s,t)\left(e^{N^{\bX,h,V}_{\kappa_2,[s,t]} \ln(1+c_M)}w_{\bX,h,V}^\frac{1}{p}(s,t)+1\right)^2\left(e^{N^{\bX,h,V}_{\kappa_2,[s,t]}\ln{(1+c_M)}}+1\right)\\
            \leq& w_{\bX,h,V}^\frac{1}{p}(s,t)\left(w_{\bX,h,V}^\frac{1}{p}(s,t)+1\right)^2\left(e^{2N^{\bX,h,V}_{\kappa_2,[s,t]}\ln{(1+c_M)}}+1\right)^2.
        \end{align*}
        Since $N_{\kappa_2,[s,t]}^{\bX,h,V}\ge1$, we have
\begin{align*}
    \Big(
        e^{2N_{\kappa_2,[s,t]}^{\bX,h,V}\ln(1+c_M)}+1
    \Big)^2
    &\le
    4e^{4N_{\kappa_2,[s,t]}^{\bX,h,V}\ln(1+c_M)}
    \\
    &\le
    e^{N_{\kappa_2,[s,t]}^{\bX,h,V}
       (4\ln(1+c_M)+2\log 2)}.
\end{align*}
Thus, choosing
\[
    C_M\geq
    \max\bigl\{c_M,\;4\log(1+c_M)+2\log 2\bigr\},
\]

which depends only on $M$, we obtain
        \begin{equation}\label{equation : precise global estimate 3}
            \ket{D_x\varphi_{st}}_{\mathrm{Lip}}\leq e^{C_MN^{\bX,h,V}_{\kappa_2,[s,t]}}\left(w^\frac{1}{p}_{\bX,h,V}(s,t)+1\right)^2w^\frac{1}{p}_{\bX,h,V}(s,t)
        \end{equation}
     \end{proof}

\begin{remark}\label{rem : young}
For every $(s,t)\in\Delta_T$ and $x\in\RR^d$,
\[
    D_x\varphi_{\cdot t}(\varphi_{s\cdot}(x))
    V_\cdot(\varphi_{s\cdot}(x))
    \in
    \cC_{[s,t]}^{\var{p}}
    \bigl(\cL(\RR^d;\RR^d)\bigr).
\]
Indeed, the flow property, the spatial chain rule
and \eqref{equation : precise global estimate 2}
give, for $s\le u\le v\le t$,
\begin{align*}
    \norm{
        \delta\Bigl(
            D_x\varphi_{\cdot t}(\varphi_{s\cdot}(x))
            V_\cdot(\varphi_{s\cdot}(x))
        \Bigr)_{uv}
    }
    &=
    \norm{
        D_x\varphi_{vt}(\varphi_{sv}(x))
        \bigl(
            D_x\varphi_{uv}V_u
            -V_v\circ\varphi_{uv}
        \bigr)(\varphi_{su}(x))
    }
    \\
    &\le
    \sup_{r\in[s,t]}
    \norm{D_x\varphi_{rt}}_{\infty;\RR^d}
    \norm{
        D_x\varphi_{uv}V_u
        -V_v\circ\varphi_{uv}
    }_\infty
    \\
    &\le
    \left(
        1+
        e^{C_MN_{st}}
        w_{\bX,h,V}^{1/p}(s,t)
    \right)
    \norm{
        D_x\varphi_{uv}V_u
        -V_v\circ\varphi_{uv}
    }_\infty.
\end{align*}
where $N_{st}:=N^{\bX,h,V}_{\kappa_2,[s,t]}$. Moreover, using also
\eqref{equation : precise global estimate 1},
\begin{align*}
    \norm{
        D_x\varphi_{uv}V_u
        -V_v\circ\varphi_{uv}
    }_\infty
    &\le
    \norm{D_x\varphi_{uv}-I_d}_\infty
    \norm{V_u}_\infty
    +\norm{V_u-V_v}_\infty
    +\norm{D_xV_v}_\infty
     \norm{\varphi_{uv}-\mathrm{id}}_\infty
    \\
    &\lesssim_M
    e^{C_MN_{uv}}
    w_{\bX,h,V}^{1/p}(u,v)
    +w_V^{1/q}(u,v),
\end{align*}

Since the accumulated count decreases under interval
restriction, superadditivity of the controls and
$p/q\ge1$ (used for the isolated time variation
of $V$) give, for every $[u,v]\subset[s,t]$,
\[
    \ket{
        D_x\varphi_{\cdot t}(\varphi_{s\cdot}(x))
        V_\cdot(\varphi_{s\cdot}(x))
    }_{\var{p};[u,v]}
    \lesssim_M
    e^{2C_M
       N_{st}}
    \left(1+w_{\bX,h,V}^{1/p}(s,t)\right)
    \left(
        w_{\bX,h,V}^{1/p}(u,v)
        +w_V^{1/q}(u,v)
    \right),
\]
This proves the assertion.
\end{remark}

     From Remark \ref{remark : C^1_b improved bound with approx flow}, \ref{remark : safety} and Lemma \ref{lemma : taylor first order} one directly get the following local result.
     \begin{lemma}
         for all $s,t$ such that $w_{\bX,h,V}(s,t)\leq\kappa_2$ and $f\in\dot C^{1+\ell}_b$, for $\ell\in\bbrace{1,2}$ we have
         \begin{align*}
             \norm{f\circ\varphi_{st}-(\mathrm{id}+(X_{st}+\delta h_{st})V_s)f}_{C^{\ell-1}_b}\less_{M}\norm{f}_{\dot C^{1+\ell}_b} w_{\bX,h,V}^\frac{2}{p}(s,t)
         \end{align*}
     \end{lemma}
     The previous lemma allows us to obtain a global-in-time estimate;
    \begin{proposition}\label{prop : global estiamte taylor first order}
        For all $s,t\in\Delta_T$ and $f\in\dot C^{1+\ell}_b$, for $\ell\in\bbrace{1,2}$, we have 
        \begin{align*}
            \norm{f\circ\varphi_{st}-(\mathrm{id}+(X_{st}+\delta h_{st})V_s)f}_{C^{\ell -1}_b}\less&_M\norm{f}_{\dot C^{1+\ell}_b}e^{N^{\bX,h,V}_{\kappa_2,[s,t]}C_M}\left(w_{\bX,h,V}^\frac{1}{p}(s,t)+1\right)w^\frac{2}{p}_{\bX,h,V}(s,t)
        \end{align*}
    \end{proposition}
    \begin{proof}
       Given $s,t\in[0,T]$, suppose $w_{\bX,h,V}(s,t)>\kappa_2$, then
       \begin{align*}
           w^{1/p}_{\bX,h,V}(s,t)\leq \kappa^{-1/p}_2w^{2/p}_{\bX,h,V}(s,t).
       \end{align*}
       So we have
       \begin{align*}
            f\circ\varphi_{st}-(\mathrm{id}+(X_{st}+\delta h_{st})V_s)f
        =&\sum_{i=0}^{N-1}\left(f\circ\varphi_{\tau_i\tau_{i+1}}-(\mathrm{id}+(X_{\tau_i\tau_{i+1}}+\delta h_{\tau_i\tau_{i+1}})V_{\tau_i})f\right)\circ\varphi_{s\tau_i}\\
        &+\sum_{i=0}^{N-1}\left(X_{\tau_i\tau_{i+1}}+\delta h_{\tau_i\tau_{i+1}}\right)\Big\lbrace(V_{\tau_i}f)\circ\varphi_{s\tau_i} -(V_sf)\Big\rbrace
       \end{align*}
       This yield directly, for $\ell=1$
    \begin{align}
        \Big|f\circ\varphi_{st}&-(\mathrm{id}+(X_{st}+\delta h_{st})V_s)f\Big|\notag \\ \less_M & \norm{f}_{\dot C^2_b}N^{\bX,h,V}_{\kappa_2,[s,t]}w^\frac{2}{p}_{\bX,h,V}(s,t) +w_{\bX,h}^\frac{1}{p}(s,t)\norm{f}_{\dot C^2_b}\sum_{i=0}^{N-1} \abs{\varphi_{s\tau_i}-\mathrm{id}}+\norm{V_{\tau_i}-V_s}_\infty \notag\\
        \less_M & \norm{f}_{\dot C^2_b}N^{\bX,h,V}_{\kappa_2,[s,t]}w^\frac{2}{p}_{\bX,h,V}(s,t) 
        +w_{\bX,h}^\frac{1}{p}(s,t)\norm{f}_{\dot C^2_b}N^{\bX,h,V}_{\kappa_2,[s,t]}\left(N^{\bX,h,V}_{\kappa_2,[s,t]} w_{\bX,h,V}^\frac{1}{p}(s,t)+2M\right) \notag\\
        \less_M & \norm{f}_{\dot C^2_b}(N_{\kappa_2,[s,t]}^{\bX,h,V})^2w^\frac{2}{p}_{\bX,h,V}(s,t).
    \end{align}
    where we used \eqref{equation : precise global estimate 1} in the second to last inequality. If $\ell=2$, then 
    \begin{align*}
        D\big(f\circ\varphi_{st}-(\mathrm{id}+(X_{st}+&\delta h_{st})V_s)f\big)\\
        =&
        \sum_{i=0}^{N-1}D\left(f\circ\varphi_{\tau_i\tau_{i+1}}-(\mathrm{id}+(X_{\tau_i\tau_{i+1}}+\delta h_{\tau_i \tau_{i+1}})V_{\tau_i})f\right)(\varphi_{s\tau_i})D_x\varphi_{s\tau_i}\\
        &+\sum_{i=0}^{N-1}\left(X_{\tau_i\tau_{i+1}}+\delta h_{\tau_i\tau_{i+1}}\right)\Big\lbrace D(V_{\tau_i}f)(\varphi_{s\tau_i})D_x\varphi_{s\tau_i} -D(V_sf)\Big\rbrace
    \end{align*}
    Hence,
\begin{align*}
\Big\|
D\Bigl(
f&\circ\varphi_{st}
-(\mathrm{id}+(X_{st}+\delta h_{st})V_s)f
\Bigr)
\Big\|_\infty \\
\lesssim_M &
\norm{f}\,
e^{
    N^{\bX,h,V}_{\kappa_2,[s,t]}
    \ln(1+C_M)
}
w_{\bX,h,V}^{\frac1p}(s,t)
N^{\bX,h,V}_{\kappa_2,[s,t]}
w_{\bX,h,V}^{\frac2p}(s,t)
\\
& + w_{\bX,h,V}^{\frac1p}(s,t)
  \norm{f}\,
  N^{\bX,h,V}_{\kappa_2,[s,t]}
\Bigl(
    e^{
        N^{\bX,h,V}_{\kappa_2,[s,t]}
        \ln(1+C_M)
    }
    w_{\bX,h,V}^{\frac1p}(s,t)
    + 2M
    + N^{\bX,h,V}_{\kappa_2,[s,t]}
      w_{\bX,h,V}^{\frac2p}(s,t)
\Bigr)
\\
\lesssim_M &
\norm{f}\,
e^{
    N^{\bX,h,V}_{\kappa_2,[s,t]} C_M
}
\Bigl(
    w_{\bX,h,V}^{\frac1p}(s,t)+1
\Bigr)
w_{\bX,h,V}^{\frac2p}(s,t).
\end{align*}
where $C_M$ denotes a possibly larger constant depending only
on $M$, obtained by absorbing the preceding factors into the
exponential, as in the proof of
Proposition~\ref{proposition : global estimate}.
    \end{proof}
    \subsection{Stability estimate with respect to the vector field}
    We now compare the solution flows and their spatial
Jacobians for two families of vector fields.
By adjoining an auxiliary spatial variable, we reduce
this comparison to the spatial estimates obtained above.

    In the following, for a given non vanishing control $w$ defined on $[0,T]$ we define the re-normalized control $\bar w(s,t):=\frac{w(s,t)}{w(0,T)}$, otherwise we set $\bar{w}(s,t):=0$.
\begin{proposition}\label{prop : vector field local-in time variation}
Given two Vector field $V_1$ and $V_2$ satisfying Assumption \ref{assumption : vector field reg}, there exist $\kappa'>0$ depending only on $M$, such that we have, for all $w_{\bX,h,V_1}(s,t)+ w_{\bX,h,V_2}(s,t)\leq\kappa'$ and
$x,y\in\RR^d$,
    \begin{align*}
\abs{
    \left(\varphi_{st}^{V^1}(x)-x\right)
    -
    \left(\varphi_{st}^{V^2}(y)-y\right)
}
+{}&
\abs{
    D_x\varphi_{st}^{V^1}(x)
    -
    D_x\varphi_{st}^{V^2}(y)
}
\\
&\hspace{4em}\less_{M}
\mathfrak{w}^{\frac{1}{p}}(s,t)
\left(
    \norm{V^1-V^2}_{\var{q};[0,T];C_b^4}
    +
    \abs{x-y}
\right).
\end{align*}
    where $\mathfrak{w}^\rho(s,t):=w^\rho_{\bX,h,V_1}(s,t)+w^\rho_{\bX,h,V_2}(s,t)+w^{\rho-\frac{1}{q}}_{\bX,h}\bar w^\frac{1}{q}_{V^1-V^2}+w_{\bX,h}^\rho(s,t)$.
\end{proposition}
\begin{proof}

First, set
\[
    \vartheta:=
    \left(
        3w_{\bX,h}^{1/q}
        +w_{V^1}^{1/q}
        +w_{V^2}^{1/q}
        +\bar w_{V^1-V^2}^{1/q}
    \right)^q.
\]
By Remark~\ref{rem : combination controls}, applied
to $3^q w_{\bX,h}$, $w_{V^1}$, $w_{V^2}$ and
$\bar w_{V^1-V^2}$, $\vartheta$ is a control.
Substituting
\[
    w_{\bX,h,V^i}^{\rho}
    =
    w_{\bX,h}^{\rho}
    +w_{\bX,h}^{\rho-1/q}w_{V^i}^{1/q},
    \qquad i=1,2,
\]
into the definition of $\mathfrak w$ gives
\[
    \mathfrak w^\rho
    =
    w_{\bX,h}^{\rho-1/q}
    \left(
        3w_{\bX,h}^{1/q}
        +w_{V^1}^{1/q}
        +w_{V^2}^{1/q}
        +\bar w_{V^1-V^2}^{1/q}
    \right)
    =
    w_{\bX,h}^{\rho-1/q}\vartheta^{1/q}.
\]
Taking the $1/\rho$ power gives
\[
    \mathfrak w
    =
    w_{\bX,h}^{1-\frac1{q\rho}}
    \vartheta^{\frac1{q\rho}}.
\]
Since the two exponents are nonnegative and sum to one,
Lemma~\ref{lemma : product} shows that $\mathfrak w$
is a control.

    Next, set
\[
    \Delta^V
    :=
    \norm{V^1-V^2}_{\var{q};[0,T];C_b^4}.
\]
If $\Delta^V=0$, the two vector fields coincide,
and the claim follows from the spatial estimates
established above. We may therefore assume
$\Delta^V>0$. We then define
   \begin{align*}
        \bF:[0,T]\times\RR^d\times\RR &\longrightarrow \RR^{d\otimes2}\\
        (t,(x,\lambda))&\longmapsto \bF(t,x,\lambda):=(\Delta^V)^{-1} \bar\rchi(\lambda)\Big(V_1(t,x)\left(\Delta^V-\lambda\right)+\lambda V_2(t,x)\Big).
\end{align*}
Where $\bar \rchi (\lambda):=\rchi\left(\frac{\lambda}{\Delta^V+1}\right)$, for $\rchi$ a bump function on $\RR$ such that $\rchi\lvert_{\left[0,1\right]}\equiv 1$, $0\leq\rchi\leq1$ and $\rchi\lvert_{\left[-1,2\right]^c}\equiv 0$.
We now construct a new vector field 
\begin{align*}
    W(t,(x,\lambda)):=\begin{pmatrix}
\bF(t,x,\lambda)\\
0
\end{pmatrix}
\end{align*}
hence, $w_W=w_\bF$. We therefore obtain that the solution flow $\varphi^W$ of the RDE associated to $W$, when evaluated in $(x,\lambda)\in\RR^d\times\RR$, since the second component of $W$ is null, is
\begin{align*}
    \varphi^W_{st}(x,\lambda)&=
    \begin{pmatrix} 
\varphi^{\bF^\lambda}_{st}(x)\\
\lambda
\end{pmatrix}
\end{align*} 
where $\bF_t^\lambda(x):=\bF_t(x,\lambda)$. Hence evaluating in
$0$ and $\Delta^V$, the flow is given by
\begin{align}\label{eq : identification}
    \varphi^W_{st}(x,0)&=
    \begin{pmatrix} 
\varphi^{V_1}_{st}(x)\\
0
\end{pmatrix}
 &&\varphi^W_{st}(x,\Delta^V)=\begin{pmatrix} 
\varphi^{V_2}_{st}(x)\\
\Delta^V
\end{pmatrix}.
\end{align}
Furthermore, one get, for $t\in[0,T]$, $n\in\llbracket 0,4\rrbracket$ and $\left(h_j\right)_{1\leq j\leq n}:=(h^\lambda_j,h_j^x)_{1\leq j\leq n}\in(\RR\times\RR^d)^n$, 
\begin{multline} \label{eq : product rule}
    \langle\Delta^VD_{(\lambda,x)}^n\bF_t(\lambda,x),\otimes _{j=1}^nh_j\rangle \\
    =\sum_{S\subseteq\llbracket 1, n\rrbracket}\bar\rchi^{(\abs{S})}(\lambda)\left(\prod_{j\in S}h^\lambda_j\right)\langle D_x^{n-\abs{S}}\Big(V^1_t\left(\Delta^V -\lambda\right)+\lambda V^2_t \Big)(x),\otimes_{j\in S^c} h_j^x\rangle \\
    +\sum_{\substack{S\subseteq\llbracket 1,n\rrbracket\\ \abs{S}\leq n-1}}\bar\rchi^{(\abs{S})}(\lambda)\left(\prod_{j\in S}h^\lambda_j\right)\sum_{k\in S^c}h^\lambda_k\langle D_x^{\abs{S^c}-1}\Big(V^2_t-V^1_t\Big)(x),\otimes_{j\in S^c\backslash\lbrace k \rbrace} h_j^x\rangle, 
\end{multline}

where 
$\emptyset\subseteq \llbracket 1, n \rrbracket$. remarking that $\norm{\bar\rchi}\less_\rchi 1$ we can deduce from \eqref{eq : product rule} the following 
\begin{align*}
    \Delta^V\norm{\bF}_{C_TC^4_b}\less_{\rchi,n}&\sup_{\lambda\in[-(\Delta^V+1),2(\Delta^V+1)]}\left\lbrace\Delta^V\norm{V^1}_{C_TC^4_b}+\abs{\lambda}\norm{V^1-V^2}_{C_TC^4_b}\right\rbrace\\
    &+\norm{V^1-V^2}_{C_TC^4_b}.
\end{align*}
Since $\norm{V^1-V^2}_{C_TC^4_b}\leq\Delta^V$, and for $\lambda\in[-(\Delta^V+1),2(\Delta^V+1)]$ it gives that $\abs{\lambda}
\leq 2( \Delta^V+1)$,
we get 
\begin{align}
    \norm{\bF}_{C_TC^4_b}&\less_{\rchi}\norm{V^1}_{C_TC^4_b}+ \norm{V^1-V^2}_{C_TC^4_b}+1 \notag \\
    &\less_{M}1. \label{eq : M'_0 for F}
\end{align}
We remark from \eqref{eq : identification} that
\begin{align}\label{eq : identification 2}
    \varphi^W_{st}(x,0)-\begin{pmatrix}
        x\\0
    \end{pmatrix}-\left\lbrace\varphi_{st}^W(y,\Delta^V)
    -\begin{pmatrix}
        y\\
        \Delta^V
    \end{pmatrix}
    \right\rbrace=\begin{pmatrix}
        \varphi_{st}^{V_1}(x)-x\\
        0
    \end{pmatrix}
    -
    \begin{pmatrix}
        \varphi_{st}^{V_2}(y)-y\\
        0
    \end{pmatrix}
\end{align}
and, since
\begin{align*}
    D_x\varphi_{st}^W(x,\lambda)
    =\begin{pmatrix}
        D_x\varphi^{\bF^{\lambda}}_{st}(x)
        \\
        0
    \end{pmatrix},
\end{align*}
we also obtain
\begin{align}\label{eq : identification 3}
    D_x\varphi^W_{st}(x,0)
    -
    D_x\varphi^W_{st}(y,\Delta^V)
    =
    \begin{pmatrix}
        D_x\varphi^{V_1}_{st}(x)
        \\
        0
    \end{pmatrix}
    -
    \begin{pmatrix}
        D_x\varphi^{V_2}_{st}(y)
        \\
        0
    \end{pmatrix}.
\end{align}
Finally, with the constant in \eqref{eq : M'_0 for F} only depend en $M$, we get the existence of a $\bar\kappa,\bar L>0$ (only depending on $M$) such that for all $w_{\bX,h,\bF}(s,t)\leq\bar\kappa$ we have, once the the identification as been made trough the equality \eqref{eq : identification 2} and \eqref{eq : identification 3}, 
\begin{align*}
    \abs{\varphi_{st}^{V^1}(x)-x-\left(\varphi_{st}^{V^2}(y)-y\right)}+\abs{D_x\varphi_{st}^{V^1}(x)-D_x\varphi_{st}^{V^2}(y)}\leq \bar L w^\frac{1}{p}_{\bX,h,\bF}(s,t)\left(\Delta^V+\abs{x-y}\right).
\end{align*}
It remains to analyses $w_{\bX,h,\bF}$ and subsequently $\norm{\delta\bF_{st}}_{C^4_b}$. Again from \eqref{eq : product rule} taking an increment in time give
\begin{align*}
    \Delta^V\norm{\delta\bF_{st}}_{C^4_b}\less_{\rchi}&\sup_{\lambda\in[-(\Delta^V+1),2(\Delta^V+1)]}\left\lbrace\Delta^V\norm{\delta V_{st}^1}_{C^4_b}+\abs{\lambda}\norm{\delta(V^1-V^2)_{st}}_{C^4_b}\right\rbrace\\
    &+\norm{\delta(V^1-V^2)_{st}}_{C^4_b}.
\end{align*}
The last inequality yield
\begin{align}
    \norm{\delta\bF_{st}}_{C^4_b}&\less w_{V^1}^{\frac{1}{q}}(s,t)+(\Delta^V)^{-1}(\Delta^V+1)w^{\frac{1}{q}}_{V^1-V^2}(s,t) \notag.
    \end{align}
Hence, recalling again that $w^\frac{1}{q}_{V^1-V^2}\leq \Delta^V$, more precisely $\bar w^\frac{1}{q}_{V^1-V^2} \geq (\Delta^V)^{-1}w^\frac{1}{q}_{V^1-V^2}$,
\begin{align}
    w^\frac{1}{q}_\bF(s,t)&\less w^{\frac{1}{q}}_{V^1}(s,t)+w^{\frac{1}{q}}_{V^1-V^2}(s,t)+\bar w^\frac{1}{q}_{V^1-V^2}(s,t) \label{eq : domination control mixed vector}\\
    &\less w^{\frac{1}{q}}_{V^1}(s,t)+w^{\frac{1}{q}}_{V^2}(s,t)+\bar w^\frac{1}{q}_{V^1-V^2}(s,t) \notag\\
     &\less w^{\frac{1}{q}}_{V^1}(s,t)+w^{\frac{1}{q}}_{V^2}(s,t)+1 \label{eq : control for bF}
\end{align}
Multiplying \eqref{eq : control for bF} by $w_{\bX,h}^{\rho-1/q}$ and adding
$w_{\bX,h}^{\rho}$ gives, by \eqref{def : control},
\[
    w_{\bX,h,F}^{\rho}
    \lesssim_M
    w_{\bX,h,V^1}^{\rho}
    +w_{\bX,h,V^2}^{\rho}
    +w_{\bX,h}^{\rho-1/q}.
\]
Since $w_{\bX,h}\le w_{\bX,h,V^i}$ and $\rho-1/q>0$,
choosing $\kappa'>0$ sufficiently small, depending only on $M$,
ensures that
\[
    w_{\bX,h,V^1}(s,t)+w_{\bX,h,V^2}(s,t)\le\kappa'
    \quad\Longrightarrow\quad
    w_{\bX,h,F}(s,t)\le\bar\kappa.
\]
The local estimate therefore applies for the control $w_{\bX,h,F}$,
and \eqref{eq : domination control mixed vector} gives $w_{\bX,h,F}\lesssim_M \mathfrak{w}$, yielding the desired bound.
\end{proof}

Furthermore, using Lemma~\ref{lemma : comparaison accumulated count},
we directly obtain the following estimate by combining
the construction in the proof of
Proposition~\ref{prop : vector field local-in time variation}
with Proposition~\ref{proposition : global estimate}.
\begin{proposition}\label{prop : global estimate differences}
    \begin{multline*}
        \abs{\left(\varphi_{st}^{V^1}(x)-x\right)-\left(\varphi_{st}^{V^2}(y)-y\right)}+\abs{D_x\varphi_{st}^{V^1}(x)-D_x\varphi_{st}^{V^2}(y)}\\ 
         \less_M e^{C_MN^{\bX,h,V^1,V^2}_{\kappa',[s,t]}}\big(\mathfrak{w}^\frac{1}{p}(s,t)+1\big)^2\mathfrak{w}^\frac{1}{p}(s,t)\left(\norm{V^1-V^2}_{\var{q};[0,T];C_b^4}+\abs{x-y}\right)
    \end{multline*}
    for $N^{\bX,h,V^1,V^2}_{\kappa',[s,t]}:=N^{w_{\bX,h,V^1}+w_{\bX,h,V^2}}_{\kappa',[s,t]}$.
\end{proposition}
\begin{proof}
Set
\[
    \Delta_V
    :=
    \|V^1-V^2\|_{\var{q};[0,T];C_b^4}.
\]
If $\Delta_V=0$, the claim follows from the spatial estimates in
Proposition~\ref{proposition : global estimate}.
Otherwise, let $W$ be the augmented family constructed in the proof of
Proposition~\ref{prop : vector field local-in time variation}.
Let $\varphi^W$ be its associated solution flow and set
\[
    a:=(x,0),
    \qquad
    b:=(y,\Delta_V).
\]

The identities defining the augmented flow give
\[
\begin{aligned}
    \Big(\varphi^W_{st}
        -\mathrm{id}_{\RR_x^d\times\RR_\lambda}\Big)(a)
    =
    \bigl(\varphi^{V^1}_{st}(x)-x,0\bigr), \quad
    \Big(\varphi^W_{st}
        -\mathrm{id}_{\RR_x^d\times\RR_\lambda}\Big)(b)
    =
    \bigl(\varphi^{V^2}_{st}(y)-y,0\bigr).
\end{aligned}
\]
Differentiating with respect to the spatial variable also gives
\[
\begin{aligned}
    D_x\Big(\varphi^W_{st}
        -\mathrm{id}_{\RR_x^d\times\RR_\lambda}\Big)(a)
    =
    \bigl(D_x\varphi^{V^1}_{st}(x)-I_d,0\bigr),\quad
    D_x\Big(\varphi^W_{st}
        -\mathrm{id}_{\RR_x^d\times\RR_\lambda}\Big)(b)
    =
    \bigl(D_x\varphi^{V^2}_{st}(y)-I_d,0\bigr).
\end{aligned}
\]
Since the spatial derivative is a restriction of the full derivative,
\[
    \ket{D_x\varphi^{\bF^\lambda}_{st}-I_d}_{\mathrm{Lip};\RR^d}
    \le
    \ket{D_{(x,\lambda)}\varphi^W_{st}
        -I_{d+1}}_{\mathrm{Lip};\RR^{d}_x\times\RR_\lambda},
\]
we can apply Proposition~\ref{proposition : global estimate} to the
augmented flow yields the desired estimate, using the control domination
$w_{\bX,h,W}\lesssim \mathfrak w$ from
\eqref{eq : domination control mixed vector}, together with the
comparison of accumulation counts.
\end{proof}
The same construction also gives a stability estimate
for the first-order Taylor remainder.
\begin{proposition}\label{Prop : global taylor first order differences} 
    \begin{multline*}
        \abs{(f\circ\varphi_{st}^{V^1}-(\mathrm{id}+(X_{st}+\delta h_{st})V^1_s)f)(x)-\left\lbrace f\circ\varphi_{st}^{V^2}-(\mathrm{id}+(X_{st}+\delta h_{st})V^2_s)f\right\rbrace(y)} 
        \\ \less_M\norm{f}_{\dot C^{3}_b}e^{C_MN^{\bX,h,V^1,V^2}_{\kappa',[s,t]}}\left(\mathfrak{w}^\frac{1}{p}(s,t)+1\right)\mathfrak{w}^\frac{2}{p}(s,t)\left(\norm{V^1-V^2}_{\var{q};[0,T];C_b^4}+\abs{x-y}\right)
    \end{multline*}
\end{proposition}

\begin{proof}
The proof follows the same argument as that of
Proposition~\ref{prop : global estimate differences}, using
the same augmented construction. This time, we apply the
$C^1$ estimate in
Proposition~\ref{prop : global estiamte taylor first order}
to the lifted test functions in $\dot C^3_b$ of the form $\widetilde f(x,\lambda):=f(x)$.
\end{proof}


\section{Gaussian process and stability estimates in complementary Young regime} \label{sec : gaussian intro}
We now apply the preceding deterministic estimates
to equations driven by Gaussian rough paths.
The Duhamel formula identifies the Cameron--Martin
derivative of the solution flow, allowing Gaussian
integration by parts to yield the required time
regularity and stability estimates for the associated
law curves, as outlined in the introduction.

\subsection{The Cameron--Martin space and Gaussian integration by parts}
\label{sec:cameron-martin}

We collect here the Gaussian-analytic facts used below, mostly following the
introduction of \cite[Sec.~2.1]{Gassiat_2024}; for the Malliavin-calculus background see
\cite{nualart2006malliavin}.

\addtocontents{toc}{\protect\setcounter{tocdepth}{1}}
\subsection*{Gaussian analysis}\leavevmode
\addtocontents{toc}{\protect\setcounter{tocdepth}{2}}
Let $X=(X^1,\dots,X^d)$ be a centred Gaussian process
with continuous sample paths and $X_0=0$ almost surely. We work on the canonical
space
\[
    \Omega:=C([0,T];\mathbbm R^d),\qquad
    \mathcal F:=\mathcal B(\Omega),\qquad
    \mathbbm P:=\cL(X),
\]
equipped with the supremum norm, and take $X$ to be
the coordinate process, $X_t(\omega)=\omega_t$.
Its covariance is
\[
    R(s,t):=\mathbbm E[X_s\otimes X_t]
    \in\mathbbm R^{d\times d}.
\]
By Fernique's theorem,
$\mathbbm E[\exp(\beta\|X\|_\infty^2)]<\infty$
for some $\beta>0$.

\begin{definition}\label{def:cm-space}
The first Wiener chaos of $X$ is
\[
    \mathcal W_1
    :=
    \overline{\operatorname{span}
    \{X_t^i:t\in[0,T],\ i=1,\dots,d\}}^{L^2(\mathbbm P)}.
\]
The Cameron--Martin space of $X$ is
\[
    \mathcal H=\mathcal H^X
    :=
    \left\{
        h\in\Omega:
        h_t=\mathbbm E[ZX_t]\text{ for all }t\in[0,T],
        \text{ for some }Z\in\mathcal W_1
    \right\}.
\]
For each $h\in\mathcal H$, the representing element
$Z\in\mathcal W_1$ is unique, we denote it by $W(h)$.

The inner product
\[
    \langle h,g\rangle_{\mathcal H}
    :=\mathbbm E[W(h)W(g)],
    \qquad
    \|h\|_{\mathcal H}:=\|W(h)\|_{L^2(\mathbbm P)},
\]
makes $\mathcal H$ a separable Hilbert space.
\end{definition}

For every $t\in[0,T]$ and $i\in\{1,\dots,d\}$,
where $e_i$ denotes the $i$-th standard basis vector, we therefore have
\[
    R(\cdot,t)e_i
    =\mathbbm E[X_t^iX_\cdot]\in\mathcal H,
    \qquad
    W\bigl(R(\cdot,t)e_i\bigr)=X_t^i.
\]
Consequently, for every $h\in\mathcal H$,
\begin{equation*}\label{eq:reproducing}
    \big\langle h,R(\cdot,t)e_i\big\rangle_{\mathcal H}
    =\mathbbm E[W(h)X_t^i]
    =h_t^i.
\end{equation*}
The paths $R(\cdot,t)e_i$, with $t\in[0,T]$ and
$i=1,\dots,d$, hence form a dense linear span in $\mathcal H$.

The embedding $\mathcal H\hookrightarrow C_T\mathbbm R^d$
is continuous, indeed by Cauchy--Schwarz,
\[
    \|h\|_\infty\le\sigma\|h\|_{\mathcal H},
    \qquad
    \sigma:=
    \sup_{t\in[0,T]}
    \bigl(\mathbbm E|X_t|^2\bigr)^{1/2}.
\]

We will consider differentiability of path functionals
$F$ along Cameron--Martin translations, through the
map $h\mapsto F(\omega+h)$ on $\mathcal H$.

\begin{definition}\label{def:c1h}\cite{friz.hairer:20:course}
A map $F\colon\Omega\to\mathbbm{R}$ is \emph{$\mathcal{H}$-differentiable at}
$\omega\in\Omega$ if $h\mapsto F(\omega+h)$ is Fréchet differentiable at
$0\in\mathcal{H}$; identifying the derivative with an element
$DF(\omega)\in\mathcal{H}$ by the Riesz representation theorem, this means
\[
  F(\omega+h)=F(\omega)+\langle DF(\omega),h\rangle_{\mathcal{H}}
  +o\big(\|h\|_{\mathcal{H}}\big)
  \quad\text{as}\quad\|h\|_{\mathcal{H}}\to 0 .
\]
We say that $F$ is \emph{continuously $\mathcal{H}$-differentiable}, written
$F\in C^{1}_{\mathcal{H}}$, if for $\PP$-almost every $\omega$,
\[
\cH\ni h\mapsto F(\omega+h)\in\RR
\]
is continuously differentiable. For $\mathbbm R^n$-valued maps, the definition is applied
componentwise; we denote the corresponding class by
$C^1_{\mathcal H}(\mathbbm R^n)$.
\end{definition}

\begin{remark}\label{rem:malliavin}
The class $C^{1}_{\mathcal{H}}$ is stronger than Malliavin differentiability: if
$F\in C^{1}_{\mathcal{H}}$ with $F\in L^{2}(\mathbbm{P})$ and
$\|DF\|_{\mathcal{H}}\in L^{2}(\mathbbm{P})$, then $F\in\mathbbm{D}^{1,2}$ and its
Malliavin derivative coincides with $DF$. The converse fails, since
$\mathbbm{D}^{1,2}$ only asks for differentiability in an $L^{2}(\mathbbm{P})$
(closure) sense whereas $C^{1}_{\mathcal{H}}$ requires a genuine, everywhere
defined and continuous derivative. For us it therefore suffices to use the
elementary notion of $C^{1}_{\mathcal{H}}$-differentiability together with the
Cameron--Martin formula \eqref{eq:CM}; we need neither the closability of the
derivation operator nor any further Malliavin apparatus.
\end{remark}

Finally we recall the following classical Gaussian integration-by-parts
formula, stated in terms of continuous $\cH$-differentiable map. For completeness, we give a direct proof from the
Cameron--Martin formula in the appendix.
\begin{proposition}\cite{nualart2006malliavin}\label{prop:ibp}
Let $F\in C^1_{\mathcal H}\RR^n$ satisfy
\[
    |F|+\|DF\|_{\cL(\mathcal H;\RR^n)}\in L^2_{\PP}.
\]
Then, for every $h\in\mathcal H$,
\begin{equation}\label{eq:IBP}
    \mathbbm E\big[DF(X)h\big]
    =
    \mathbbm E\big[F(X)W(h)\big],
\end{equation}
where $W(h)$ is the element of the first Wiener chaos representing $h$
in Definition~\ref{def:cm-space}.
\end{proposition}

\addtocontents{toc}{\protect\setcounter{tocdepth}{1}}
\subsection*{Analytic condition}\leavevmode
\addtocontents{toc}{\protect\setcounter{tocdepth}{2}}
Furthermore, we assume that the centered components $X^1,\dots,X^d$ are independent and identically distributed. In that case $\cH^X = \bigoplus_{i=1}^d \cH^{X^i}$. In the present setting the covariance matrix is completely determined by any one of its diagonal components. We therefore set
\begin{align*}
R(s,t):=\mathbbm{E}\big[X_s^1 X_t^1\big].
\end{align*}

We ask it to have finite 2D $(1,\varrho)$-variation for some $\varrho \in [1,3/2)$. More precisely, we demand 
\begin{equation}\label{assumption : covariance}
    V_{(1,\varrho)}\left(R;[s,t]\times[u,v]\right):=\sup_{\substack{(t_i)\in\Pi([s,t])\\
    (t'_j)\in\Pi([u,v])}}\left(\sum _{t'_j}\left(\sum_{t_i}\abs{R^{t_it_{i+1}}_{t'_jt'_{j+1}}}\right)^\varrho
    \right)^{1/\varrho} < \infty,
\end{equation}
where
\begin{align*}
    R^{st}_{uv}:=R(s,u)-R(s,v)-R(t,u)+R(t,v)=\EE\left[X^1_{st}X^1_{uv}\right].
\end{align*}
From this fact it is well known that one can recovers a canonical geometrical $p$-rough path $\bX$ above $X$, for any $p\in(2\varrho,3)$, see \cite{friz.hairer:20:course,FrizVictoir2010}.  Furthermore we also know that 
complementary Young regularity, w.r.t. $p$, holds for elements in $\mathcal H^X$ (see \cite{Friz_2016} for a complete account of the subject),
more precisely for all $h\in \mathcal H^X$ we have
\begin{align*}
    \ket{h}_{\var{\varrho};[s,t]}\less_d\norm{h}_{\mathcal H^X}\sqrt{V_{(1,\varrho)}\left(R;[s,t]^2\right)}.
\end{align*}

\begin{remark}
The covariance assumption implies that the covariance map
satisfies
\[
    R\in
    \cC^{\var{p/2}}
    \bigl([0,T];\cC_T^{\var{1}}\bigr).
\]
In particular, there exists a control $w$ such that
\begin{equation}\label{eq : 1 sided control over the covariance}
    \ket{R^{st}}_{\var{1};[0,T]}
    \le w_R(s,t)^{2/p},
\end{equation}
where $R^{st}:=R(\cdot,t)-R(\cdot,s)$.
Indeed, one may take
\[
    w_R(s,t)
    :=
    V_{(1,p/2)}
    \bigl(R;[0,T]\times[s,t]\bigr)^{p/2}.
\]
This control is finite by
\eqref{assumption : covariance}, since $\varrho<p/2$.
The bound follows directly from the definition of
mixed variation of $R$.
\end{remark}

\begin{remark}
We choose to assume finite mixed $(1,\varrho)$-variation,
although finite two-dimensional $\varrho$-variation of
the covariance would already suffice for the following
computations.

Indeed, under this weaker assumption, we still have
\[
    R\in\cC_T^{\var{p/2}}
    \bigl(\cC_T^{\var{p/2}}\bigr).
\]
A little care is needed here, since finite two-dimensional
$\varrho$-variation, defined over grid partitions,
need not induce a two-dimensional control at the same
exponent. However, since $\varrho<p/2$, it follows from
\cite[Theorem~1]{friz2011notehigherdimensionalpvariation}
that there exists a two-dimensional control $\omega$
such that
\[
    \abs{R^{ab}_{st}}^{p/2}
    \leq\omega([a,b]\times[s,t]).
\]
Consequently, by superadditivity,
\begin{align*}
    \ket{R^{st}}_{\var{p/2};[0,T]}^{p/2}
    &=
    \sup_{\pi\in\Pi([0,T])}
    \sum_{(a,b)\in\pi}\abs{R^{ab}_{st}}^{p/2}\\
    &\leq\omega([0,T]\times[s,t]),
\end{align*}
which yields the claimed regularity, since the right-hand
side defines a control in $(s,t)$.

As $1/p+2/p>1$, Young's inequality would therefore
still apply, at the cost of controlling the $p$-variation
of the integrand. The stronger assumption of finite
mixed $(1,\varrho)$-variation allows us to work with
the supremum norm of the integrand instead, considerably
simplifying the computations that follow. Moreover,
as shown in~\cite{Friz_2016}, this assumption is
satisfied by a large class of Gaussian processes.
\end{remark}

Furthermore we recall result from \cite{Cass_2013} mandatory to establish the $C^1_H$ regularity of the flow, First

\begin{lemma}\label{lemma : h translation gaussain RP}
    If $X=(X^1,\cdots,X^d)$ is a $d$-dimensional gaussian process satisfying the assumptions above, then
    \begin{align*}
        \PP\Big(T_h\bX(\omega)=\bX(\omega+h) : \forall h\in \cH^X\Big)=1.
    \end{align*}
\end{lemma}

Lemma~\ref{lemma : h translation gaussain RP}
identifies Cameron--Martin shifts of the Gaussian process
with Young translations of its rough path lift.
The continuous Fr\'echet differentiability of the solution
flow with respect to these translations, established above,
therefore yields its $C^1_{\mathcal H}$ regularity.
The following estimates will allow us to verify
the integrability conditions required by
Proposition~\ref{prop:ibp}.

\begin{lemma}\label{lemma : brut force integrability result}
If $X$ is a vector valued gaussian process satisfying the above assumptions, then $\norm{\bX}_{\var{p};[0,T]}$ has a Weibull tail with shape parameter $2/\varrho$.
\end{lemma}

As pointed out in \cite{Cass_2014}, one needs finer integrability
estimates than those provided by the rough-path
variation alone. Our global flow bounds involve
exponentials of accumulated counts, whose integrability
follows from the tail estimate below.

\begin{theorem}\cite[Theorem 6.3]{Cass_2013}
    If $X$ is a vector valued gaussian process satisfying the above assumptions, then for any $\beta>0$ and $s<t$ we have that $N^{w_{\bX}}_{\beta,[s,t]}$ has a Weibull tail with shape parameter $2/\varrho$.
\end{theorem}
The previous theorem implies in particular that $(N^{w_\bX}_{\beta,[s,t]})^{1/\varrho}$ has a Gaussian upper tail. Since $2/\varrho>1$, we can conclude that, for any $\beta>0$
\begin{align*}
   e^{N^{w_\bX}_{\beta,[s,t]}}\in \bigcap_{m\in[1,\infty)}L^m.
\end{align*}
Furthermore, from Lemma \ref{lemma : comparaison accumulated count} and \ref{lemma : sum accumulated count} we directly get,
\begin{corollary}\label{lemma : exponential integrability accumulated count V}
    for any $\beta>0$ $s,t\in[0,T]$ we have 
    \begin{align*}
        e^{N^{\bX,h,V}_{\beta,[s,t]}}\in \bigcap_{m\in[1,\infty)}L^m.
    \end{align*}
\end{corollary}

\begin{remark}\label{remark : integrated control}
If $w$ is a random control with $\mathbbm E[w(0,T)]<\infty$, then
$(s,t)\mapsto\mathbbm E[w(s,t)]$ is a deterministic control.
Superadditivity and vanishing on the diagonal follow by taking
expectations. Continuity follows from dominated convergence, since
$0\leq w(s,t)\leq w(0,T)$. This produces the deterministic controls
used below to estimate increments of the law.
\end{remark}

\subsection{Stability estimates in the complementary Young regime}

From now on, we set $h=0$ and we assume that $q\geq\varrho$
and $1/p+1/q>1$, so that
$\mathcal H_X\hookrightarrow C_T^{q\text{-var}}$.
The arguments below also accommodate a fixed deterministic
perturbation of complementary Young regularity.
In particular, a drift can be included by adjoining
time to the driver and enlarging $V$ accordingly.
This addition does not affect the conclusion below
concerning the complementary Young regularity of
the law curve.

For $\varrho\in[1,3/2)$ and $p\in(2\varrho,3)$,
combining the preceding flow estimates with Gaussian
integration by parts yields the following regularity
of the solution laws.

\begin{proposition}\label{Proposition : invariance}
Let $\bX\in WG\Omega_p(\RR^d)$ be the canonical
geometric rough path lift of the Gaussian process
considered above.
Let $V=(V^i)_{1\le i\le d}$ satisfy
Assumption~\ref{assumption : vector field reg}
with finite $q$-variation in time.
Let $\varphi$ denote the solution flow of~\eqref{eq: GdMck-Vlsv}
associated with these data and $h=0$.
Then, for every $x\in\RR^d$,
\[
    \cL(\varphi_{0\cdot}(x))
    \in
    \cC_T^{\var{p/2}}\bigl((\dot C_b^2)^*\bigr).
\]
\end{proposition}

\begin{proof}
We fix $x\in\RR^d$ and throughout this proof, we write $\varphi_{0r}$ for
$\varphi_{0r}(x)$. Take $f\in\dot C^2_b$, from Proposition \ref{prop : global estiamte taylor first order}, given $s\leq t$ we have
\begin{align*}
    \abs{\delta\langle\cL(\varphi_{0\cdot}),f\rangle_{st}}\less_M& \abs{\EE\Big[L^{1,0}_{st}f\circ\varphi_{0s}\Big]}+\norm{f}_{\dot C^2_b}\EE\Big[(N_{\kappa_2,[s,t]}^{\bX,0,V})^2w^\frac{2}{p}_{\bX,0,V}(s,t)\Big].
\end{align*}
To estimate the first term on the right-hand side, we shall
make use of the Gaussian integration-by-parts formula. The square integrability of the
Cameron--Martin derivative of $(V_s^i f)\circ\varphi_{0s}$
follows from the Duhamel formula, Young's inequality and the
Cameron--Martin embedding, together with \eqref{equation : precise global estimate 2}, Remark \ref{rem : young}
and Corollary \ref{lemma : exponential integrability accumulated count V}.

Furthermore since we have
$W(R^{st}e_i)=X_{st}^i$, applying Proposition~\ref{prop:ibp} to
$(V_s^if)\circ\varphi_{0s}$, in the direction $R^{st}e_i$,
and using the chain rule for the Malliavin derivative
together with the Duhamel formula, we obtain
\begin{align*}
    \abs{\EE\Big[L^{1,0}_{st}f\circ\varphi_{0s}\Big]}
    &\le
    \sum_{i=1}^d
    \abs{\EE\Big[X_{st}^i(V_s^if)\circ\varphi_{0s}\Big]}\\
    &=
    \sum_{i=1}^d
    \abs{\EE\left[
        D_x(V_s^if)(\varphi_{0s})
        \int_0^s
        D_x\varphi_{rs}(\varphi_{0r})
        V_r^i(\varphi_{0r})\,\dd R_r^{st}
    \right]}\\
    &\lesssim_M
    \norm{f}_{\dot C_b^2}
    \sum_{i=1}^d
    \EE\left[
        \norm{
            D_x\varphi_{\cdot s}(\varphi_{0\cdot})
            V_\cdot^i(\varphi_{0\cdot})
        }_{\infty;[0,s]}
    \right]
    \llbracket R^{st}\rrbracket_{\var{1};[0,s]}.
\end{align*}
Hence we get
\begin{align*}
     \abs{\delta\langle\cL(\varphi_{0\cdot}),f\rangle_{st}}\less_M&\norm{f}_{\dot C^2_b}\sum_{i=1}^d\EE\Big[\norm{D_x\varphi_{\cdot s}(\varphi_{0\cdot})V^i_\cdot(\varphi_{0\cdot})}_{\infty;[0,s]}\Big]\llbracket R_\cdot^{st}\rrbracket_{\var{1};[0,s]}\\
     &+\norm{f}_{\dot C^2_b}\EE\left[(N_{\kappa_2,[s,t]}^{\bX,0,V})^2w^\frac{2}{p}_{\bX,0,V}(s,t)\right].
\end{align*}
From \eqref{equation : precise global estimate 2}
\begin{align}\label{eq : dhuamel estimate}
    \norm{D_x\varphi_{\cdot s}(\varphi_{0\cdot})V_\cdot(\varphi_{0\cdot})}_{\infty;[0,s]}\less_M&\norm{D_x\varphi_{\cdot s}-I_d}_{\infty;[0,s]\times \RR^d}+1 \notag\\
    \less_M&e^{N^{\bX,0,V}_{\kappa_2,[0,s]}C_M}w_{\bX,0,V}^\frac{1}{p}(0,s)+1.
\end{align}
Finally one can conclude with Remark \ref{remark : integrated control}, Corollary \ref{lemma : exponential integrability accumulated count V} and \eqref{eq : 1 sided control over the covariance} to obtain the integrability requirement and the complementary young regularity. Taking $\norm{f}_{\dot C_b^2}\le1$, we obtain 
\begin{align}
\abs{\delta\langle\cL(\varphi_{0\cdot}),f\rangle_{st}}\less_M&\EE\left[e^{N^{\bX,0,V}_{\kappa_2,[0,T]}C_M}w_{\bX,0,V}^\frac{1}{p}(0,T)+1\right]w_R^\frac{2}{p}(s,t) \notag \\
     &+\EE\left[(N_{\kappa_2,[s,t]}^{\bX,0,V})^\frac{2p}{p-2}\right]^\frac{p-2}{p}\EE\left[w_{\bX,0,V}(s,t)\right]^\frac{2}{p} \label{eq : invariance last inequality}
\end{align}
Hence for all $0\leq s\leq t\leq T$
\begin{align*}
    \ket{\cL\left(\varphi_{0\cdot}(x)\right)}_{\var{p/2};[s,t];(\dot C_b^2)^*}\leq \mathbbm{w}^{2/p}_1(s,t)
\end{align*}
with
\[
    \mathbbm w_1(s,t)^{2/p}
    :=
    \overline C_M K_1
    \left(
        \bigl(\mathbbm E[w_{\bX,0,V}(s,t)]\bigr)^{2/p}
        +w_R(s,t)^{2/p}
    \right).
\]
where $\overline{C}_M$ is the constant in \eqref{eq : invariance last inequality} and 
\begin{align*}
    K_1&:= \EE\left[e^{N^{\bX,0,V}_{\kappa_2,[0,T]}C_M}w_{\bX,0,V}^\frac{1}{p}(0,T)+1\right] + \EE\left[(N_{\kappa_2,[0,T]}^{\bX,0,V})^\frac{2p}{p-2}\right]^\frac{p-2}{p}.
\end{align*}
Since $0<2/p\le1$, this defines a control
by Remark~\ref{rem : combination controls} since
both $\mathbbm E[w_{\bX,0,V}]$ and $w_R$ are controls.
\end{proof}

\begin{remark}
A related idea of changing the metric on probability measures in order to
reveal a possible gain of regularity also appears in \cite{gess2025random}.
Moreover, on $\mathcal P_1(\mathbbm R^d)$, the metric induced by
$(\dot C_b^2)^*$ is trivially equivalent to their metric $D_1$ and hence
induces the $W_1$-topology, as established in \cite{gess2025random}.
Their approach obtains the required regularity by studying the associated
nonlinear Fokker--Planck equation and then coupling it with a pathwise
rough-path formulation of the SDE with time-dependent coefficients.
This suggests a possible analogous strategy in the Markovian setting:
derive suitable time-regularity of the law from the corresponding PDE and
then regard the McKean--Vlasov equation as an RDE with a time-dependent
vector field of controlled variation.
\end{remark}

\begin{corollary}\label{corollary : invariance (uniform estimate)}
    Under the same hypothesis as Proposition \ref{Proposition : invariance} we have, given $M_1>0$ and $\varepsilon>0$, the existence of a $T'>0$ (depending on $\epsilon,\cL(\bX),M$ and $M_1$) for which, uniformly on the class of vector field in a ball of radius $M_1>0$ in $\cC^\var{q}_{T'} C^4_b$, we have
    \begin{align*}
        \ket{\cL\left(\varphi^V_{0\cdot}(x)\right)}_{\var{p/2};[0,T'];(\dot C_b^2)^*}\leq \varepsilon.
    \end{align*}
    Where $\varphi^V$ is the solution flow associated to the given vector field $V$. 
\end{corollary}
\begin{proof}
Using the fact that the map $t\mapsto t^\frac{1}{\rho}$ is concave, we get
    \begin{align*}
        w_{\bX,0,V}\leq w_{\bX,0}^{1-\frac{1}{q\rho}}M_1^{1/\rho}+w_{\bX,0}.
    \end{align*}
    Hence, we deduce
    \begin{align*}
        w_{\bX,0}(s,t)\leq \boldsymbol{\kappa}:=\left(\frac{\kappa_2}{2 M_1^{1/\rho}}\right)^{\frac{q\rho}{q\rho-1}}\wedge \frac{\kappa_2}{2}\implies w_{\bX,0,V}(s,t)\leq \kappa_2\leq 1.
    \end{align*}
    Lemma \ref{lemma : comparaison accumulated count} gives us 
    \begin{align*}
        N^{\bX,0,V}_{\kappa_2,[s,t]}\leq N^{\bX,0}_{\boldsymbol{\kappa},[s,t]}.
    \end{align*} 
    Furthermore, since $1-\frac{1}{q\rho}\in [0,1)$,
    \begin{align*}
        \EE[w_{\bX,0,V}]\leq \EE[w_{\bX,0}]^{1-\frac{1}{q\rho}}M_1^{1/\rho}+\EE[w_{\bX,0}].
    \end{align*}
    We can therefore bound the expected control $w_{\bX,0,V}$ and the expected local accumulated count $N^{\bX,0,V}_{\kappa_2,[0,T]}$ in \eqref{eq : invariance last inequality} by the right hand side of the previous inequalities, uniformly in the ball of radius $M_1$, hence removing any dependency on a particular $V$. It remains now to choose a sufficiently small terminal time $T'$ to deduce the wanted result. 
\end{proof}
We next study the stability of the law curves
with respect to the vector field and the initial data.
\begin{proposition}\label{proposition : stability}
    Given two vector field $V^1:=(V^{1, i})_{1\leq i\leq d}$ and $V^2:=(V^{2, i})_{1\leq i\leq d}$ satisfying Assumption \ref{assumption : vector field reg} of $q$-variational regularity in time, then there exist a deterministic control $\mathbbm{w}_2$, depending on $V^1,V^2,\cL(\bX),M$ such that for any $0\leq u\leq v \leq T$
    \begin{align*}
        \ket{\cL\left(\varphi^{V^1}_{0\cdot}(x)\right)-\cL\left(\varphi^{V^2}_{0\cdot}(y)\right)}_{\var{p/2};[u,v];(\dot C_b^3)^*}\leq \mathbbm{w}_2^{2/p}(u,v)\left(\norm{V^1-V^2}_{\var{q};[0,T];C_b^4}+\abs{x-y}\right).
    \end{align*}
\end{proposition}
\begin{proof}
Take $f\in\dot C_b^3$. Throughout the proof, we suppress
the vector-field indices and summations over matching
components. We write $\varphi^1_{0r}$ and $\varphi^2_{0r}$
for $\varphi^{V^1}_{0r}(x)$ and $\varphi^{V^2}_{0r}(y)$,
respectively. When a spatial norm is explicitly indicated, the
supremum is taken over the spatial variable.

    \begin{align*}
        \delta\langle\cL(\varphi^1_{0\cdot})-\cL(\varphi^2_{0\cdot}),f\rangle_{st}
        =&\EE\left[D(V^1_sf)(\varphi^1_{0s})\int_0^sD_x\varphi^{1}_{rs}(\varphi^1_{0r})V^1_r(\varphi^1_{0r})-D_x\varphi^2_{rs}(\varphi^2_{0r})V^2_r(\varphi^2_{0r})\dd R_r^{st}\right]\\
        &+\EE\left[\Big(D(V^1_sf)(\varphi^1_{0s})-D(V^1_sf)(\varphi^2_{0s})\Big)\int_0^sD_x\varphi^2_{rs}(\varphi^2_{0r})V^2_r(\varphi^2_{0r})\dd R_r^{st}\right]\\
        &+\EE\left[\Big(D(V^1_sf)-D(V^2_sf)\Big)(\varphi^2_{0s})\int_0^sD_x\varphi^2_{rs}(\varphi^2_{0r})V^2_r(\varphi^2_{0r})\dd R_r^{st}\right]\\
        &+\EE\left[\epsilon^{1,f,V^1}_{st}(\varphi^1_{0s})-\epsilon^{1,f,V^2}_{st}(\varphi^2_{0s})\right]
    \end{align*}
     Hence, setting $\mathfrak{N}_{st}:=N^{\bX,0,V^1,V^2}_{\kappa',[s,t]}$, and $\Delta^V:=\norm{V^1-V^2}_{\var{q};[0,T];C_b^4}$ as before

\begin{equation*}\label{eq : stability differences}
    \begin{aligned}
\big|\delta\langle \cL(\varphi^1_{0\cdot})- &\cL(\varphi^2_{0\cdot}),f\rangle_{st}\big|
\\ \less_M & \, \norm{f}_{\dot C^3_b}\,
\EE\Bigl[
  \norm{
    D_x\varphi^1_{\cdot s}(\varphi^1_{0\cdot})V_{\cdot}^1(\varphi^1_{0\cdot})
    -
    D_x\varphi^2_{\cdot s}(\varphi^2_{0\cdot})V_{\cdot}^2(\varphi^2_{0\cdot})
  }_{\infty;[0,s]}
\Bigr]
\, w_R(s,t)^{2/p}
\\
&+ \norm{f}_{\dot C^3_b}\EE\left[\abs{\varphi^1_{0s}-\varphi^2_{0s}}\norm{D_x\varphi^2_{\cdot s}(\varphi^2_{0\cdot})V_{\cdot}^2(\varphi^2_{0\cdot})
  }_{\infty;[0,s]}\right] w_R(s,t)^{2/p}
\\
&+  \norm{f}_{\dot C^3_b}\EE\left[\norm{V^1_{s}-V^2_{s}}_{C^1_b}\norm{D_x\varphi^2_{\cdot s}(\varphi^2_{0\cdot})V_{\cdot}^2(\varphi^2_{0\cdot})
  }_{\infty;[0,s]}\right] w_R(s,t)^{2/p}
\\
&+ \norm{f}_{\dot C^3_b}\,
\Delta^V \EE\Bigr[e^{C_M\mathfrak N_{st}}
  \bigl(\mathfrak w^{1/p}(s,t)+1\bigr)
  \mathfrak w^{2/p}(s,t)
\Bigr]\\
&+ \norm{f}_{\dot C^3_b}\, \EE\Bigl[\abs{\varphi^1_{0s}-\varphi^2_{0s}}e^{C_M\mathfrak N_{st}}
  \bigl(\mathfrak w^{1/p}(s,t)+1\bigr)
  \mathfrak w^{2/p}(s,t)
\Bigr].
\end{aligned}
\end{equation*}
 From Proposition \ref{prop : global estimate differences} we get,
    \begin{align*}
        \abs{\varphi^1_{0s}-\varphi^2_{0s}}&\leq\abs{\varphi^1_{0s}-x-(\varphi^2_{0s}-y)}+\abs{x-y}\\
        &\less_M e^{C_M\mathfrak{N}_{0s}}\big(\mathfrak{w}^\frac{1}{p}(0,s)+1\big)^3\left(\Delta^V+\abs{x-y}\right).
    \end{align*}
    Furthermore, a direct computation give that  $\norm{D_x\varphi^1_{\cdot s}(\varphi^1_{0\cdot})V_{\cdot}^1(\varphi^1_{0\cdot})-D_x\varphi^2_{\cdot s}(\varphi^2_{0\cdot})V_{\cdot}^2(\varphi^2_{0\cdot})}_{\infty;[0,s]}$  is bounded, up to a constant depending on \(M\), by
    \begin{multline*}
       \left(\norm{D_x\varphi^1_{\cdot s}}_{\infty;[0,s]\times\RR^d} + \ket{D_x\varphi^1_{\cdot s}}_{\mathrm{Lip};[0,s]}\right)\norm{\varphi^1_{0\cdot}-\varphi^2_{0\cdot}}_{\infty;[0,s]}  \\ +\norm{D_x\varphi^1_{\cdot s}-D_x\varphi^2_{\cdot s}}_{\infty;[0,s]\times\RR^d}+\norm{D_x\varphi^1_{\cdot s}}_{\infty;[0,s]\times\RR^d}\Delta^V
    \end{multline*}
    and \eqref{eq : dhuamel estimate} allows us to conclude. Indeed, using Lemma \ref{lemma : comparaison accumulated count}, since $\kappa'\leq\kappa_2$, we get 
    \begin{multline*}
        \norm{D_x\varphi^1_{\cdot s}(\varphi^1_{0\cdot})V_{\cdot}^1(\varphi^1_{0\cdot})-D_x\varphi^2_{\cdot s}(\varphi^2_{0\cdot})V_{\cdot}^2(\varphi^2_{0\cdot})}_{\infty;[0,s]} \\
    \less_M \left(e^{C_M\mathfrak{N}_{0s}}\big(\mathfrak{w}^\frac{1}{p}(0,s)+1\big)^2\mathfrak{w}^\frac{1}{p}(0,s)+1\right)^2\left(\Delta^V+\abs{x-y}\right).
    \end{multline*}

    In the end, straightforward calculation using the preceding estimates, together with Hölder's inequality to isolate the deterministic control $\mathbbm E[\mathfrak{w}]$, gives    

\begin{equation}\label{eq : K_2}
\begin{aligned}
     \delta^f_{st}&\less_M  \norm{f}_{\dot C^3_b}\,
\EE\Bigl[e^{2C_M\mathfrak{N}_{0s}}\big(\mathfrak{w}^\frac{1}{p}(0,s)+1\big)^6 \Bigr]
\left(\Delta^V+\abs{x-y}\right)w_R^{\frac{2}{p}}(s,t)
\\
&\quad + \norm{f}_{\dot C^3_b}\EE\left[\left( e^{3C_M\mathfrak{N}_{0T}}\big(\mathfrak{w}^\frac{1}{p}(0,T)+1\big)^6\right)^{\frac{p}{p-2}}\right]^{1-\frac{2}{p}}\left(\Delta^V+\abs{x-y}\right)\EE[\mathfrak{w}(s,t)]^\frac{2}{p},
\end{aligned}
\end{equation}
for $\delta^f_{st}:=\abs{\delta\langle \cL(\varphi^1_{0\cdot})-\cL(\varphi^2_{0\cdot}),f\rangle_{st}}$.
    Hence we obtain the wanted result with
    \begin{align}\label{eq : stability control 2 vector field}
        \mathbbm{w}_2^{2/p}(s,t):=&\tilde{C}_M K_2\Big(\EE[\mathfrak{w}(s,t)]^{2/p} + w_R^{2/p}(s,t)\Big),
    \end{align}
    where $\tilde{C}_M$ is the constant in \eqref{eq : K_2} and 
    \begin{equation}
    \begin{aligned}
        K_2:=&\EE\Bigl[e^{2C_M\mathfrak{N}_{0T}}\big(\mathfrak{w}^\frac{1}{p}(0,T)+1\big)^6 \Bigr]+ \EE\left[\left( e^{3C_M\mathfrak{N}_{0T}}\big(\mathfrak{w}^\frac{1}{p}(0,T)+1\big)^6\right)^{\frac{p}{p-2}}\right]^{1-\frac{2}{p}}.
    \end{aligned}
        \label{def : control stability vector field technical constant}
    \end{equation}
    The same argument as in the proof of Proposition \ref{Proposition : invariance} shows that $\mathbbm w_2$ is a control.
\end{proof}

    \begin{remark}
To compare two solution laws, the preceding estimates
require one additional derivative of the test functions.
The fixed-point map will therefore be shown to be
a contraction on a closed subset of
$\cC_T^{\var{q}}(\dot C_b^3)^*$.
\end{remark}

The stability constant can also be made arbitrarily
small on a sufficiently short interval, uniformly
over bounded families of vector fields.
\begin{corollary}\label{corollary : contraction argument flow}
    Under the same hypotheses as Proposition \ref{proposition : stability}, given $M_1>0$ and $\varepsilon>0$, we have the existence of a $T'>0$ depending only on $\varepsilon,M,M_1$ and the law of $X$, for which, uniformly on the class of vector field in a ball of radius $M_1>0$ in $\cC^\var{q}_{T'}C^4_b$,
    \begin{align*}
        \ket{\cL\left(\varphi^{V^1}_{0\cdot}(x)\right)-\cL\left(\varphi^{V^2}_{0\cdot}(y)\right)}_{\var{p/2};[0,T'];(\dot C_b^3)^*}\leq \varepsilon \left(\norm{V^1-V^2}_{\var{q};[0,T'];C_b^4}+\abs{x-y}\right).
    \end{align*}
    
\end{corollary}
\begin{proof}
    it follow in the same manner as in the proof of Corollary \ref{corollary : invariance (uniform estimate)}, now we want to control $\mathfrak{w}$ instead of $w_{\bX,0,V}$. The idea remains the same, since $t\mapsto t^\frac{1}{\rho}$ is concave, we get
    \begin{align}
        \mathfrak{w}(s,t)&\leq w_{\bX,0,V_1}(s,t)+w_{\bX,0,V_2}(s,t)+w^{1-\frac{1}{q\rho}}_{\bX,0}\bar{w}^{\frac{1}{q\rho}}_{V^1-V^2}+w_{\bX,0}(s,t) \notag\\
        &\leq 3\left( w_{\bX,0}^{1-\frac{1}{q\rho}}\left(M_1^{1/\rho}+1\right)+w_{\bX,0}\right). \label{eq : diffrence vecto field control unifrom integrated}
    \end{align}
    Furthermore, we can deduce that 
    \begin{align*}
        w_{\bX,0}\leq \left(\frac{\kappa'}{6M_1^\frac{1}{\rho}}\right)^\frac{q\rho}{q\rho-1}\wedge\frac{\kappa'}{6}=:\boldsymbol{\kappa'}\implies w_{\bX,0,V^1}+w_{\bX,0,V^2}\leq \kappa'.
    \end{align*}
    Lemma \ref{lemma : comparaison accumulated count} yield
    \begin{align*}
        N^{\bX,0,V^1,V^2}_{\kappa',[s,t]}\leq N^{\bX,0}_{\boldsymbol{\kappa'},[s,t]}.
    \end{align*}
    Taking the expectation in \eqref{eq : diffrence vecto field control unifrom integrated} we get 
    \begin{align*}
        \EE[\mathfrak{w}(s,t)]\leq 3 \left(\EE[w_{\bX,0}(s,t)]^{1-\frac{1}{q\rho}} \left( M_1^\frac{1}{\rho}+1\right)+\EE[w_{\bX,0}(s,t)]\right).
    \end{align*}
    As before, we can bound the expected control $\EE[\mathfrak{w}(s,t)]$ and the local accumulated count $N^{\bX,0,V^1,V^2}_{\kappa',[0,T]}$ in \eqref{eq : stability control 2 vector field}  and in \eqref{def : control stability vector field technical constant} by the right hand side of the previous inequalities, uniformly in the ball of radius $M_1$, hence removing any dependency on a particular $V^1$ or $V^2$. It remains now to choose a sufficiently small terminal time $T'$ to deduce the wanted result.
\end{proof}

\section{Application : Gaussian driven Mckean-Vlasov equation} \label{sec : GMcKVls eq app}
We now consider coefficients of the form
$V_t^\mu(x)=V(x,\mu_t)$.
The regularity and stability estimates of the preceding
section will be used in a fixed-point argument on law
curves. We first specify assumptions on the measure
dependence of $V$ that give the required time regularity
and stability of $V^\mu$.

\subsection{Functional framework}

We recall the Wasserstein space and the flat derivative, then state
the regularity assumptions on functions of a probability measure.
\subsubsection{Wasserstein space}
Let $(E,d)$ be a Polish space and let $\eta \in [1,\infty)$. We denote by
$\cP_\eta(E)$ the set of probability measures $m$ on $E$ with finite
$\eta$-th moment, namely
\[
    \int_E d(y,y_0)^\eta\,m(\dd y) < \infty
\]
for some, hence any, $y_0 \in E$. The $\eta$-Wasserstein distance between
$m,m' \in \cP_\eta(E)$ is defined by
\[
    \cW_\eta(m,m')
    :=
    \left(
        \inf_{\pi \in \Pi(m,m')}
        \int_{E \times E} d(y,z)^\eta\,\pi(\dd y,\dd z)
    \right)^{1/\eta},
\]
where $\Pi(m,m')$ denotes the set of probability measures on $E \times E$
with first marginal $m$ and second marginal $m'$. The space
$\cP_\eta(E)$ endowed with $\cW_\eta$ is called the $\eta$-Wasserstein space.

\subsubsection{Flat derivative}\label{sec:flat-derivative}
Let
\[
    b : E \times \cP_\eta(E) \longrightarrow \mathbbm R^q .
\]
We say that $b$ admits a flat derivative with respect to its measure
argument if there exists a continuous function
\[
    \frac{\delta b}{\delta m}
    : E \times \cP_\eta(E) \times E
    \longrightarrow \mathbbm R^q,
    \qquad
    (x,m,y) \longmapsto \frac{\delta b}{\delta m}(x,m)(y),
\]
such that, for every $x \in E$ and every bounded subset
$K \subset \cP_\eta(E)$, the maps
$y \longmapsto \frac{\delta b}{\delta m}(x,m)(y)$, $m \in K$, have at most
$\eta$-growth in $y$, uniformly in $m$; namely, with $y_0 \in E$ fixed, there
is a constant $C_{x,K}>0$ such that
\[
    \left|
        \frac{\delta b}{\delta m}(x,m)(y)
    \right|
    \leq
    C_{x,K}\bigl(1+d(y,y_0)^\eta\bigr),
    \qquad
    \text{for all }m \in K,\ y \in E.
\]
Moreover, for all $x \in E$ and all $m,m' \in \cP_\eta(E)$,
\[
    b(x,m') - b(x,m)
    =
    \int_0^1
    \int_E
    \frac{\delta b}{\delta m}
    \bigl(x,(1-\lambda)m+\lambda m'\bigr)(y)
    \,(m'-m)(\dd y)\,\dd\lambda .
\]
For a finite signed measure $\rho$ on $E$ with finite $\eta$-th moment, we
write
\[
    \left\langle \rho,\frac{\delta b}{\delta m}(x,m)\right\rangle
    :=
    \int_E
    \frac{\delta b}{\delta m}(x,m)(y)\,\rho(\dd y),
\]
which is well defined by the growth bound above. With this notation, the
identity above reads
\[
    b(x,m') - b(x,m)
    =
    \int_0^1
    \left\langle m'-m,\frac{\delta b}{\delta m}
    \bigl(x,(1-\lambda)m+\lambda m'\bigr)\right\rangle
    \,\dd\lambda .
\]

Since $m'-m$ has total mass zero, the flat derivative is determined
only up to an additive term independent of its last variable.
We fix a reference point $y_0\in E$ and choose the representative
satisfying
\[
    \frac{\delta b}{\delta m}(x,m)(y_0)=0.
\]
In the Euclidean setting, we take $y_0=0$. Higher-order flat
derivatives are defined recursively from these chosen representatives,
with the same normalization in each newly introduced variable. See Remark \ref{remark : choice of renormalization} below for a more detailed explanation of this choice of renormalization.
\subsubsection{Regularity assumptions}

\begin{definition}\label{def:f-regularity}
We say that $f\in C_b(\RR^d\times\cP_\eta(\RR^d);\RR^e)$
belongs to $C_b^{(k,\ell)}$ if it satisfies the following
regularity assumptions.

For every $\mu\in\cP_\eta(\RR^d)$, we require
$f(\cdot,\mu)\in C_b^k(\RR^d;\RR^e)$, with
\[
    \sup_{\mu\in\cP_\eta(\RR^d)}
    \norm{f(\cdot,\mu)}_{C_b^k}<+\infty.
\]

In addition, for every integer $0\leq\beta\leq k$ and
every $x\in\RR^d$, the map $D_x^\beta f(x,\cdot)$ must
admit a flat derivative.
For every $(x,\mu)$, the map
\[
    y\longmapsto
    \frac{\delta}{\delta m}D_x^\beta f(x,\mu)(y)
\]
must be $\ell$ times continuously differentiable, with all
derivatives up to order $\ell$, including order zero, jointly
continuous in $(x,\mu,y)$. Moreover, these kernels must belong
to $\dot C_b^\ell$ uniformly in $(x,\mu)$, in the sense that
\[
    [f]_{k,\ell}
    :=
    \sup_{0\leq\beta\leq k}
    \sup_{(x,\mu)\in\RR^d\times\cP_\eta(\RR^d)}
    \left\|
        \frac{\delta}{\delta m}D_x^\beta f(x,\mu)(\cdot)
    \right\|_{\dot C_b^\ell}
    <+\infty.
\]
\end{definition}

\begin{example}\label{example}
The preceding class includes both linear interactions and cylindrical
functions of the measure. Indeed, let
$f\in C_b^\infty(\RR^{2d};\RR^e)$ and set
\[
    F(x,\mu)
    :=
    \int_{\RR^d} f(x,y)\,\mu(\dd y).
\]
For every $\beta\in\bbrace{0,\ldots,k}$, the flat derivative of
$D_x^\beta F$, normalized at the origin, is
\[
    \frac{\delta}{\delta m}D_x^\beta F(x,\mu)(y)
    =
    D_x^\beta f(x,y)-D_x^\beta f(x,0).
\]

Furthermore, let
$g\in C_b^\infty(\RR_x^d\times\RR_y^m;\RR^e)$ and
$\psi\in\dot C_b^\ell(\RR^d;\RR^m)$, with $\ell\geq1$.
The cylindrical function
\[
    G(x,\mu)
    :=
    g\left(x,\int_{\RR^d}\psi(z)\,\mu(\dd z)\right)
\]
satisfies, with the same normalization,
\[
    \frac{\delta}{\delta m}D_x^\beta G(x,\mu)(y)
    =
    D_yD_x^\beta g\left(
        x,\int_{\RR^d}\psi(z)\,\mu(\dd z)
    \right)
    \bigl[\psi(y)-\psi(0)\bigr],
    \quad \forall\beta\in\bbrace{0,\ldots,k}.
\]
The boundedness of the derivatives of $f$ and $g$, together with
$\psi\in\dot C_b^\ell$, yields the required uniform bounds.
Thus both examples belong to $C_b^{(k,\ell)}$.
Although $G$ is bounded, its flat derivative can grow linearly
in the free variable $y$, which motivates the use of $\dot C_b^\ell$.
\end{example}
To ensure that the coefficient is defined along the measure
path, we introduce the set of admissible law trajectories
\[
\cA_T^{q,\eta,\ell}
:=\left\{
    \mu\in\cC_T^{\var{q}}(\dot C_b^\ell)^*
    \,:\,
    \mu_t\in\cP_\eta(\RR^d)
    \quad\forall t\in[0,T]
\right\}.
\]
The first flat derivative allows us to transfer
the $q$-variation of a law curve to the associated
time-dependent vector field.
\begin{lemma}\label{lemma : vector stability}
For $k,\ell\in\NN, V\in C^{(k,\ell)}_b$, and $\mu\in \cA_T^{q,\eta,\ell}$ with finite $q$-variation in $(\dot C_b^\ell)^*$, we have 
\begin{align*}
    \llbracket V^\mu\rrbracket _{\var{q};[s,t];C_b^k}\lesssim_{k,\ell} [V]_{k,\ell}\ket{\mu}_{\var{q};[s,t];(\dot C_b^\ell)^*}
\end{align*}
\end{lemma}
\begin{proof}
Fix $0\leq\beta\leq k$ and $s\le u<v\le t$. The flat-derivative
formula and the dual norm give
\begin{align*}
 \sup_x|D_x^\beta V(x,\mu_v)-D_x^\beta V(x,\mu_u)|
 &=\sup_x\left|\int_0^1\left\langle\mu_v-\mu_u,
 \frac{\delta}{\delta m}D_x^\beta V(x,(1-\lambda)\mu_u+\lambda\mu_v)
 \right\rangle\,\dd\lambda\right|\\
 &\le [V]_{k,\ell}\norm{\mu_v-\mu_u}_{(\dot C_b^\ell)^*}.
\end{align*}
Sum over $\beta$ for the $C_b^k$ norm. Taking the $\ell^q$ norm of
the increments over each partition of $[s,t]$, then the supremum
over partitions, proves the claim.
\end{proof}

\begin{remark}\label{remark : choice of renormalization}
The role of our normalization becomes transparent in the duality
estimate: we need a representative of the flat derivative whose
$\dot C_b^\ell$ norm is bounded uniformly in the spatial and
measure arguments $(x,\mu)$.
Since differences of probability measures have zero total mass,
adding a term independent of the integration variable does not
change the pairing. For the examples discussed above, normalization
at the origin yields the required uniform bounds. In contrast,
imposing the usual centering condition
\[
    \int_{\mathbbm R^d}
    \frac{\delta V}{\delta m}(x,\mu)(y)\,\mu(\dd y)=0
\]
may introduce an additive constant whose size depends on the
moments of $\mu$. This constant contributes to the zeroth-order
term of the full $\dot C_b^\ell$ norm and may therefore destroy
uniformity in $\mu$. More precisely, in the cylindrical case above,
\[
    G(x,\mu)=g\bigl(x,m_\psi(\mu)\bigr),
    \qquad
    m_\psi(\mu):=\int_{\mathbbm R^d}\psi(z)\,\mu(\dd z),
\]
the centered representative is
\[
    \frac{\delta G}{\delta m}(x,\mu)(y)
    =D_y g\bigl(x,m_\psi(\mu)\bigr)
      \bigl[\psi(y)-m_\psi(\mu)\bigr].
\]
Evaluating at $y=0$ gives
\[
    \left\|
        \frac{\delta G}{\delta m}(x,\mu)(\cdot)
    \right\|_{\dot C_b^\ell}
    \ge
    \left|
        D_y g\bigl(x,m_\psi(\mu)\bigr)
        \bigl[\psi(0)-m_\psi(\mu)\bigr]
    \right|,
\]
whose right-hand side need not be uniformly bounded in $\mu$.
Choosing the representative normalized at the origin is therefore
particularly convenient for obtaining duality estimates with constants
that are uniform in the measure argument.
\end{remark}

For stability in $q$-variation, we also need to control
the time variation of the first flat derivative.
We therefore impose the following assumptions on
the second flat derivative.

\begin{definition}\label{def:second-flat}
For $f\in C_b^{(k,\ell)}$, we say that $f\in C_b^{(k,\ell),2}$ if,
for $0\leq\beta\leq k$ and $(x,y_1)\in(\RR^d)^2$, the flat derivative
\begin{align*}
 \frac{\delta^2}{\delta m^2}D_x^\beta f(x,\mu,y_1)
 :=\frac{\delta}{\delta m}
 \left(\frac{\delta}{\delta m}D_x^\beta f(x,\cdot)(y_1)\right)(\mu)
 :\RR^d\to\cL((\RR^d)^{\otimes\beta};\RR^e)
    \end{align*}
    exists. 

    Moreover, for every $\beta\in\{0,\ldots,k\}$, the kernel
\[
    (y_1,y_2)\longmapsto
    \frac{\delta^2}{\delta m^2}D_x^\beta f(x,\mu,y_1)(y_2)
\]
admits all mixed derivatives
\[
    D_{y_1}^{\beta_1} D_{y_2}^{\beta_2}
    \frac{\delta^2}{\delta m^2}D_x^\beta f(x,\mu,y_1)(y_2),
    \qquad 0\leq\beta_1,\beta_2\leq\ell,
\]
which are jointly continuous in $(x,\mu,y_1,y_2)$.
For every fixed $(x,\mu,y_1)$ and every $0\leq\beta_1\leq\ell$,
the function
\[
    y_2\longmapsto
    D_{y_1}^{\beta_1}
    \frac{\delta^2}{\delta m^2}D_x^\beta f(x,\mu,y_1)(y_2)
\]
belongs to $\dot C_b^\ell$.
We impose the following uniform bound:

\begin{align*}
 [f]_{k,\ell}^{(2)}
 :=\sup_{\substack{0\leq\beta\leq k\\1\leq\beta_1\leq\ell\\(x,\mu,y_1)\in\RR^d\times\cP_\eta(\RR^d)\times\RR^d}}
 \frac{\left\|\frac{\delta^2}{\delta m^2}D_x^\beta f(x,\mu,y_1)(\cdot)
       \right\|_{\dot C_b^\ell}}{1+|y_1|}+\left\|D_{y_1}^{\beta_1}\frac{\delta^2}{\delta m^2}
       D_x^\beta f(x,\mu,y_1)(\cdot)\right\|_{\dot C_b^\ell}
<\infty .
\end{align*}

\end{definition}
The examples given in \ref{example} also belong to this class. We next use the second flat derivative to obtain
a stability estimate in $q$-variation for the
vector fields associated with two law curves.

\begin{lemma}\label{lemma : contraction lemma vector field}
    given $V\in C^{(k,\ell),2}_b$ and $\mu^1,\mu^2\in \cA_T^{q,\eta,\ell}$ of finite $q$-variation in $(\dot C_b^\ell)^*$, we have

\begin{align*}
\ket{V^{\mu^1}-V^{\mu^2}}_{\var{q};[0,T];C_b^k}
&\lesssim_{k,\ell}
\left(
    [V]_{k,\ell}
    +
    [V]_{k,\ell}^{(2)}
\right)
\left(
    \ket{\mu^1}_{\var{q};[0,T];(\dot C_b^\ell)^*}
    +
    \ket{\mu^2}_{\var{q};[0,T];(\dot C_b^\ell)^*}
    +1
\right)\\
&\qquad\times
\norm{
    \mu^1-\mu^2
}_{\var{q};[0,T];(\dot C_b^\ell)^*}.
\end{align*}
    
\end{lemma}
\begin{proof}
Fix $x\in\RR^d$ and $0\le s\le t\le T$.
For each spatial derivative $D_x^\beta V$ of order
at most $k$, we apply the flat-derivative formula
at times $s$ and $t$ and subtract the resulting
identities to obtain
\begin{align*}
 \delta\bigl(D_x^\beta V(x,\mu^1_\cdot)-D_x^\beta V(x,\mu&^2_\cdot)\bigr)_{st}\\
 &=\int_0^1\left\langle\mu^1_t-\mu^2_t,
 \frac{\delta}{\delta m}D_x^\beta V(x,[\mu^1_t,\mu^2_t]_\lambda)\right\rangle\,\dd\lambda\\
 &\quad-\int_0^1\left\langle\mu^1_s-\mu^2_s,
 \frac{\delta}{\delta m}D_x^\beta V(x,[\mu^1_s,\mu^2_s]_\lambda)\right\rangle\,\dd\lambda\\
 &=\int_0^1\left\langle\delta(\mu^1-\mu^2)_{st},
 \frac{\delta}{\delta m}D_x^\beta V(x,[\mu^1_t,\mu^2_t]_\lambda)\right\rangle\,\dd\lambda\\
 &\quad+\int_0^1\left\langle\mu^1_s-\mu^2_s,
 \frac{\delta}{\delta m}D_x^\beta V(x,[\mu^1_t,\mu^2_t]_\lambda)
 -\frac{\delta}{\delta m}D_x^\beta V(x,[\mu^1_s,\mu^2_s]_\lambda)\right\rangle\,\dd\lambda\\
 &=I^1_{st}+I^2_{st},
\end{align*}  
where $[\mu,\nu]_\lambda:=\mu(1-\lambda)+\lambda\nu$. For the second term we have
\begin{align*}
 I^2_{st}
 &=\int_0^1\left\langle\mu_s^1-\mu_s^2,
 \frac{\delta}{\delta m}D_x^\beta V(x,[\mu^1_t,\mu^2_t]_\lambda)
 -\frac{\delta}{\delta m}D_x^\beta V(x,[\mu^1_s,\mu^2_s]_\lambda)
 \right\rangle\,\dd\lambda\\
 &=\int_0^1\int_0^1\left\langle\mu^1_s-\mu^2_s,
 F^{\lambda,\theta}_{st}\right\rangle\,\dd\theta\,\dd\lambda
\end{align*}
with
\begin{align*}
 F^{\lambda,\theta}_{st}(y_1)
 &:=\int_{\RR^d}
 \frac{\delta^2}{\delta m^2}D_x^\beta V
 (x,[[\mu_s^1,\mu_s^2]_\lambda,[\mu_t^1,\mu_t^2]_\lambda]_\theta,y_1)(y_2)
 \bigl([\mu_t^1,\mu_t^2]_\lambda-[\mu_s^1,\mu_s^2]_\lambda\bigr)(\dd y_2).
\end{align*}
Hence
\begin{align*}
    \abs{I^2_{st}}\leq\int^1_0\int^1_0\norm{F^{\lambda,\theta}_{st}}_{\dot C^\ell_b}\dd\theta \dd \lambda \norm{\mu^1-\mu^2}_{C_T(\dot C_b^\ell)^*}.
\end{align*}
It remains to study the $\dot C^\ell_b$ norm of $F^{\lambda,\theta}_{st}$.
\begin{align*}
    \abs{F^{\lambda,\theta}_{st}(y_1)}&\leq \abs{\int_{\RR^d}\frac{\delta^2}{\delta m^2}D_x^\beta V(x,\left[[\mu^1_s,\mu^2_s]_\lambda,[\mu^1_t,\mu^2_t]_\lambda\right]_\theta,y_1)(y_2)\left((1-\lambda)\mu^1_{st}+\lambda\mu^2_{st}\right)(\dd y_2)}\\
    &\leq \norm{\frac{\delta^2}{\delta m^2}D_x^\beta V(x,\left[[\mu^1_s,\mu^2_s]_\lambda,[\mu^1_t,\mu^2_t]_\lambda\right]_\theta,y_1)(\cdot)}_{\dot C^\ell_b}\left(\norm{\mu^1_{st}}_{(\dot C^\ell_b)^*}+\norm{\mu^2_{st}}_{(\dot C^\ell_b)^*}\right)
\end{align*}
multiplying by $(1+\abs{y_1})^{-1}$ gives
\begin{align*}
    \sup_{y_1\in\RR^d}\frac{\abs{F^{\lambda,\theta}_{st}(y_1)}}{1+\abs{y_1}}\leq [V]^{(2)}_{k,\ell} \left(\norm{\mu^1_{st}}_{(\dot C^\ell_b)^*}+\norm{\mu^2_{st}}_{(\dot C^\ell_b)^*}\right).
\end{align*}
For the derivatives, differentiation under the integral sign
is justified by Definition~\ref{def:second-flat}, the derivatives in $y_1$ are bounded by $[V]^{(2)}_{k,\ell}(1+|y_2|)$,
which is integrable against the total variation of the
signed measure involved. Thus, for any $1\leq\beta_1\leq\ell$, we have
\begin{align*}
    \norm{D^{\beta_1}_{y_1}F^{\lambda,\theta}_{st}(y_1)}\leq \abs{\int_{\RR^d}D^{\beta_1}_{y_1}\frac{\delta^2}{\delta m^2}D_x^\beta V(x,\left[[\mu^1_s,\mu^2_s]_\lambda,[\mu^1_t,\mu^2_t]_\lambda\right]_\theta,y_1)(y_2)\left((1-\lambda)\mu^1_{st}+\lambda\mu^2_{st}\right)(\dd y_2)}
\end{align*}
we deduce in the same way 
\begin{align*}
    \sup_{y_1\in\RR^d}\norm{D^{\beta_1}_{y_1}F^{\lambda,\theta}_{st}(y_1)}\leq [V]^{(2)}_{k,\ell} \left(\norm{\mu^1_{st}}_{(\dot C^\ell_b)^*}+\norm{\mu^2_{st}}_{(\dot C^\ell_b)^*}\right)
\end{align*}

So we get 
\begin{align*}
    \abs{I^2_{st}}\lesssim_{\ell}[V]^{(2)}_{k,\ell} \left(\norm{\mu^1_{st}}_{(\dot C^\ell_b)^*}+\norm{\mu^2_{st}}_{(\dot C^\ell_b)^*}\right)\norm{\mu^1-\mu^2}_{C_T(\dot C_b^\ell)^*}
\end{align*}
The first term is more straight forward,
\begin{align*}
    \abs{I^1_{st}}\leq\left|\int_0^1
    \left\langle\delta(\mu^1-\mu^2)_{st},
      \frac{\delta}{\delta m}D_x^\beta V(x,[\mu^1_t,\mu^2_t]_\lambda)
    \right\rangle\,\dd\lambda\right| \notag\leq [V]_{k,\ell}\norm{\delta(\mu^1-\mu^2)_{st}}_{(\dot C^\ell_b)^*}.
\end{align*}
Finally, remarking that 
\begin{align*}
    \norm{\mu^1-\mu^2}_{C_T(\dot C_b^\ell)^*}\leq \norm{\mu^1-\mu^2}_{\var{q};[0,T];(\dot C_b^\ell)^*},
\end{align*}
Summing over $\beta=0,\ldots,k$ and taking
$q$-variation yields the claim.
\end{proof}
\begin{remark}
    A direct application of the preceding estimates requires \(C_b^3\) regularity for all spatial derivatives up to order four. The gain in (time-)regularity is only needed for the uniform estimate and for the first and second derivatives of the vector field. It is only for those components for which complementary Young regularity is required, as established in Section 1.\ For the third and fourth derivatives, Lipschitz regularity with respect to the Wasserstein metric should be sufficient. Here, we do not aim for sharp regularity assumptions, since improved regularity estimates can be obtained using \cite{bailleulSolvingMeanField2020}. The main objective is instead to illustrate the extent to which the time-dependent Young regime can be applied.
\end{remark}
\subsection{Short time well posedness}

From now on, we take $\ell=3$. We specify the closed set of admissible law curves
on which the fixed-point argument will be carried out.

For $\nu\in\cP_\eta(\RR^d)$ and $R>0$, we introduce the $q$-variation ball and the constrained admissible trajectory law
\[
    \mathcal B^{\var{q}}_{R,\nu,T}
    :=
    \left\{
        \mu\in \cC_T^{\var{q}}(\dot C_b^3)^* \,: \,
        \mu_0=\nu,\quad
        \llbracket\mu\rrbracket_{\var{q};[0,T]}
        \le R
    \right\}
    \]
    and the constrained set of admissible law trajectories
\[
\cA_{R,\nu,T}^{q,\eta}
:=\left\{
    \mu\in\mathcal A_T^{q,\eta,3}
    \,:\,
    \sup_{t\in[0,T]}\cW_\eta(\mu_t,\nu)\le R
\right\}.
\]

We then set 
\[\cB^{q,\eta}_{R,\nu,T}:=
    \mathcal B^{\var{q}}_{R,\nu,T}
    \cap
    \cA^{q,\eta}_{R,\nu,T}.\]
    
\begin{lemma}
For $\nu\in\cP_\eta(\RR^d)$, the space $\cB^{q,\eta}_{R,\nu,T}$
is a closed subset of $\cC^{\var{q}}_T(\dot C^{3}_b)^*$.
\end{lemma}

\begin{proof}
Let $(\mu^n)_{n\in\NN}$ be a sequence in $\cB^{q,\eta}_{R,\nu,T}$
such that $\mu^n\to \gamma$ in
$\cC^{\var{q}}_T(\dot C^{3}_b)^*$, with
$\ket{\gamma}_{\var{q};[0,T]}\leq R$ and $\gamma_0=\nu$.
We now have to show that $\gamma_t\in\cP_\eta(\RR^d)$ for all
$t\in[0,T]$.

Fix $t\in[0,T]$. For every $n\in\NN$, select a minimizing coupling
$m_t^n\in\Pi(\mu_t^n,\nu)$ such that
\[
\int_{\RR^d\times\RR^d}\abs{x-y}^\eta\dd m_t^n(x,y)
=
\cW_\eta(\mu_t^n,\nu)^\eta
\leq R^\eta.
\]
Since $\nu\in\cP_\eta(\RR^d)$, we have
\begin{align*}
\int_{\RR^d\times \RR^d}\abs{x}^\eta+\abs{y}^\eta\dd m_t^n(x,y)
&=
\int_{\RR^d}\abs{x}^\eta\dd \mu^n_t(x)
+
\int_{\RR^d}\abs{y}^\eta\dd \nu(y)\\
&\leq
2^{\eta-1}\int_{\RR^d\times\RR^d}\abs{x-y}^\eta\dd m_t^n(x,y)
+
(1+2^{\eta-1})\int_{\RR^d}\abs{y}^\eta\dd\nu(y)\\
&\leq
2^{\eta-1}R^\eta+(1+2^{\eta-1})\int_{\RR^d}\abs{y}^\eta\dd\nu(y).
\end{align*}
Hence the family $(m_t^n)_{n\in\NN}$ is tight in
$\cP(\RR^d\times\RR^d)$. By Prokhorov's theorem, there exists a
subsequence, still denoted by $(m_t^n)_{n\in\NN}$, and a probability
measure $m_t\in\cP(\RR^d\times\RR^d)$ such that
\[
m_t^n\rightharpoonup m_t.
\]

Denote by $m_t^1$ and $m_t^2$ the first and second marginals of
$m_t$. Testing the weak convergence above against functions of the
form $(x,y)\mapsto f(x)$, with $f\in C_b(\RR^d)$, gives
\[
\mu_t^n\rightharpoonup m_t^1.
\]
Similarly, since the second marginal of $m_t^n$ is constantly equal
to $\nu$, we obtain
\[
m_t^2=\nu.
\]
By lower semicontinuity of the first moment under weak
convergence and the preceding uniform moment bound,
$m_t^1\in\cP_1(\RR^d)$.

We now identify $\gamma_t$ with $m_t^1$ in $(\dot C_b^3)^*$.
Fix $f\in\dot C_b^3$ and let $\rchi\in C_c^\infty(\RR^d)$
be equal to one in a neighbourhood of the origin.
For $L\geq1$, set $f_L:=f\rchi(\cdot/L)$.
By the product rule and the at most linear growth of $f$,
\[
    \sup_{L\geq1}\norm{f_L}_{\dot C_b^3}
    \lesssim_{\rchi}\norm{f}_{\dot C_b^3}.
\]
Since $f_L$ is bounded and continuous, weak convergence
together with convergence in $(\dot C_b^3)^*$ gives
\[
    \langle\gamma_t,f_L\rangle
    =\langle m_t^1,f_L\rangle.
\]
Consequently, for every $n\in\NN$,
\begin{align*}
    \abs{\langle\mu_t^n-m_t^1,f_L\rangle}
    &=\abs{\langle\mu_t^n-\gamma_t,f_L\rangle}\\
    &\lesssim_{\rchi}
    \norm{\mu_t^n-\gamma_t}_{(\dot C_b^3)^*}
    \norm{f}_{\dot C_b^3}.
\end{align*}
Letting $L\to\infty$ at fixed $n$, dominated convergence
applies since both $\mu_t^n$ and $m_t^1$ have finite
first moments. Hence
\[
    \norm{\mu_t^n-m_t^1}_{(\dot C_b^3)^*}
    \lesssim_{\rchi}
    \norm{\mu_t^n-\gamma_t}_{(\dot C_b^3)^*}
    \underset{n\to\infty}{\longrightarrow}0.
\]
Thus $\gamma_t=m_t^1$ and $m_t\in\Pi(\gamma_t,\nu)$.

Furthermore, a straightforward application of
\cite[Lemma~4.3]{Villani2009}, with cost function
$c(x,y):=\abs{x-y}^\eta$ and lower bound $h:=0$, gives
\begin{equation}\label{W_2 bound}
    \int_{\RR^d\times\RR^d}\abs{x-y}^\eta\dd m_t(x,y)
    \leq
    \liminf_{n\to+\infty}
    \int_{\RR^d\times\RR^d}\abs{x-y}^\eta\dd m_t^n(x,y)
    \leq R^\eta.
\end{equation}

It remains to check the moment bound. Using that
$m_t\in\Pi(\gamma_t,\nu)$, we obtain
\begin{align*}
\int_{\RR^d}\abs{x}^\eta\dd\gamma_t(x)
&\leq
2^{\eta-1}\left(
\int_{\RR^d\times\RR^d}\abs{x-y}^\eta\dd m_t(x,y)
+
\int_{\RR^d}\abs{y}^\eta\dd \nu(y)
\right)\\
&\leq
2^{\eta-1}\left(
R^\eta+\int_{\RR^d}\abs{y}^\eta\dd \nu(y)
\right)
<\infty.
\end{align*}
Hence $\gamma_t\in\cP_\eta(\RR^d)$.

Finally, since $m_t\in\Pi(\gamma_t,\nu)$, \eqref{W_2 bound} yields
\[
    \cW_\eta(\gamma_t,\nu)\leq R.
\]
Hence $\gamma \in\cB^{q,\eta}_{R,\nu,T}$.
\end{proof}
\begin{remark}
    The previous lemma is used to ensure the well-posedness of the
fixed-point map on a closed domain. Indeed, simply requiring that
\[
    \mu\in \mathcal B^{\var{q}}_{R,\nu,T}
    \cap
    \cA_T^{q,\eta,3}
\]
is not sufficient whenever $\eta>1$, since this set is no longer closed in
$\cC_T^{\var{q}}(\dot C_b^3)^*$.
\end{remark}

We now assume that the Gaussian process $X=(X_t)_{t\in[0,T]}$
satisfies the assumptions of Section~\ref{sec:cameron-martin}, with covariance
regularity parameter $\varrho\in[1,3/2)$.
Fix $p\in(2\varrho,3)$, set $q=p/2$, let
$\eta\in[1,\infty)$ and denote
by $\mathbf X$ the canonical geometric $p$-rough path lift of $X$. We also fix a map $V$ defined on
$\mathbbm R^d\times\mathcal P_\eta(\mathbbm R^d)$ with values in $(\mathbbm R^d)^{\otimes2}$. We can now state our main result.

\begin{theorem}\label{thm : main result local}
Let $R>0$ and assume that $V\in C_b^{(4,3),2}$.
There exists a time $T^\ast\in(0,T]$, depending only on
$p,\eta,V,R$ and the law of $X$, such that, for every
$x\in\mathbbm R^d$, there exists a unique
$\mu\in\mathcal B_{R,\delta_x,T^\ast}^{p/2,\eta}$
for which the solution flow $\varphi^\mu$ of
\begin{equation}
    \dd \varphi^\mu_t
    = V_t^\mu(\varphi^\mu_t)\dd \mathbf X_t,
    \quad
    V_t^\mu(y):=V(y,\mu_t),
\end{equation}
understood in the sense of Definition~\ref{definition : def 1}, satisfies
\[
    \mathcal L\bigl(\varphi^\mu_{0t}(x)\bigr)=\mu_t,
    \quad \forall t\in[0,T^\ast].
\]
\end{theorem}

\begin{remark}
As in classical rough path theory, a first-order increment
estimate alone does not characterize the solution.
In the framework of Bailleul--Catellier--Delarue~\cite{bailleulPropagationChaosMean2021},
the additional mean-field term involving the Lions derivative
must be included in the expansion to characterize
the solution uniquely.

Here, uniqueness is understood within the
admissible class of law curves
$\mu\in \cC_T^{\var{p/2}}(\dot C_b^3)^*$.
This additional time regularity ensures that
$t\mapsto V(\cdot,\mu_t)$ belongs to the complementary
Young regime, with the frozen equation understood
in the sense of Definition \ref{definition : def 1}.
\end{remark}

\begin{proof}[Proof of Theorem \ref{thm : main result local}]
By the preceding closedness lemma, it suffices
to show that, for $T>0$ sufficiently small, the map
\[
\begin{aligned}
    \Gamma_x:\cB^{p/2,\eta}_{R,\delta_x,T}
        &\longrightarrow \cC^{\var{q}}_T
            (\dot C_b^3)^*,\\
    \mu_\cdot
        &\longmapsto \Gamma_x(\mu)_{\cdot} := \cL(\varphi^\mu_{0\cdot}(x))
\end{aligned}
\]
takes values in its domain and is a strict contraction.

For the invariance step, combining
Lemma~\ref{lemma : vector stability} and
Corollary~\ref{corollary : invariance (uniform estimate)}
gives, for $T$ sufficiently small,
\[
    \Gamma_x(\mu)\in
    \mathcal B^{\var{p/2}}_{R,\delta_x,T},
\]
uniformly in $\mu\in\cB^{p/2,\eta}_{R,\delta_x,T}$.

For the Wasserstein constraint,
Corollary~\ref{lemma : exponential integrability accumulated count V}
together with Proposition~\ref{proposition : global estimate}
already imply that
$\cL(\varphi_{0t}(x))\in\cP_\eta(\RR^d)$
for every $t\in[0,T]$. Furthermore, by
\eqref{equation : precise global estimate 1},
\[
    \abs{\varphi_{0t}(x)-x}
    \le C_M
    N^{\bX,0,V^\mu}_{\kappa_2,[0,t]}
    w^{\frac{1}{p}}_{\bX,0,V^\mu}(0,t).
\]
Using the control comparison from Corollary~\ref{corollary : invariance (uniform estimate)},
with $M_1=1+M+C_{4,3}[V]_{4,3}R$ and the corresponding threshold
$\boldsymbol{\kappa}$, we obtain
\[
    \abs{\varphi_{0t}(x)-x}
    \le C_M N^{\bX,0}_{\boldsymbol{\kappa},[0,t]}
    \left(
        M_1^{1/\rho}
        w_{\bX,0}(0,t)^{1-\frac{2}{p\rho}}
        +w_{\bX,0}(0,t)
    \right)^{1/p}
    =:\cK_t.
\]
In particular, $\cK_t$ is independent of $\mu$ and $x$.
Fix a reference horizon $T_0>0$. The Gaussian moment estimates,
together with
Corollary~\ref{lemma : exponential integrability accumulated count V}
and Hölder's inequality, give $\cK_{T_0}\in L^\eta$.
Moreover, $\cK_T\le\cK_{T_0}$ for $T\le T_0$, and,
since $q\rho>1$, $\cK_T\to0$ almost surely as $T\downarrow0$.
Dominated convergence therefore yields
\[
    \sup_{\mu\in\cB^{p/2,\eta}_{R,\delta_x,T}}
    \sup_{t\in[0,T]}
    \cW_\eta\bigl(\Gamma_x(\mu)_t,\delta_x\bigr)
    \le \|\cK_T\|_{L^\eta}
    \longrightarrow0.
\]
Thus, after reducing $T$ if necessary,
$\Gamma_x(\mu)\in\cA^{p/2,\eta}_{R,\delta_x,T}$,
which completes the invariance step.

Finally, Lemma~\ref{lemma : contraction lemma vector field}
and Corollary~\ref{corollary : contraction argument flow}
show that $\Gamma_x$ is a strict contraction for $T$
sufficiently small. Choosing $T^*>0$ to satisfy these
requirements, Banach's fixed-point theorem gives the desired
result, with $T^*$ independent of $x$.
\end{proof}

\begin{remark}
The uniformity of the local existence time with respect to
the initial datum relies on the uniform boundedness of the
coefficients and their derivatives, together with the crucial
fact that deterministic initial conditions have vanishing
Malliavin derivative. The same argument therefore applies to a random
initial condition independent of the Gaussian driver and
with law in $\mathcal P_\eta(\mathbbm R^d)$, by working on
a product probability space and differentiating only with
respect to the Gaussian coordinate.

More generally, let $\xi$ be a Malliavin differentiable
$\mathbbm R^d$-valued random variable. We write the following
formal computation in the $C^1_{\mathcal H}$ framework
to retain the notation used above. With a law curve $\mu$
held fixed, the chain rule gives, for any Cameron--Martin
direction $k$,
\[
    D_h\left(\varphi^\mu_{st}(\xi)\right)k
    =
    D_x\varphi^\mu_{st}(\xi)D_h\xi [k]
    +
    D_h\bigl(\varphi^\mu_{st}(x)\bigr)_{\lvert x=\xi}[k].
\]
In the second term, the flow is differentiated before
being evaluated at $\xi$; this derivative is given by
the Duhamel formula.

Taking $\xi=\varphi^\mu_{0s}(x)$ in a bootstrap argument
introduces the Malliavin derivative of the previously
constructed solution. The Jacobian estimates involve
factors of the form $e^{CN}$, where $N$ is the accumulated
count associated with the driving signal and $V^\mu$.
This count depends on the variation of $\mu$ over the
interval under consideration. In particular, the bound
on $D_h\xi$ involves such a count over $[0,s]$, and hence
depends on the preceding variation of $\mu$.
Naively inserting these bounds into the law estimate
leaves the unknown variation inside an exponential
and does not yield a global a priori bound.
\end{remark}

\begin{remark}\label{remark : below time holds}
The contraction argument in the proof of
Theorem~\ref{thm : main result local} remains valid on
every interval $[0,\widetilde T]$ with
$0<\widetilde T\le T^\ast$, for the same radius $R$.
Consequently, for a fixed initial point, the solution laws
obtained for different values of $R$ agree on their common
interval of existence. More precisely, if $R_1,R_2>0$
give solution laws $\mu^{R_1},\mu^{R_2}$ on, respectively,
$[0,T_1]$ and $[0,T_2]$, then
$\mu^{R_1}_t=\mu^{R_2}_t$ for all $t\in[0,T_1\wedge T_2]$.
\end{remark}

Theorem~\ref{thm : main result local} establishes uniqueness
only within a ball of fixed radius. By further shortening
the time interval if necessary, we obtain uniqueness in
the full class of law curves with finite $p/2$-variation.

\begin{corollary}
Under the assumptions of
Theorem~\ref{thm : main result local}, there exists a time
$\bar T=\bar T(V,\mathcal L(X))\in(0,T]$ such that,
for every $x\in\mathbbm R^d$, there exists a unique law curve $\mu$ in $\cC_{\bar T}^{\var{p/2}}
(\dot C_b^3)^*$ with $\mu_0=\delta_x$ and
$\mu_t\in\mathcal P_\eta(\mathbbm R^d)$ for all
$t\in[0,\bar T]$, satisfying the McKean--Vlasov equation
in the sense of Theorem~\ref{thm : main result local}.
\end{corollary}

\begin{proof}
Let $T_1,T_2$ be the times provided by
Theorem~\ref{thm : main result local} for $R=1,2$,
respectively, and set $\bar T=T_1\wedge T_2$.
Fix $x\in\mathbbm R^d$, and let $\mu$ be the solution
obtained for $R=1$, restricted to $[0,\bar T]$.

Let $\nu$ be another solution in $\cC_{\bar T}^{\var{p/2}}
(\dot C_b^3)^*$ with $\nu_0=\delta_x$ and such that for all
$t\in[0,\bar T]$ we have $\nu_t\in\mathcal P_\eta(\mathbbm R^d)$.

For either solution law $\lambda\in\{\mu,\nu\}$, the flow
bounds and their Gaussian moment estimates give
\[
    \mathbbm E\left[
        \sup_{t\in[0,\bar T]}
        |\varphi^\lambda_{0t}(x)-x|^\eta
    \right]<\infty.
\]
Together with pathwise continuity, this implies that
$t\mapsto\lambda_t$ is continuous in $\cW_\eta$.

Define
\[
    \tau
    :=
    \sup\bbrace{
        t\in(0,\bar T] :
        \nu|_{[0,t]}\in\cB^{p/2,\eta}_{2,\delta_x,t}
    }.
\]
Since both bounds defining the ball are continuous and
vanish at $t=0$, the above set is nonempty
and $\tau>0$. By continuity, both solutions belong to
the ball with $R=2$ on $[0,\tau]$. By the preceding
remark, uniqueness holds in this ball, hence
$\nu=\mu$ on $[0,\tau]$.

If $\tau<\bar T$, continuity gives
\[
    \ket{\nu}_{\var{q};[0,\tau]}=2
    \quad\text{or}\quad
    \sup_{s\in[0,\tau]}\cW_\eta(\nu_s,\delta_x)=2.
\]
In the first case, we obtain
\[
    2
    =\ket{\nu}_{\var{q};[0,\tau]}
    =\ket{\mu}_{\var{q};[0,\tau]}
    \le\ket{\mu}_{\var{q};[0,\bar T]}
    \le1,
\]
a contradiction. The Wasserstein case is treated
in the same way. Hence $\tau=\bar T$, and
$\nu=\mu$ on $[0,\bar T]$.
\end{proof}

\appendix

\section{Accumulated count}

\begin{lemma}\label{lemma : comparaison accumulated count} Given two control $w_1,w_2$, with $w_2$ positive off the diagonal, for which the following implication hold
    \begin{align*}
        w_1(s,t)\leq \alpha \implies w_2(s,t)\leq \beta.
    \end{align*}
    Then
    \begin{align*}
        N^{w_2}_\beta \leq N^{w_1}_\alpha
    \end{align*}
\end{lemma}
    \begin{proof}
    We proceed by induction on the number of elements in each greedy partition
    \(\tau^1_n\) and \(\tau^2_n\), showing that, for all
    \(n \leq N^1 \wedge N^2\), we have
    $\tau^1_n \leq \tau^2_n$.
    We know that \(\tau^1_0 = \tau^2_0 = s\). Suppose that the claim holds for some
\(n < N^1 \wedge N^2\). If we have $\tau_n^2\geq \tau^1_{n+1}$, the conclusion is straight forward. If $\tau^2_n\leq\tau^1_{n+1}$ then, since
    \begin{align*}
        w_1(\tau^1_n,\tau^1_{n+1})\leq\alpha\implies w_1(\tau^2_n,\tau^1_{n+1})\leq \alpha \implies w_2(\tau^2_n,\tau^1_{n+1})\leq\beta \implies \tau^1_{n+1}\leq\tau^2_{n+1},
    \end{align*}
    The last implication follows from the strict monotonicity
of $r\mapsto w_2(\tau_n^2,r)$ on $[\tau_n^2,t]$,
which is a consequence of superadditivity and positivity
off the diagonal.
\end{proof}

\begin{lemma}\label{lemma : sum accumulated count}
    For any two controls $w_1,w_2$ and any $\alpha>0$, we have
\[
    N^{w_1+w_2}_{\alpha,[s,t]}
    \le
    N^{w_1}_{\alpha/2,[s,t]}
    +
    N^{w_2}_{\alpha/2,[s,t]}
    -1.
\]
\end{lemma}
\begin{proof}
Let $\pi^1$ and $\pi^2$ be the greedy partitions associated
with $w_1$ and $w_2$ at threshold $\alpha/2$, and write
\[
    \pi^1\cup\pi^2=\{s=r_0<r_1<\cdots<r_m=t\}.
\]
The number of intervals in this common refinement satisfies
\[
    m\le
    N^{w_1}_{\alpha/2,[s,t]}
    +
    N^{w_2}_{\alpha/2,[s,t]}
    -1.
\]
Moreover, by superadditivity and the definition of the individual
greedy partitions, for every $j<m$ and $u\in[r_j,r_{j+1})$,
\[
    w_1(r_j,u)<\frac{\alpha}{2},
    \qquad
    w_2(r_j,u)<\frac{\alpha}{2}.
\]
In particular,
\[
    (w_1+w_2)(r_j,u)<\alpha.
\]
If $(\sigma_j)$ denotes the greedy sequence associated with
$w_1+w_2$ at threshold $\alpha$, a direct induction gives
$r_j\le\sigma_j$, with $\sigma_j=t$ after the terminal time is
reached. Indeed, if $\sigma_j<r_{j+1}$, then for every
$u\in[\sigma_j,r_{j+1})$,
\[
    (w_1+w_2)(\sigma_j,u)
    \le (w_1+w_2)(r_j,u)<\alpha,
\]
so that $\sigma_{j+1}\ge r_{j+1}$; the other case is immediate.
Thus $\sigma_m=t$, proving the claimed bound. we conclude the proof
\end{proof}

\section{Sewing}
Recall the sewing lemma ;
    \begin{lemma}[Sewing lemma, \cite{feyel2006curvilinear}]\label{lemma : sewing}
Let $A:\Delta_{S,T}\to E$ be a continuous map, $C>0$ and $\varepsilon>0$. suppose, for a given control, $A$ satisfies, for all $s\leq u \leq t$
\begin{align*}
    \abs{\delta A_{sut}}=\abs{A_{st}-A_{su}-A_{ut}}\leq C w^{1+\varepsilon}(s,t).
\end{align*}
Then there exist a unique continuous map $\cA:[S,T]\to E$ such that $\cA_S=0$ and for all $s\leq t$
\begin{align*}
    \abs{\cA_t-\cA_s-A_{s,t}}\leq\frac{C}{1-2^{-\varepsilon}}w^{1+\varepsilon}(s,t).
\end{align*}

\end{lemma}

For a given partition $\pi\in\Pi([S,T])$ we define 
\begin{align*}
    \Delta_\pi:=\left\lbrace(u,v)\in\Delta_T \ ;  \ u  ,v \in \pi \right\rbrace
\end{align*}
let $\left\lbrace\pi_n \right\rbrace_{n\in\NN}$  be the dyadic partition of Proposition \ref{proposition : dyadic partition} on $[S,T]$ for the control $w$ above.
\begin{lemma}\label{lemma : dyadic partition shifted sewing}
for $A:\Delta_{S,T}\to E$ satisfying the same assumption as in Lemma \ref{lemma : sewing}.
Suppose we are given a sequence of map $A^{\pi_n}:\Delta_{\pi_n}\to E$ such that for all $n\in\NN$ and $s\leq u \leq t $ with $s , u , t \in \pi_n$ we have
\begin{align*}
    \abs{\delta\left(A^{\pi_n}-A\right)_{sut}}\leq a_nw^{1+\varepsilon}(s,t),
\end{align*}
for $a_n\underset{n\to\infty}{\longrightarrow}0$, and
\begin{align*}
    \abs{A_{ST}^{\pi^n}-A_{ST}}\to0.
\end{align*}
    Then 
    \begin{align*}
        \sum_{(t^n_{i},t^n_{i+1})\in\pi_n}A^{\pi_n}_{t^n_it^n_{i+1}}\to \cA_{T}-\cA_S,
    \end{align*}
    where $\cA$ is the continuous map associated to $A$ given by Lemma.\ref{lemma : sewing}
\end{lemma}
\begin{proof}
For all $n\in\NN$ and $k\leq n-1$
     \begin{align*}
        \sum_{\pi^{k+1}}A^{\pi^{n}}_{t^{k+1}_it^{k+1}_{i+1}}-A_{t_it_{i+1}}=\sum_{\pi^{k}}A^{\pi^{n}}_{t^k_it^k_{i+1}}-A_{t_it_{i+1}}-\sum_{(t^k_{i},t^k_{i+1})\in\pi^k}\delta(A^{\pi^n}-A)_{t^k_it^{k+1}_{2i+1}t^k_{i+1}},
     \end{align*}
     giving us, 
     \begin{align*}
         \abs{\sum_{\pi^{k+1}}A^{\pi^{n}}_{t^{k+1}_it^{k+1}_{i+1}}-A_{t_it_{i+1}}-\left(\sum_{\pi^{k}}A^{\pi^{n}}_{t^k_it^k_{i+1}}-A_{t_it_{i+1}}\right)}\leq a_n 2^{-k\varepsilon}w^{1+\varepsilon}(S,T).
     \end{align*}
     Hence a direct induction shows us that there exist a universal constant $C>0$ such that, for all $n\in \NN$
     \begin{align*}
         \abs{\sum_{\pi^{n}}A^{\pi^{n}}_{t^{n}_it^{n}_{i+1}}-A_{t_it_{i+1}}}\leq C a_{n}w^{1+\varepsilon}(S,T)+\abs{A^{\pi^n}_{ST}-A_{ST}}
     \end{align*}
\end{proof}
\section{Gaussian IbP}

For $h\in\Omega$, write $\tau_h\omega:=\omega+h$,
so that $\cL(X+h)=(\tau_h)_*\mathbbm P$ we recall the \textit{Cameron-Martin formula}

\begin{theorem}\cite{bogachev1998gaussian}\label{thm:cm}
Let $h\in\Omega$. The measures $(\tau_h)_*\mathbbm P$
and $\mathbbm P$ are equivalent if and only if
$h\in\mathcal H$, in which case
\[
    \frac{\dd(\tau_h)_*\mathbbm P}{\dd\mathbbm P}(\omega)
    =
    \exp\!\left(
        W(h)(\omega)-\tfrac12\|h\|_{\mathcal H}^2
    \right),
    \qquad \mathbbm P\text{-a.s.}
\]
If $h\notin\mathcal H$, the two measures are mutually
singular.
\end{theorem}

Equivalently, for every $h\in\mathcal H$ and every
bounded measurable $F:\Omega\to\mathbbm R$,
\begin{equation}\label{eq:CM}
    \mathbbm E[F(X+h)]
    =
    \mathbbm E\left[
        F(X)\exp\!\left(
            W(h)-\tfrac12\|h\|_{\mathcal H}^2
        \right)
    \right].
    \tag{CM}
\end{equation}

\begin{proof}[Proof of Proposition \ref{prop:ibp}]
Fix $h\in\mathcal H$ and set
\[
    G_h(\omega):=DF(\omega)h,
    \qquad
    Z_r
    :=
    \exp\left(
        rW(h)-\frac{r^2}{2}\|h\|_{\mathcal H}^2
    \right).
\]
By assumption, $G_h\in L^2(\mathbbm{P})$. The Cameron--Martin
formula and the Cauchy--Schwarz inequality give
\[
    \mathbbm{E}\bigl[|G_h(X+rh)|\bigr]
    =
    \mathbbm{E}\bigl[|G_h(X)|Z_r\bigr]
    \le
    \|G_h\|_{L^2}\|Z_r\|_{L^2}
    =
    \|G_h\|_{L^2}
    e^{r^2\|h\|_{\mathcal H}^2/2}.
\]
In particular, these expectations are locally bounded in $r$.

Since $F\in C^1_{\mathcal H}$, the fundamental theorem of calculus yields,
almost surely,
\[
    F(X+\varepsilon h)-F(X)
    =
    \varepsilon\int_0^1
    G_h(X+\theta\varepsilon h)\,\dd\theta.
\]
The preceding bound justifies Fubini's theorem. Applying Theorem \ref{thm:cm} to the integrand, we obtain
\[
    \frac{
        \mathbbm{E}[F(X+\varepsilon h)]
        -\mathbbm{E}[F(X)]
    }{\varepsilon}
    =
    \int_0^1
    \mathbbm{E}\bigl[G_h(X)Z_{\theta\varepsilon}\bigr]
    \,\dd\theta.
\]
Moreover,
\[
    \|Z_r-1\|_{L^2}^2
    =
    e^{r^2\|h\|_{\mathcal H}^2}-1.
\]
Consequently, by Cauchy--Schwarz, the right-hand side converges
to $\mathbbm{E}[G_h(X)]$ as $\varepsilon\to0$.

On the other hand, another application of the Cameron--Martin
formula gives
\[
    \frac{
        \mathbbm{E}[F(X+\varepsilon h)]
        -\mathbbm{E}[F(X)]
    }{\varepsilon}
    =
    \mathbbm{E}\left[
        F(X)\frac{Z_\varepsilon-1}{\varepsilon}
    \right].
\]
Since $W(h)$ is a centred Gaussian random variable with variance
$\|h\|_{\mathcal H}^2$, one has
\[
    \frac{Z_\varepsilon-1}{\varepsilon}
    \longrightarrow W(h)
    \qquad\text{in }L^2(\mathbbm{P}).
\]
Using $F\in L^2(\mathbbm{P})$, we conclude that the last expression
converges to $\mathbbm{E}[F(X)W(h)]$.
Comparing the two limits proves
\[
    \mathbbm{E}\bigl[DF(X)h\bigr]
    =
    \mathbbm{E}[F(X)W(h)].
\]
\end{proof}

\addtocontents{toc}{\protect\setcounter{tocdepth}{0}}
\section*{AI disclosure}\leavevmode
\addtocontents{toc}{\protect\setcounter{tocdepth}{2}}
No AI was used to develop the main mathematical ideas
or the original proof strategy of this paper.
The AI tool GPT-6 Astra was used only to assist
with proof verification, identifying possible refinements or 
simplifications, checking references, and improving
grammar, presentation, and style.

\bibliographystyle{plain}
\bibliography{RMcKV}

\end{document}